\documentclass[EJP,preprint]{ejpecp} 

\usepackage[dvipsnames,svgnames,x11names]{xcolor}
\usepackage{subcaption}
\graphicspath{{figure}}

\usepackage{draft}
\usepackage{longtable,booktabs,array}

\SHORTTITLE{Perfect simulation of conditioned S-I-R epidemics}

\TITLE{Perfect simulation of S-I-R epidemics\\ conditioned on removals}

\AUTHORS{%
  Wilfrid~S~Kendall\footnote{Department of Statistics, University of Warwick, UK. \\
  	\url{warwick.ac.uk/fac/sci/statistics/staff/academic-research/kendall}
    \EMAIL{w.s.kendall@warwick.ac.uk}} \orcid{0000-0001-9799-3480}
  \and 
  Stephen~B~Connor\footnote{Department of Mathematics, University of York, UK. \url{york.ac.uk/maths/people/stephen-connor} \BEMAIL{stephen.connor@york.ac.uk} }\orcid{0000-0002-9785-2159} 
}

\KEYWORDS{\algorithmictime;  
	coalescence;  
	\CFTP;   
	epidemic \chronology;  
	epidemic \history;  
	epidemic \trajectory;  
	graphical construction;  
	\infection;  
	latest feasible epidemic (\LFE);  
	no-fly zone (\NFZ);  
	perfect simulation;  
	\removal and \cremoval;  
	reversibility;  
	\SIR epidemic;  
	small sets and lags of small sets;  
	trajectory-valued Markov chain.
} 

\AMSSUBJ{65C05} 
\AMSSUBJSECONDARY{60J27; 60J05; 92D30} 

\ABSTRACT{This paper describes and mathematically justifies an implementation
	of Coupling from the Past (\CFTP, also known as "perfect simulation")
	in the context of simple continuous-time epidemic theory. \CFTP is applied to the
	question of inferring the infection times
	of an \SIR epidemic
	given only the successive times
	of removal of infected individuals (but assuming known total population,
	infectivity and removal parameters). 
	The entire trajectory of the epidemic is treated as a state of a 
	reversible trajectory-valued Markov chain, driven by successive innovations
	composed of streams of potential infection and potential removal incidents,
	and changes of initial condition. 
	Conditioning on removal times is treated as a constraint;
	it is shown that the concepts of "latest feasible epidemic"
	and "no-fly zone" then introduce a monotonicity structure
	which enables implementation of \CFTP. Some numerical
	examples are given, including an application to a classic 
	smallpox dataset.}

\begin{document}



\section{Introduction}\label{sec-introduction}

The purpose of this paper is to describe and to mathematically justify
an implementation of Coupling from the Past (\CFTP: also known as
``perfect simulation'') to simple continuous-time epidemic theory,
specifically addressing the problem of inferring the infection times
given only the successive times of removal of infected individuals. This
is very much a toy problem, particularly as we assume infectivity and
removal rates to be known; we invite future work to build on the
following theory, extending perfect simulation methods to more
challenging situations in epidemiology.

Propp \& Wilson \cite{ProppWilson-1996a} introduced
\CFTP as a practical computational technique. This ingenious notion is
an extreme modification of conventional Markov chain Monte Carlo (\MCMC:
simulate a positive-recurrent and irreducible Markov chain \(X\)
forwards in time till the distribution of \(X_t\) approximates the
unique equilibrium distribution). The modification treats \(X\) as
simulated from the indefinite past, with \(X_0\) now an \emph{exact}
draw from equilibrium. This can be made practical if the state-space of
\(X\) can be viewed as totally ordered with maximal and minimal elements
and if the dynamics of \(X\) can be achieved as the result of an
explicit stochastic flow on the state-space (equivalently, a coupling of
evolutions of \(X\) from all possible starting points) respecting this
total ordering. The implications of this elegant idea are further
expounded in the chapter Kendall \cite{Kendall-2005a}
and the book Huber \cite{Huber-2015}, as well as in the
original treatment by Propp \& Wilson
\cite{ProppWilson-1996a}. Kendall
\cite{Kendall-2014b} describes a very simple
implementation of \CFTP in \R.

An interesting general question for \CFTP is, \emph{which} Markov chains
permit a \CFTP approach? Foss \& Tweedie
\cite{FossTweedie-1998}, Kendall
\cite{Kendall-2004c}, Connor \& Kendall
\cite{ConnorKendall-2007a} (\emph{nb} corrigendum
\cite{ConnorKendall-2007b}) develop theoretical contexts
in which \CFTP  (or the \domCFTP extension mentioned below) might
deliver an ``impracticable \CFTP'' -- one which delivers the required
coupling but need not be computationally feasible. In particular,
Kendall \cite{Kendall-2004c} explains how
``impracticable \domCFTP'' can be constructed with the aid of small sets
and Lyapunov functions for all geometrically ergodic Markov chains.

This raises the question, which Markov chains arising in real
applications permit a \emph{practical} \CFTP approach? Propp \& Wilson
\cite{ProppWilson-1996a} used \CFTP to deliver exact
draws from critical Ising models on finite Cartesian lattices. Kendall
\cite{Kendall-1998d} and Kendall \& Møller
\cite{KendallMoeller-1999b} described applications of
\CFTP to point processes, introducing \emph{dominated} \CFTP (\domCFTP)
to deal with non-uniformly ergodic cases. Häggström \emph{et al.}
\cite{HaggstromLieshoutMoeller-1999} applied the
original \CFTP to a particular point process model arising as the
equilibrium distribution of a uniformly ergodic Markov chain. Kendall \&
Thönnes \cite{KendallThoennes-1999} discussed \CFTP for
the ``dead leaves'' model, a visually-oriented example from stochastic
geometry exemplifying \occludedCFTP, while O'Neill
\cite{ONeill-2003} provided an early example of perfect
simulation in discrete-time epidemics. Connor \& Kendall
\cite{ConnorKendall-2014} and Connor
\cite{Connor-2016} apply \domCFTP to the simulation of
equilibrium for a general stable \(M/G/c\) queue, following on from
Sigman's \cite{Sigman-2011} treatment of the
super-stable case; see also Blanchet \emph{et al.}
\cite{BlanchetPeiSigman-2015}. In the present paper we
apply \CFTP to the case of \SIR epidemics in continuous time which are
conditioned by requiring actual epidemic \removals  to occur only and
exactly at a finite set of specified times (\domCFTP is not required
here, as the state-space of trajectories is suitably bounded). This is a
very special case of epidemic inference: outside of the realm of \CFTP,
O'Neill \& Roberts \cite{ONeillRoberts-1999} addresses a
wider inferential problem; a review of more recent inferential work is
to be found in Bensoussane \cite{Bensoussane-2025},
while Cori \& Kucharski \cite{CoriKucharski-2024} is an
application-driven perspective on modern statistical epidemiology.

When considering \CFTP (or indeed \MCMC) for an \SIR epidemic in
continuous time, we need to deal with a Markov chain whose states are
the trajectories of the \SIR epidemic, distinguishing between
\emph{process-time} (measuring the evolution of each epidemic
trajectory) and another kind of time measuring the Markov chain
evolution of entire epidemic trajectories. We refer to this new kind of
time as \emph{\algorithmictime} (a term which we learned from the work
of Andrew Stuart); Banerjee \& Kendall
\cite{BanerjeeKendall-2015} use the notion of
\algorithmictime in a coupling problem for iterated time-integrals of
Brownian motion (generalized Kolmogorov diffusion). This new kind of
time may be visualized as running ``perpendicularly'' to the
process-time. Gibson \& Renshaw
\cite{GibsonRenshaw-1998,GibsonRenshaw-2001} and O'Neill \& Roberts
\cite{ONeillRoberts-1999} thus facilitated \MCMC  for
epidemics by varying the structure of incidents in \algorithmictime; our
\CFTP algorithm also evolves trajectories in discrete \algorithmictime.

We repeat that our focus here concerns the specific problem of drawing
perfect samples of epidemic trajectories when conditioning on actual
epidemic \removals occurring exactly at an observed set of times -- a
kind of contact tracing -- while supposing other epidemic parameters to
be known. In Section~\ref{sec-conclusion} we touch on the use of perfect
simulation techniques to contribute to estimation of epidemic
parameters, but in this initial paper we concentrate on developing the
theory only in the simplest case when these parameters are known.

Recall now the conventional notation for \SIR epidemics.

\begin{definition}[\SIR epidemics in a fixed
	population]\protect\hypertarget{def-SIR-epidemic}{}\label{def-SIR-epidemic}
	
	An \SIR epidemic in a population of \(\Population\) individuals, taking
	place over a process-time interval \([0, \Duration)\), possesses two
	parameters:
	
	\begin{itemize}
		\item
		the rate \(\alpha\) of infectious contact between specified infected
		and susceptible individuals, and
		\item
		the rate \(\beta\) of removal of a specified infected individual.
	\end{itemize}
	
	In the \emph{deterministic} case these parameters determine coefficients
	in a pair of coupled differential equations for continuously varying
	susceptibles, \infectives and \removals (\(s, i, r)\): \begin{align}
		&\textbf{Infection:} \quad 
		&& s' \quad=\quad - \alpha \; s \; i\,,
		\label{eq-deterministic-rates}
		\\
		& \hphantom{\textbf{Infection:}}\quad
		&& i' \quad=\quad \left(\alpha \; s - \beta\;\right)\;i \,,
		\nonumber\\
		&\textbf{Removal:} \quad 
		&& r' \quad=\quad \beta\; i \,.
		\nonumber
		\\
		\intertext{In the \emph{stochastic} case the parameters determine transition rates for a continuous-time Markov chain
			formed by randomly varying numbers of susceptibles, \infectives and \removals \(\ProcessStateX\):}
		&\textbf{Infection:} \quad 
		&& S \to S-1\,, \; I \to I+1 &&\qquad\text{at rate}\qquad \alpha\; S \, I \,,
		\label{eq-stochastic-rates}
		\\
		&\textbf{Removal:}  \quad 
		&& I \to I-1\,,  \; R \to R+1 &&\qquad\text{at rate}\qquad \beta\; I  \,.
		\nonumber
	\end{align}
	
	Behaviour of the epidemic is then determined by specifying
	\emph{parameters} \(\alpha\), \(\beta\) (and total population
	\(\Population\) in the stochastic model) and \emph{initial conditions}
	(as left-limits at process-time \(0_-\)).
	
\end{definition}

Note the following:

\begin{enumerate}
	\def\labelenumi{(\alph{enumi})}
	\item
	Both deterministic and stochastic constructions implicitly assume
	\emph{homogeneous mixing} of the individuals in the population (a huge
	over-simplification in most real-life applications).
	\item
	We require the paths of the random processes \(S\), \(I\) and \(R\) to
	be \cadlag (French acronym for ``continuous to the right, limits to
	the left''). In fact they are actually piecewise-constant.
	\label{item-cadlag}
	\item
	We will consider a specific realization of a stochastic \SIR epidemic
	(typically conditioned in some way), derived from a random pattern of
	potential infections and removals over process-time and a specified
	(possibly random) initial
	\processstate \(\zeta_{0_-}{=}\ProcessState{0_{-}}\).
\end{enumerate}

Our task is to draw inferences about the epidemic trajectory based only
on \cremoval times, assuming \(\alpha\) and \(\beta\) to be known. We
shall devise a perfect simulation approach to Markov chain Monte Carlo
methods, based on viewing the entire realization of the epidemic as
derived from a \State of an \emph{incident-pattern-valued} random
process evolving in discrete \algorithmictime and converging (as
\algorithmictime tends to infinity) to a stationary equilibrium: this
can be used to produce a \CFTP algorithm, which has been implemented in
\texttt{julia}
\cite{BezansonEdelmanKarpinskiShah-2017} albeit in a preliminary (not fully optimized)
form\footnote{The \texttt{julia} code can be accessed at GitHub public
	repositories\\
	\texttt{https://github.com/WilfridSKendall/EpidemicsCFTP.jl} and\\
	\texttt{https://github.com/WilfridSKendall/EpidemicsUtilities.jl}.}.

Here is the structure: the current introductory section is followed by
Section~\ref{sec-graphical}, describing a graphical construction to
generate an evolution of the \SIR epidemic in \algorithmictime. In
particular Section~\ref{sec-graphical} verifies that the graphical
construction does indeed produce an \SIR epidemic
(Theorem~\ref{thm-SIR-epidemic}) and introduces ``fastest'' and
``slowest'' epidemics in terms of this graphical construction.

Section~\ref{sec-conditioning} sets up a mathematical framework for
conditioning the graphical construction on observed
\removals (Lemma~\ref{lem-conditioning}) and modifies the graphical
construction so that the conditioned \SIR epidemic may be produced as an
equilibrium state (the \twosweepsconstruction of
Definition~\ref{def-conditioned-two-sweeps}). This is done by (a)
discretizing the original graphical construction into an array of
``pixels'' which are updated in sequence by proposals which are only
accepted when the conditioning constraint is not violated, then (b)
considering the limiting construction and showing this amounts to
working in order through proposals to delete or modify current incidents
(removals and infections) and to introduce new incidents, accepting
proposals only when the conditioning constraint is not violated.
Theorem~\ref{thm-conditioned-two-sweeps} rigorously justifies this
intuitive idea.

Two crucial geometric constructions are then introduced (the ``latest
feasible epidemic'' \LFE of Definition~\ref{def-LFE-recursive}, and the
``no-fly-zone'' \NFZ of Definition~\ref{def-NFZ-recursive}) which later
capture an underlying monotonicity in the \twosweepsconstruction.
Theorem~\ref{thm-convergence} establishes that the
\twosweepsconstruction actually converges in distribution to the
conditioned \SIR epidemic, whatever the initial state.

Section~\ref{sec-monotonicity-CFTP} introduces a partial order
(depending on the specified set of observed \removal times) which
permits reformulation of \LFE and \NFZ as extrema and thus shows they
possess crucial monotonic dependence properties under evolution of the
epidemic trajectory under the \twosweepsconstruction in
\algorithmictime. Theorem~\ref{thm-nocrossover} uses this monotonicity,
together with a similar result for re-sampling of initial values, to
prove the crucial monotonicity property for the
\twosweepsconstruction (Theorem~\ref{thm-nocrossover}), which in turn
leads to Theorem~\ref{thm-CFTP}, the central result of this paper,
proving that the \twosweepsconstruction can be used to deliver \CFTP.

Some practical numerical examples are then discussed in
Section~\ref{sec-examples}, including an example (in
Section~\ref{sec-smallpox-dataset}) of \CFTP for the \SIR epidemic
underlying the classic smallpox dataset described in Bailey
\cite{Bailey-1975}. Finally,
Section~\ref{sec-conclusion} briefly surveys possible future
developments.

\section{Graphical Representation and Algorithmic
	Time}\label{sec-graphical}

Consider a finite population of \(\Population\) individuals, where the
population number \(\Population\) is a knownconstant. The \SIR epidemic
is tracked by \cadlag sample paths \((\ProcessState{t}\,:\,t\geq0)\)
based on a list of independent
\emph{\hyperref[def-state-and-free-innovation]{innovations}} proposing
\emph{potential incidents} together with initial conditions
\(S_{0_{-}}\), \(I_{0_{-}}\) and \(R_{0_{-}}\). Hence the \SIR epidemic
is viewed as a random \processstate \(\ProcessState{t}\) evolving in
process-time \(t\) (we avoid using the term ``state'' for the
\processstate as this term is used by
Definition~\ref{def-state-and-free-innovation} to describe the entire
pattern of incidents and initial value from which the resulting
\trajectory is derived). Using
\(S_{0_{-}}{+}I_{0_{-}}{+}R_{0_{-}}{=}\Population\), the initial
\processstate is then given by
\(\zeta_{0_-}{=}\ProcessState{0_{-}}{=}(S_{0_{-}}, I_{0_{-}}, \Population{-}S_{0_{-}}{-}I_{0_{-}})\),
depending only on \(S_{0_{-}}\) and \(I_{0_{-}}\). An \emph{\activated}
potential incident uses the \processstate to determine
\(\zeta{=}\ProcessStateX\) in a manner depending on the previous value
of \(\zeta\) (full details in Definitions
\ref{def-state-and-free-innovation} and \ref{def-free-epidemic}).

Removed individuals play no further part in the epidemic evolution, so
no generality is lost by setting \(R_{0_{-}}{=}0\). Consequently
\(S_{0_{-}}{=}\Population{-}I_{0_{-}}\) and thus (the population
\(\Population\) being a known constant) initial conditions depend only
on the initial number \(I_{0_{-}}\) of \infectives. In many cases there
are also no potential incidents at time \(0\), so that
\(S_{0}{=}S_{0_{-}}{=}\Population{-}I_{0_{-}}, I_{0}{=}I_{0_{-}}, R_{0}{=}R_{0_{-}}{=}0\).
However it is sometimes useful to assume that observation of the process
commences on observation of the first removal, so that
\(R_0{=}R_{0_{-}}{+}1{=}1\). Immediate extinction is ruled out by
requiring \(I_{0_{-}}{>}R_{0}\).

\subsection{Fundamental concepts}\label{sec-fundamental-concepts}

Monte Carlo inference is enabled by expressing the entire \trajectory of
the \SIR epidemic over process-time as a \emph{graphical representation}
of an underlying \State, itself based on Poisson processes of varying
rates \cite{Liggett-1985}. This graphical
representation is then evolved in \emph{\algorithmictime}, which can be
conceived of as varying orthogonally to process-time. We note in passing
that \algorithmictime will always be discrete in our constructions;
continuous \algorithmictime  offers no advantage for the constructions
we have in mind.

To this end, Definition~\ref{def-state-and-free-innovation} formalizes
the notions of

\begin{enumerate}
	\def\labelenumi{(\Alph{enumi})}
	\item
	a \emph{\State}, listing a collection of incidents (potential
	\removals and \infections), and initial number of \infectives, so that
	the state determines the \emph{entire} evolution of an epidemic over
	process-time;
	\item
	a \emph{\processstate} representing \(\ProcessStateX\) for the
	epidemic at a specified process-time;
	\item
	a \emph{\FreeInnovation}, which is a random proposal to change the
	current \State and consequently change the entire evolution of the
	epidemic;
	\item
	and \emph{\Timelinespace}, enabling a useful visualization of the
	graphical representation.
\end{enumerate}

The ensemble of all possible potential incidents is totally ordered
(Definition~\ref{def-total-ordering}), permitting construction of an
ordered \chronology \(\Chronology\) (Definition~\ref{def-chronology})
out of the finite set of potential incidents supplied by the current
\State and the proposed \FreeInnovation. Rather than working in
continuous time, we will often view the \processstate \(\ProcessStateX\)
as indexed by incidents from \(\Chronology\): this allows us to consider
edge-cases in which some of the potential incidents occur simultaneously
in process-time. Definition~\ref{def-chronology} introduces the notion
of the immediate predecessor incident \(z_{-}\) of an incident \(z\) in
the \chronology \(\Chronology\); for the very first incident it is
convenient to introduce a formal predecessor \(z_{-}\) occurring at time
\(0_{-}\), at which the initial values are specified. Thus the epidemic
can be constructed by processing successive incidents
\(z{\in}\Chronology\) to determine \processstates
\(\zeta_z{=}\ProcessState{z}\) using the total order (see
Definition~\ref{def-free-epidemic} below) once \(I_{0_{-}}\) (and thus
the initial \processstate \(\zeta_{0_-}{=}\ProcessState{0_{-}}\)) is
specified.

\begin{definition}[States, updates, innovations and timeline
	space]\protect\hypertarget{def-state-and-free-innovation}{}\label{def-state-and-free-innovation}
	
	Consider the progress of an \SIR epidemic in a population of
	\(\Population\) individuals over a process-time interval
	\([0,\Duration)\). Our notation suppresses the dependence on
	\(\Population\) and \(\Duration\) (which are constant and presumed
	known).
	
	\begin{enumerate}
		\def\labelenumi{(\Alph{enumi})}
		\item
		The \emph{\State} of the entire epidemic is a tuple, containing
		\label{item-state-and-free-innovation-state} a list of \emph{potential
			\removals} \(\InnovRem\), a list of \emph{potential \infections}
		\(\InnovInf\), and a number \(I_{0_{-}}\) of \emph{initial
			\infectives} with \(1{\leq}I_{0_{-}}{\leq}\Population\). Here
		\(\InnovRem\) is a pattern of \emph{removals}
		\(\Removal\marked{\target}(t)\) (at times \(0{\leq}t{<}\Duration\),
		possessing \emph{target} marks \(\target\) with
		\(1{\leq}\target{\leq}\Population\)); \(\InnovInf\) is a pattern of
		\emph{\infections} \(\Infection\marked{\target\to\infectee}(t)\) (at
		times \(0{\leq}t{<}\Duration\), possessing
		\emph{target}/\emph{infector} marks \(\target\) and \emph{infectee}
		marks \(\infectee\) with
		\(1{\leq}\target{<}\infectee{\leq}\Population\)). It is required that
		\(\InnovRem\) is a point process (so no two potential
		\removal incidents share the same time), while \(\InnovInf\) is a
		point process on its ground\(+\)mark space (so no two potential
		\infection incidents share both the same time and the same pair of
		infector and infectee). Note that the \State evolves in
		\algorithmictime not process-time.\\
		Typically \infections \emph{never} occur at time \(0\), though
		\cremovals may do so; we set \(R_{0_-}{=}0\) and
		\(S_{0_-}{=}\Population-I_{0_-}\).
		\item
		If an incident \(z\) is
		\label{item-state-and-free-innovation-activation} \emph{\activated}
		(Definition~\ref{def-free-epidemic}) then the
		\processstate \(\zeta_z{=}\ProcessState{z}\) at \(z\) is obtained from
		the \processstate \(\zeta_{z_-}\) immediately prior to \(z\) using an
		additive \emph{update} by a \processstate \(\Update(z)\):
		\begin{equation}\protect\phantomsection\label{eq-update}{
				\Update(z)\quad=\quad
				\zeta_z - \zeta_{z_-}
				\quad=\quad
				\begin{cases}
					\quad (-1,+1,0) & \text{ if the incident } z \text{ is an \infection,}
					\\
					\quad (0,-1,+1) & \text{ if the incident } z \text{ is a \removal.}
				\end{cases}
		}\end{equation}
		\item
		A \emph{\FreeInnovation} \label{item-state-and-free-innovation-innov}
		\((\free\InnovRem,
		\free\InnovInf, \free\InnovU)\) is a randomization of the tuple
		described in (A), using independent random \(\free\InnovRem\)
		(\emph{potential \removals}), \(\free\InnovInf\) (\emph{potential
			\infections}), and \(\free\InnovU\), where
		
		\begin{enumerate}
			\def\labelenumii{(\roman{enumii})}
			\item
			\(\free\InnovRem\) is a marked Poisson point process on
			\([0, \Duration)\) with overall point intensity \(\Population\beta\)
			and target marks \(\target\) drawn independently uniformly from
			\(\{1, \ldots, \Population\}\);
			\item
			\(\free\InnovInf\) is a marked Poisson point process on
			\([0, \Duration)\) with independent tuples of marks
			\((\target,\infectee)\): a specified pair \((\target,\infectee)\) of
			target/infector mark \(\infector\) and infectee mark \(\infectee\)
			is drawn independently from the set of all pairs with
			\(1\leq\target<\infectee\leq\Population\). Each pair
			\((\target,\infectee)\) occurs with rate
			\(\alpha(\Population{-}\infectee{+}1)\): \infections with specified
			infectee \(\infectee\) occur at rate
			\(\alpha (\infectee-1)(\Population{-}\infectee{+}1)\), while the
			overall incident intensity is
			\begin{equation}\protect\phantomsection\label{eq-total-intensity}{
					\sum_{{\infectee}=2}^\Population \alpha (\infectee-1) (\Population - \infectee+1)
					\quad=\quad
					\binom{\Population+1}{3}\alpha
					\,;
			}\end{equation} In Theorem~\ref{thm-SIR-epidemic} we will see that
			if a free innovation is used to derive an \SIR epidemic then this
			construction implies the overall infection rate agrees with that in
			\eqref{eq-stochastic-rates}.
			\item
			\(\free\InnovU\) is a Uniform\((0,1)\) random variable generating a
			proposal for the initial number of \infectives \(I_{0_{-}}\). Under
			conditioning (Section~\ref{sec-conditioning}) the proposal is
			accepted if the conditioning constraint stays satisfied, otherwise
			rejected in favour of the previous \(I_{0_{-}}\).\\
		\end{enumerate}
		
		\begin{itemize}
			\item
			In the simplest possible case \(I_{0_{-}}{\equiv}1\), and
			\(\free\InnovU\) need not be used.
			\item
			In slightly greater generality \(I_{0_{-}}\) is random with a given
			prior distribution, and \(\free\InnovU\) is converted into a draw
			from this prior using its cumulative distribution function.
			\item
			In the case of conditioning, \(\free\InnovU\) is used as a source of
			randomness and is combined with the previous value of \(I_{0_{-}}\)
			to deliver a proposal for the new \(I_{0_{-}}\). (More details are
			discussed in and after Definition~\ref{def-initial-monotonicity}.)
		\end{itemize}
		\item
		Timeline space \label{item-state-and-free-innovation-timeline}
		\(\TimeLineSpace=\TimeLineSpace_{\Duration,\Population}\) is a
		disjoint union of \(\Population\) \emph{timelines} over process-time
		interval \([0,\Duration)\): \[
		\TimeLineSpace \quad=\quad 
		\TimeLineSpace_{\Duration,\Population} \quad=\quad 
		\left\{(t, \target)\;:\; 0 \leq t < \Duration\,, \target=1,\ldots, \Population\right\}
		\quad=\quad \bigsqcup_{\target=1}^{\Population} \; [0,\Duration)\times\{\target\}
		\,.
		\]
	\end{enumerate}
	
\end{definition}

\begin{remark}
	Definition~\ref{def-extended-innovation} introduces the notion of an
	\ExtendedInnovation, which supplements a \FreeInnovation with extra
	information required for evolving a conditioned epidemic.
	
	\label{rem-extended-innovation}
	
\end{remark}

In step (iii), the draw of \(I_{0_{-}}\) from the prior can be viewed as
a proposal for an independence sampler, which is accepted or rejected
according to a Metropolis-Hastings step. Alternative update mechanisms
are possible, but all must satisfy a \CFTPmonotonicity requirement
(Definition~\ref{def-initial-monotonicity}).

\begin{figure}
	
	\begin{minipage}[t]{0.50\linewidth}
		
		\centering{
			
			\includegraphics[width=\linewidth]{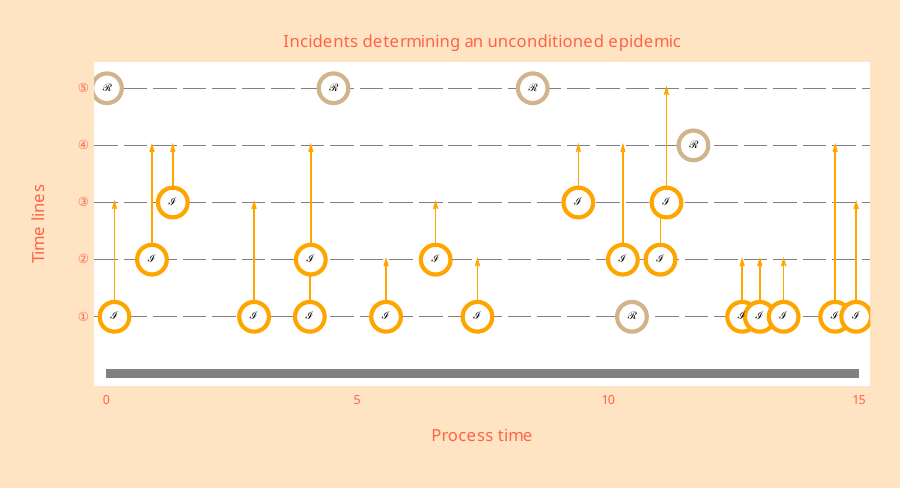}
			
		}
		
		\subcaption{\label{fig-initial-incidents}Potential \removals and
			\infections for\\ case \(\Population{=}5\).}
		
	\end{minipage}%
	\begin{minipage}[t]{0.50\linewidth}
		
		\centering{
			
			\includegraphics[width=\linewidth]{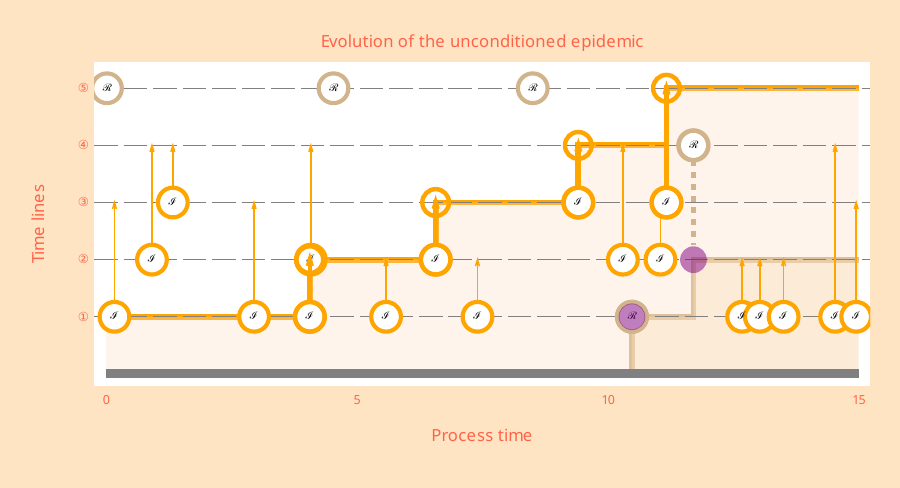}
			
		}
		
		\subcaption{\label{fig-initial-epidemic}Resulting epidemic started with
			one \infective.}
		
	\end{minipage}%
	
	\caption{\label{fig-initial}A \State or \FreeInnovation, leading to a
		free epidemic when \(I_{0_{-}}{\equiv}1\).}
	
\end{figure}

The marked point pattern \(\InnovRem\) can be viewed as a point process
on \Timelinespace. The marked point pattern \(\InnovInf\) of potential
\infection incidents can be viewed as an object process on
\Timelinespace (Poissonian in the case of a \FreeInnovation, thus a
Boolean model). Figure~\ref{fig-initial}(a) illustrates our graphical
conventions for depicting potential \removals and \infections on
\Timelinespace:

\begin{enumerate}
	\def\labelenumi{\arabic{enumi}.}
	\item
	Each \emph{potential \removal}
	\(\Removal\marked{\target}(t){\in}\InnovRem\) is represented by a
	\RemovalColor circle with an inscription \(\Removal\), and is located
	at \removal time \((t, \target)\) on the timeline
	\([0,\Duration)\times\{\target\}\).
	\item
	Each \emph{potential \infection}
	\(\Infection\marked{\target\to\infectee}(t){\in}\InnovInf\) is
	represented by an \InfectionColor circle with an inscription
	\(\Infection\), \label{item-infection} located at \infection time
	\((t,\infector)\) on the timeline
	\([0,\Duration)\times\{\infector\}\), together with a vertical arrow
	pointing upwards to the infectee timeline \(\infectee\).
\end{enumerate}

Marks of potential \infections and \removals are employed when
determining whether the respective incidents are \activated: informally
a potential \removal \(\Removal\marked{\target}(t)\) at \(t\) with
target mark \(\target\) is \activated if the timeline \(\target\) is
infected immediately prior to the potential \removal; a potential
\infection  \(\Infection\marked{\target\to\infectee}(t)\) at \(t\) with
target mark \(\target\) and infectee mark \(\infectee\) is \activated if
the timeline \(\target\) is infected immediately prior to the potential
\infection while the timeline \(\infectee\) is the lowest timeline
susceptible immediately prior to the potential \infection. The result of
a \removal \(\Removal\marked{\target}(t)\) being \activated is that the
infected timeline of currently lowest index is converted to ``removed''
status at the removal time \(t\); the result of an \activated\infection 
\(\Infection\marked{\target\to\infectee}(t)\) is that the timeline
indexed by \(\infectee\) is converted to ``infected'' status at the
infection time \(t\). It is possible for potential incidents to be
simultaneous; in which case precedence is determined by
Definition~\ref{def-free-epidemic} using a total ordering defined by
Definition~\ref{def-total-ordering}.

The resulting simulation cost exhibits more than \emph{cubic growth} as
a function of total population \(\Population\), since the total number
of potential infections at each update grows cubically (Equation
\eqref{eq-total-intensity}). Our construction appears to be conceptually
the simplest way to ensure monotonicity, so we tolerate this cost for
now. The question remains open, whether monotonicity may be obtained
more cheaply. \label{issue-cubic-growth}

Figure~\ref{fig-initial}(b) informally illustrates the progress of the
resulting epidemic by indicating the upper boundaries of the infected
and removed regions of timelines and distinguishing susceptible,
infected and removed regions by shades of different intensity. These
region boundaries alter at \activated incidents:
\activated\infections and their vertical arrows are drawn using thicker
lines. Activated \removals are further decorated by arrows with dotted
lines, pointing to \CRemovalColor disks indicating the corresponding
timelines to be removed. The two \CRemovalColor disks in
Figure~\ref{fig-initial}(b) indicate that timelines 1 and 2 experience
activated \removals (at times \(10.5\) and \(11.7\) respectively). For
timeline 1 this is caused by the potential \removal on timeline 1 at
time \(10.5\), \activated because timeline 1 is infected immediately
before this point. In this first case the \CRemovalColor disk overwrites
the activated \removal. For timeline 2 this is caused by the potential
\removal on timeline 4 at time \(11.7\), \activated because timeline 4
is infected at this point (and timeline 2 is the infected timeline of
lowest index). In this second case the \CRemovalColor disk is attached
to the \RemovalColor activated \removal two timelines higher by a
\RemovalColor dotted vertical line.

\emph{Conditioned} (\activated) \removals \label{page-CRemoval} will be
denoted by \CRemovalColor circles inscribed by \(\CRemoval\). We will
also need

\begin{enumerate}
	\def\labelenumi{(\alph{enumi})}
	\item
	\emph{perpetuated \infections} \label{page-PInfection} (these are
	infections retained in an update if needed to \activate a later
	\cremoval), denoted by \PInfectionColor circles inscribed by
	\(\PInfection\), and
	\item
	\emph{censored \infections} (these are infections proposed in an
	update but not accepted because they would violate conditioning),
	denoted by \CensoredInfectionColor circles inscribed by
	\(\CensoredInfection\).
\end{enumerate}

Definition~\ref{def-perpetuated-censored-infections} introduces both
perpetuation and censoring. The notion of ``perpetuation'' (retaining
components in a \CFTP algorithm to preserve conditioning) was first used
in Cai \& Kendall \cite{CaiKendall-2002}.

If the \State generating an epidemic is derived from a \FreeInnovation,
then independent Poisson point pattern properties ensure no two
potential incidents can occur simultaneously. However it is useful to
allow for simultaneous potential incidents in \CFTP implementation (to
model epidemics in which all \infections happen as soon as possible
hence at time \(0\), or as late as possible, hence simultaneously with
\cremovals). We therefore introduce a total order \(\prec\) for
incidents, so as to prescribe an order in which to process incidents
even when some are simultaneous:

\begin{definition}[A total ordering for
	incidents]\protect\hypertarget{def-total-ordering}{}\label{def-total-ordering}
	
	This total ordering \(\prec\) is based on the convention that potential
	\infections take priority over potential \removals:
	
	\begin{itemize}
		
		\item
		incidents are ordered primarily by time of occurrence;
		\item
		\infections of whatever kind take priority before \removals of
		whatever kind;
		\item
		and then amongst \removals with the same time,
		
		\begin{itemize}
			
			\item
			those with lower target marks take priority,
			\item
			and within that ordering \cremovals take priority;
		\end{itemize}
		\item
		while amongst \infections with the same time,
		
		\begin{itemize}
			
			\item
			those with lower infectee marks take priority,
			\item
			and within that ordering those with lower target/infector marks take
			priority,
			\item
			and within that ordering perpetuated \infections take priority.
		\end{itemize}
	\end{itemize}
	
	The relations \(\preceq\), \(\succ\), \(\succeq\) are derived in the
	usual way from \(\prec\): for example if incident \(z\) does not occur
	strictly after incident \(z'\) in this \(\prec\)-ordering (i.e.~if
	\(z'\prec z\) is false) then \(z\preceq z'\). If two incidents are
	equally ranked (\(z\preceq z'\) and \(z'\preceq z\)) then they happen at
	the same time and have the same type and marks, and therefore are
	identical. So this \(\prec\)-ordering is indeed a total ordering.
	
\end{definition}

We choose to prioritize simultaneous potential \infections  using
infectee marks first and then target marks; the alternative (to consider
target marks before infectee marks) would lead to fewer activations in
edge-cases (for a simple example consider
\(\Infection\marked{1\to5}(1)\) \emph{versus}
\(\Infection\marked{2\to4}(1)\)).

Simultaneous potential incidents being possible, it is convenient to
base the process-time evolution of an epidemic not on actual
process-time \([0,\Duration)\) but instead on a
\chronology \(\Chronology\), a discrete ordered sequence of relevant
potential incidents in \([0,\Duration)\), typically derived from the
incidents making up a \State plus perhaps a \FreeInnovation. It is
convenient also to introduce the notion of a \subchronology, a sub-list
of \(\Chronology\) actually used to supply those potential incidents
which will determine the epidemic. (This will be useful when we later
wish to compare two epidemics: each will have its own \subchronology of
potential incidents -- some of which may be common to both epidemics --
and these \subchronologies are viewed as sub-lists of a common
\chronology.) Formally:

\begin{definition}[Chronologies and
	sub-chronologies]\protect\hypertarget{def-chronology}{}\label{def-chronology}
	
	The \emph{\chronology} \(\Chronology\) of a (finite) set of incidents
	places these incidents in an ordered list, using the \(\prec\)-ordering
	of Definition~\ref{def-total-ordering}. The \chronology is used as a
	discrete time-index set. A \subchronology is a specified sub-list of a
	\chronology, listing those incidents actually examined to determine the
	progress of the epidemic: if not specified then the \subchronology is
	taken to be the whole \chronology. We denote the immediate
	\(\prec\)-predecessor of an incident \(z{\in}\Chronology\) by \(z_{-}\);
	if \(z\) is the first incident in \(\Chronology\) then \(z_{-}\) refers
	to a formal incident at \(0_-\).
	
\end{definition}

Here are some comments on the notion of a \chronology.

\begin{enumerate}
	\def\labelenumi{(\alph{enumi})}
	
	\item
	A \chronology will \emph{never} include repeated incidents of same
	time and marks; the total ordering property of \(\prec\) means that
	such repeats would refer to the exact same incident.
	\item
	The \State of an epidemic organizes (some of) the incidents of the
	\chronology into a tuple of lists of different kinds of incidents,
	also including the number \(I_{0_-}\) of initial \infectives.
	\item
	All \chronologies are finite lists. If we ever needed to work with the
	time range \([0,\infty)\) then the theory could be extended to cover
	locally finite \chronologies. However making \CFTP feasible in such
	cases would be a significant challenge.
	\item
	Section~\ref{sec-monotonicity-CFTP} introduces
	\chronologies containing \cremovals at specified times
	\(t_1{<}\ldots{<}t_{\TotalRemovals}\), and defines \conditioned forms
	of \subchronologies (and \histories -- see below) in
	Definition~\ref{def-histories-and-conditioning}: these activate
	precisely one \cremoval at each conditioned time \(t_a\) and never
	\activate \removals at any other times.
\end{enumerate}

\subsection{Construction of a free epidemic}\label{sec-free-epidemic}

A free epidemic is generated by starting with an initial \processstate
\(\zeta_{0_-}{=}\ProcessState{0_{-}}\) and updating it iteratively by
incidents drawn in \(\prec\)-order from a specified \subchronology of a
general \chronology of incidents. Timelines are re-ordered if necessary
so that initially (at \(0_{-}\)) the first \(I_{0_{-}}\) timelines
(namely timelines \(1, \ldots, I_{0_{-}}\)) are infected while timelines
\(I_{0_{-}}{+}1, \ldots, \Population\) are susceptible. It is a
consequence of the following construction that the timeline grouping
into removed / infected / susceptible is maintained throughout the
evolution over process-time \([0,\Duration)\).

\begin{definition}[Derivation of an epidemic history by iteration
	through a
	\subchronology]\protect\hypertarget{def-free-epidemic}{}\label{def-free-epidemic}
	
	Specify a \chronology \(\Chronology\) of incidents in \([0, \Duration)\)
	and an initial \processstate 
	\(\zeta_{0_-}{=}\ProcessState{0_{-}}{=}(\Population{-}I_{0_{-}},I_{0_{-}},0)\).
	Given a \subchronology \(\Chronology_1{\subseteq}\Chronology\) (the case
	\(\Chronology_1{\neq}\Chronology\) will be important in
	Section~\ref{sec-monotonicity-CFTP}), we construct an \emph{epidemic
		\history}, namely a tuple \(\History{=}(\HistoryInit,\HistoryList)\)
	composed of the initial \processstate \(\HistoryInit{=}\zeta_{0_-}\) and
	an ordered list \(\HistoryList\) of the \emph{\activated} incidents in
	\(\Chronology_1\). Start with \(\HistoryInit\) and initialize the
	incident list \(\HistoryList\) to be empty. Iterate through incidents
	\(z{\in}\Chronology_1\) in \(\prec\)-order: \activate \(z\) (include
	\(z\) in \(\HistoryList\)) or not, as follows. (For convenience, let
	\(w{=}z_{-}\) be the \(\prec\)-predecessor of the incident \(z\) in
	\(\Chronology_1\); if \(z\) is the first incident in \(\Chronology_1\)
	then set \(z_-\) to be the formal incident \(0_-\) corresponding to the
	initial condition \(\zeta_{0_-}\).)
	
	\begin{enumerate}
		\def\labelenumi{(\roman{enumi})}
		
		\item
		\textbf{activate} \(z\) (by setting
		\(\zeta_z{=}\ProcessState{z} = \zeta_w+\Update(z){=}(S_{w},I_{w},R_{w})+\Update(z)\),
		and appending \(z\) to \(\HistoryList\)) if one of the two following
		possibilities holds:
		
		\begin{enumerate}
			\def\labelenumii{(\alph{enumii})}
			
			\item
			either \(z\) is \(\Removal\marked{\target}(t)\), a \removal at some
			time \(t\) with target \(\target\), and
			\(R_{w}{<}\target{\leq}R_{w}{+}I_{w}\),\\
			\item
			or \(z\) is \(\Infection\marked{\target\to\infectee}(t)\), an
			\infection at some time \(t\) with target \(\target\) and· infectee
			\(\infectee\), and
			\(R_{w}{<}\target{<}\infectee{=}R_{w}{+}I_{w}{+}1\);
		\end{enumerate}
		\item
		otherwise \textbf{do nothing} (thus \(z\) is \textbf{de\activated}),
		setting \(\zeta_z{=}\ProcessState{z} = \zeta_w\).
	\end{enumerate}
	
	On completion of the iteration through \(\Chronology_1\), all
	\activated incidents are listed in \(\prec\)-order in \(\HistoryList\).
	
\end{definition}

Note that a \history ordered list is a subset of the corresponding
\subchronology (and the \history ordered list may, but need not
necessarily, equal the \subchronology). We introduce the notion of a
\emph{\validtrajectory}, and relate \validtrajectories to
\subchronologies and \histories.

\begin{definition}[Trajectories]\protect\hypertarget{def-trajectory}{}\label{def-trajectory}
	
	Let \(\Chronology_1\subseteq\Chronology\) be a \subchronology. A
	\emph{\trajectory} with initial
	\processstate \(\zeta_{0_-}{=}\ProcessState{{0_-}}\) (not necessarily
	arising from any epidemic) is a sequence of \processstates, beginning
	with the initial \processstate \(\zeta_{0_-}\) indexed by the formal
	incident \(0_-\) and continuing with \processstates \(\zeta_z\) indexed
	by incidents \(z\) from the \(\prec\)-ordered list \(\Chronology_1\); if
	\(w\) is the \(\prec\)-predecessor of \(z\) in
	\(\{0_-\}\sqcup\Chronology_1\) then \textbf{either} the
	\processstates \(\zeta_z{=}\zeta_w\) are equal \textbf{or}
	\(\zeta_z{=}\zeta_w{+}\Update(z)\). (So different \trajectories arise
	depending on which \(z{\in}\Chronology_1\) are required to satisfy
	\(\zeta_z{=}\zeta_w{+}\Update(z)\).)
	
	We say a \trajectory is \emph{\valid} if it can arise by applying the
	construction of Definition~\ref{def-free-epidemic} to a given initial
	\processstate \(\zeta_{0_-}\) and \subchronology of the original
	\chronology. A \valid \trajectory with corresponding
	\history \(\History\) extends to the entire original
	\chronology \(\Chronology\) using
	\begin{equation}\protect\phantomsection\label{eq-epidemic-trajectory}{
			\trajConditioned{z}\;=\;
			\zeta_z\;=\;
			\HistoryInit + \sum\left\{\Update(u)\;:\;
			u \in \HistoryList \text{ such that } u\preceq z\right\}\, \,.
	}\end{equation} We write \(\trajConditioned{\Chronology}\) (the
	\emph{\(\Chronology\)-extended \validtrajectory}) as the ordered list of
	\processstates beginning with \(\HistoryInit\), with successive entries
	given by \(\zeta_z{=}\trajConditioned{z}\) for \(z{\in}\Chronology\).
	The \emph{epidemic (\valid) \trajectory} is given by the restriction of
	\((\trajConditioned{z}\,{:}\, z{\in}\Chronology)\) to \(\HistoryList\).
	
\end{definition}

The \emph{epidemic \trajectory at process-time \(t\)} is defined using
the latest incident \(z{\in}\Chronology\) to occur at or before time
\(t\). We then set \(\trajConditioned{t}{=}\zeta_t{=}
\ProcessState{t}{=}\ProcessState{z}\). Note that
\(t\mapsto\trajConditioned{t}\) is \cadlag and is constant over
intervals of process-time which are free of \activated incidents. If
several \activated incidents occur at the same process-time \(t\) then
the jump in \(\trajConditioned{t}\) at \(t\) is evaluated by summing the
jumps at these incidents.

Valid \histories \(\History\) must deliver epidemics which
\activate \emph{all} the incidents in \(\HistoryList\) and no others.
This is an important consideration when dealing with sets of
\histories (see Theorem~\ref{thm-lattice-ordering}). We summarize the
relationship between \histories and \validtrajectories in the following
lemma.

\begin{lemma}[Characterizing valid \histories and
	\validtrajectories]\protect\hypertarget{lem-validity}{}\label{lem-validity}
	
	~
	
	\begin{enumerate}
		\def\labelenumi{(\arabic{enumi})}
		
		\item
		\label{item-valid12} Given a \chronology \(\Chronology\), a
		\processstate \(\HistoryInit{=}\zeta_{0_{-}}\) and a \subchronology 
		\(\HistoryList{=}\Chronology_1{\subset}\Chronology\), a valid epidemic
		\history 
		\(\History{=}(\HistoryInit,\HistoryList){=}(\zeta_{0_{-}}, \Chronology_1)\)
		satisfies the following. Consider the epidemic formed by starting at
		\(\zeta_{0_{-}}\) and using the \subchronology \(\Chronology_1\). Let
		\(\zeta_z{=}\ProcessState{z}\) be the \processstate  of the epidemic
		at each incident \(z\in\HistoryList{=}\Chronology_1\) defined using
		Equation \eqref{eq-epidemic-trajectory}. Then
		
		\begin{enumerate}
			\def\labelenumii{(\alph{enumii})}
			
			\item
			\(R_{z_{-}}{<}\target{\leq}R_{z_{-}}{+}I_{z_{-}}\) for all
			\(z{=}\Removal_\target \in \HistoryList{=}\Chronology_1\) (all
			\removals in \(\HistoryList{=}\Chronology_1\) are \activated);
			\item
			\(R_{z_{-}}{<}\target{<}\infectee{=}R_{z_{-}}{+}I_{z_{-}}{+}1\) for
			all
			\(z{=}\Infection\marked{\target\to\infectee} \in \HistoryList{=}\Chronology_1\)
			(all \infections in \(\HistoryList{=}\Chronology_1\) are
			\activated).
		\end{enumerate}
	\end{enumerate}
	
	Here as above, if \(z\) is the \emph{first} incident then \(z_{-}\)
	refers to \(0_{-}\) corresponding to the initial
	\processstate \(\zeta_{0_{-}}\).
	
	\begin{enumerate}
		\def\labelenumi{(\arabic{enumi})}
		\setcounter{enumi}{1}
		
		\item
		\label{item-valid21} A mapping
		\(\zeta:z\mapsto \zeta_z{=}(S_z, I_z, R_z)\) of a
		\chronology \(\Chronology\) to \processstates, with initial
		\processstate \(\zeta_{0_{-}}\), forms a \validtrajectory if
		\(\zeta_{0_{-}}\) together with the set \(\Chronology_1{=}
		\{z\in\Chronology:\zeta_z\neq\zeta_{z_-}\}\) of incidents with
		non-zero jumps forms a valid epidemic \history as above. In particular
		\(z{\in}\Chronology_1\) exactly when
		
		\begin{enumerate}
			\def\labelenumii{(\alph{enumii})}
			
			\item
			\(R_{z_{-}}{<}\target{\leq}R_{z_{-}}{+}I_{z_{-}}\) if
			\(z{=}\Removal_\target\) is a \removal;
			\item
			\(R_{z_{-}}{<}\target{<}\infectee{=}R_{z_{-}}{+}I_{z_{-}}+1\) if
			\(z=\Infection\marked{\target\to\infectee}\) is an \infection.
		\end{enumerate}
	\end{enumerate}
	
\end{lemma}

\begin{proof}
	This follows immediately from Definitions \ref{def-free-epidemic} and
	\ref{def-trajectory}. Note that the criterion for
	\(z{\in}\Chronology_1\) in item \ref{item-valid21} depends only on the
	marks of the incident \(z\) and the state \(\zeta_{z_-}\), where
	\(z_{-}\) is the \(\prec\)-predecessor of \(z\) in
	\(\{0_-\}\sqcup\Chronology_1\).
\end{proof}

\begin{remark}
	We can replace \(z_-\), the \(\prec\)-predecessor of \(z\) in
	\(\{0_-\}\sqcup\Chronology_1\), by the \(\prec\)-predecessor of \(z\) in
	\(\{0_-\}\sqcup\Chronology\), where \(\Chronology\) is the bigger
	\chronology containing \(\Chronology_1\). This is because the
	\processstate \(\ProcessState{z}\) alters only when
	\(z{\in}\Chronology_1\), as can be seen from
	Definition~\ref{def-free-epidemic}.
	
	\label{rem-validity}
	
\end{remark}

As an immediate consequence of Lemma~\ref{lem-validity}, for a given
\chronology \(\Chronology\) there is a 1:1 correspondence between
\histories and (valid) \(\Chronology\)-extended \validtrajectories. For
a given \history leads to a specific \validtrajectory using the
construction of Lemma~\ref{lem-validity} \eqref{item-valid12}. On the
other hand, the \history can be recovered from the
\(\Chronology\)-extended \validtrajectory simply by identifying those
incidents in \(\Chronology\) at which the \validtrajectory jumps.

As noted before Definition~\ref{def-free-epidemic}, the construction
given in this definition preserves the initial block structure along
removed, infected and susceptible timelines through all process-time:
the removed timelines remain grouped together below all infected
timelines, which in turn remain grouped together below all susceptible
timelines. So the epidemic is summarized by the mapping
\(t\mapsto\trajConditioned{t}\): this is helpful for visualization.

Finally, we need to track the boundaries between removed, infected and
susceptible regions.

\begin{definition}[Removed and infected region upper
	boundaries]\protect\hypertarget{def-regions}{}\label{def-regions}
	
	Fix a \subchronology \(\Chronology_1\) of a \chronology \(\Chronology\)
	of incidents (see Definition~\ref{def-free-epidemic}). Let \(\History\)
	be the \history  (with some initial
	\processstate \(\HistoryInit=\ProcessState{{0_-}}\)) generated from
	\(\Chronology_1\). Suppose \(\trajConditioned{z}{=}\ProcessState{z}\) is
	the associated \validtrajectory (Definition~\ref{def-trajectory}).
	Removed and infected regions have upper boundaries given by
	\begin{equation}\protect\phantomsection\label{eq-trajLower-trajUpper}{
			z\mapsto\trajConditionedLower[\History]{z} = R_z \quad\text{and}\quad z\mapsto\trajConditionedUpper[\History]{z} =I_z+R_z 
			\qquad \text{ for all } z\in \Chronology\,.
	}\end{equation}
	
\end{definition}

Note that \(R_z\) and \(I_z\) in Definition~\ref{def-regions} are
determined by the \history \(\History\). Both are non-decreasing
functions of the incident \(z\); moreover the function
\(\trajConditionedLower{\cdot}\) increments by \(+1\) at \(z\) if and
only if \(z\) belongs to \(\HistoryList\) and is a \removal 
(automatically \activated since \(z{\in}\HistoryList\)); while the
function \(\trajConditionedUpper{\cdot}\) increments by \(+1\) at \(z\)
if and only if \(z\) belongs to \(\HistoryList\) and is an
\infection (automatically \activated since \(z{\in}\HistoryList\)).

\subsection{\texorpdfstring{Verification that the graphical construction
		yields an
		\SIR epidemic}{Verification that the graphical construction yields an epidemic}}\label{sec-verification}

The next theorem computes the transition rates for \(\ProcessStateX\)
based on the effect of the various intensities of
\(\free\InnovRem,\free\InnovInf\) derived from a
\FreeInnovation together with the rules for evolution from
Definition~\ref{def-free-epidemic}. This shows that \(\ProcessStateX\)
does indeed form an \SIR epidemic.

\begin{theorem}[Rates for \(\ProcessStateX\) transitions for the free
	\SIR epidemic]\protect\hypertarget{thm-SIR-epidemic}{}\label{thm-SIR-epidemic}
	
	Consider the construction of Definition~\ref{def-free-epidemic}, using a
	\chronology and initial \processstate derived from a \FreeInnovation
	\((\free\InnovRem, \free\InnovInf, \free\InnovU)\) over the process-time
	interval \([0, \Duration)\). Then \(\ProcessStateX\) over the time
	interval \([0, \Duration)\) forms an \SIR epidemic with rates as given
	in Equations \eqref{eq-stochastic-rates} above.
	
\end{theorem}

\begin{proof}
	The point patterns \(\free\InnovRem,\free\InnovInf\) produced by a
	\FreeInnovation are independent Poisson processes. Consider
	\(S_t, I_t, R_t\) at a given process-time \(t\). Now \(S_t, I_t, R_t\)
	depend on \(I_{0_{-}}\) (determined by the random variable
	\(\free\InnovU\)) and the past
	\(\free\InnovRem|_{[0,t]},\free\InnovInf|_{[0,t]}\) of these Poisson
	processes at time \(t\); future increments of these Poisson processes
	will be independent of \(S_t, I_t, R_t\) as well as the rest of the
	past. The Markov property for \(\ProcessState{t}\) follows immediately.
	
	\begin{enumerate}
		\def\labelenumi{\arabic{enumi}.}
		
		\item
		Using the independent increments property mentioned above, the rate at
		which an \activated\infection then occurs is the intensity for the
		process of potential \infections with infectee mark
		\(\infectee=R_t+I_t+1\), multiplied by the probability that the
		target/infector mark lies in the range \([R_t+1, R_t+I_t]\). Using
		Definition~\ref{def-state-and-free-innovation}, this product yields:
		\[
		\alpha \, (R_t+I_t)\, (\Population - (R_t+I_t+1) + 1)
		\times
		\frac{I_t}{R_t+I_t}
		\quad=\quad
		\alpha\,  I_t \, (\Population - R_t-I_t)
		\;=\;
		\alpha\, S_t \, I_t \,.
		\]
		\item
		Using the independent increments property again, the rate at which an
		activated \removal then occurs is the intensity for the process of
		potential \removals with target mark in the range
		\([R_t+1, R_t+I_t]\). Definition~\ref{def-state-and-free-innovation}
		now yields: \[
		\Population \, \beta \times
		\frac{I_t}{\Population}
		\quad=\quad
		\beta \, I_t \,.
		\]
	\end{enumerate}
	
	Thus \infection and \removal rates agree with the \SIR rates given by
	Equations \eqref{eq-stochastic-rates}.
\end{proof}

Theorem~\ref{thm-SIR-epidemic} implies that a sequence of independent
\FreeInnovations \[
\left(
(\free\InnovRem, \free\InnovInf, \free\InnovU)_0, \quad
(\free\InnovRem, \free\InnovInf, \free\InnovU)_1, \quad
(\free\InnovRem, \free\InnovInf, \free\InnovU)_2, \quad \ldots
\right)
\] may be used to produce a (rather trivial) Markov chain of incident
patterns (and hence a Markov chain of realizations of \SIR epidemics) in
discrete \emph{algorithmic} time \(\tau=0{,} 1{,} 2{,} \ldots\): the
step from time \(n\) to \(n{+}1\) corresponds to replacement of the
\State \((\InnovRem, \InnovInf, I_{0_{-}})_n\) by
\((\free\InnovRem, \free\InnovInf, I_{0_{-}})_{n+1}\), where the new
initial number of \infectives \(I_{0_{-}}\) is determined using
\(\free\InnovU_{n+1}\) and is independent of its previous value. This
produces an independent identically distributed sequence of
\SIR \validtrajectories, with stationary distribution corresponding to
the \SIR epidemic under consideration. (The construction can be refined
to use Gibbs or Metropolis-Hastings resampling of \(I_{0_{-}}\), though
this introduces dependence between successive realizations of the
\SIR \trajectory.) Independence of driving innovations (and
reversibility of the resampling of \(I_{0_{-}}\), if resampling is being
used) means the chain is trivially reversible in \algorithmictime,
hinting at the possibility of using \MCMC to investigate evolving
realizations of \SIR epidemics constrained by conditioning. We turn to
this in Section~\ref{sec-conditioning} after considering the following
technicality concerning extreme patterns of incidents.

\begin{figure}
	
	\begin{minipage}[t]{0.50\linewidth}
		
		\centering{
			
			{\includegraphics[width=\linewidth]{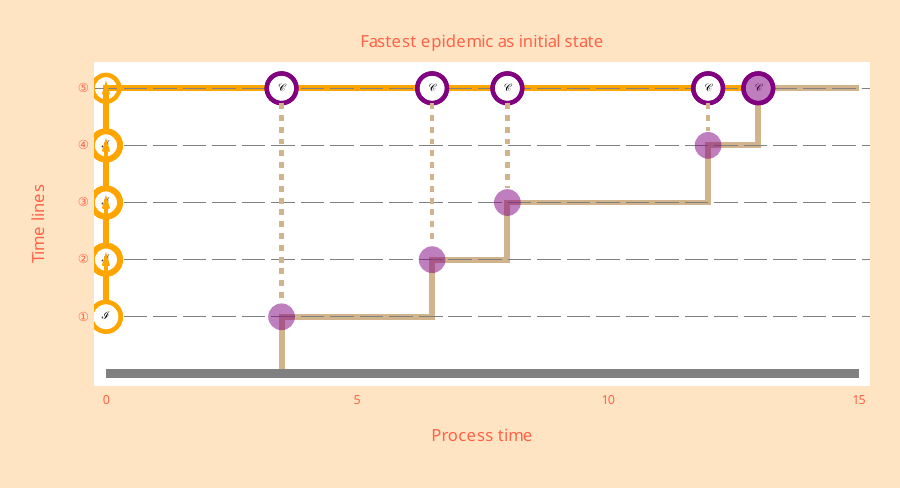}}
			
		}
		
		\subcaption{\label{fig-fastest}Fastest possible epidemic.}
		
	\end{minipage}%
	\begin{minipage}[t]{0.50\linewidth}
		
		\centering{
			
			{\includegraphics[width=\linewidth]{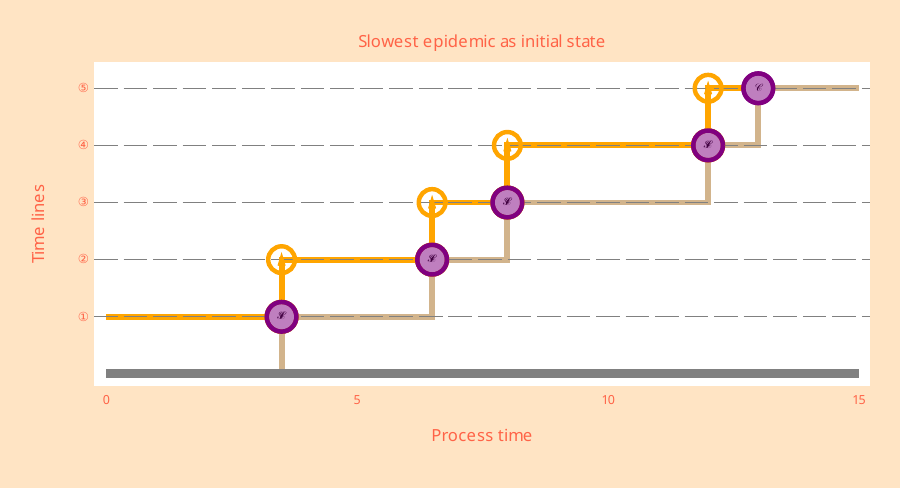}}
			
		}
		
		\subcaption{\label{fig-slowest}Slowest possible epidemic.}
		
	\end{minipage}%
	
	\caption{\label{fig-fastest-slowest}Fastest and slowest epidemics when
		conditioning on times of five \cremovals with \(I_{0_-}\) fixed at
		\(I_{0_-}{=}1\), and with total population \(\Population{=}5\).}
	
\end{figure}

\CFTP typically requires some kind of monotonicity. For \SIR epidemics
this leads to consideration of extreme \States that cannot arise if
\(\InnovInf\) is generated by an independent marked Poisson point
process (a similar issue in point process \CFTP is noted by
\cite{HaggstromLieshoutMoeller-1999}. In Section~\ref{sec-monotonicity-CFTP} we introduce a partial
order for \histories of epidemics which are conditioned to have a
specific set of \cremoval times. Figure~\ref{fig-fastest-slowest}
illustrates epidemics which are extremal with respect to this partial
order, in the case of \(I_{0_{-}}{=}1\), \(\Population{=}5\) with no
initial \cremoval at time \(0\), under conditioning on the set of times
for all \cremovals. Such extreme states are used at the starts of
\CFTP cycles: the \emph{fastest} epidemic, with all active
\infections occurring exactly at initial time \(0\) and maximally marked
\cremovals (Figure~\ref{fig-fastest}), and the \emph{slowest}, with
active \infections occurring exactly at \cremoval times and minimally
marked \cremovals (Figure~\ref{fig-slowest}). Many different pattern
pairs \((\InnovInf, \InnovRem)\) give rise to these two extremes, but
none of these can arise from conditioning two independent marked Poisson
point processes, since the fastest epidemic needs multiple
\activated\infections occurring at time \(0\) (with different infectee
marks), while the slowest needs \activated\infections occurring exactly
at the \cremoval times.

This is why it is useful to allow \(\InnovInf\) to be a locally finite
pattern of potential \infections that may involve multiple
\infections occurring \emph{at the same time} (though never at both the
same time and with the same infectee mark). For this reason, in the
construction of Definition~\ref{def-free-epidemic} it is preferable to
iterate in \(\prec\)-order through the \chronology
(Definition~\ref{def-chronology}), rather than referring to
process-time.

Note that if the initial number of infectives \(I_{0_-}\) has a prior
distribution over a whole possible range \(1{,}\ldots{,}\TotalRemovals\)
then the situation in Figure~\ref{fig-fastest} should be amended, for
example by choosing \(I_{0_{-}}{=}\TotalRemovals\) in
Figure~\ref{fig-fastest}, and \(I_{0_{-}}{=}1\) in
Figure~\ref{fig-slowest}. Simultaneous \infections at \(0\) will be
required for the fastest possible epidemic in the particular case in
which the prior for \(I_{0_{-}}\) has support lying strictly below the
number of total \removals \(\TotalRemovals\).

\section{Conditioning and Restriction}\label{sec-conditioning}

Given a reversible Markov chain \(X\) with equilibrium probability
distribution \(\pi\), and a subset \(E\) of discrete state-space with
\(\pi(E){>}0\), the following is a direct consequence of the detailed
balance equations of reversibility (for concise general definitions of
reversibility and detailed balance, see
\cite{Tierney-1998}. Consider the
\emph{constrained} Markov chain \(Y\) begun in \(E\), with jumps
proposed using the transition kernel of \(X\), but rejected if resulting
in \(Y\) exiting \(E\). Subject to irreducibility, \(Y\) has an
invariant distribution \(\pi_{|E}\) given by \(\pi\) conditioned to lie
in \(E\). (We will refer to this ``conditioning\(=\)restriction'' idea
as the \Ansatz.) If \(Y\) is \(\pi_{|E}\)-irreducible and
positive-recurrent then \(Y_n\) converges in distribution to
\(\pi_{|E}\) as \(n\to\infty\). The above summarizes the discrete
state-space theory, and generalizes easily to more general state-spaces
using notions of \(\phi\)-recurrence (see
\cite{Nummelin-1984, MeynTweedie-1993}, where the
measure \(\phi\) can be taken to be the equilibrium measure \(\pi\).
Positive recurrence is then replaced by existence of a
\(\phi\)-positive-recurrent small set.

The \Ansatz is still valid if the evolution of the chain is decomposable
into a sequence of component steps individually satisfying detailed
balance, so long as the chain is irreducible. We apply the \Ansatz to
suitable Markov chains \(X\) delivering entire epidemic
\trajectories over \([0, \Duration)\), evolving in discrete
\algorithmictime at epochs \(\tau{=}0{,}1{,}2{,\ldots}\). Here \(E\)
corresponds to there being precisely \(\TotalRemovals\) \cremovals 
occurring at specified process-times \(t_1{<\ldots<}t_\TotalRemovals\)
in \([0,\Duration)\). If \(\TotalRemovals\geq1\) then \(E\) has zero
measure, so limiting arguments are therefore required to make sense of
conditioning on \(E\). It turns out that the \Ansatz (corresponding to
the \SIR epidemic being required to exhibit actual \removals  before
\(\Duration\) which occur exactly and only at process-times
\(t_1{,\ldots,}t_\TotalRemovals\)) still applies. For suitable
constructions of the Markov chain \(X\) and the restricted-to-\(E\)
chain \(Y\), the conditioned distribution turns out to be an invariant
distribution for \(Y\). (Note that target marks of \cremovals are
\emph{not} specified by this conditioning, though \cremoval targets must
lie on infected portions of timelines.)

\subsection{\texorpdfstring{Conditioning an \SIR epidemic on
		\removal times}{Conditioning an epidemic on times}}\label{sec-SIR-conditioned-removal}

The incident-based approach of Section~\ref{sec-graphical} carries over
to take account of conditioning on times of \cremovals, updating using
extended innovations and
constraining so that the conditioning is never violated, thus producing
epidemics converging in \algorithmictime  to the required conditional
distribution. In passing note that in the degenerate case of \emph{no}
\cremovals the conditioned chain is a nonlinear pure birth process so
Grimmett \& Stirzaker \cite[Ch. 6.8 Ex. 6]{GrimmettStirzaker-2020} applies.

\begin{lemma}[Conditioning on
	\cremoval times]\protect\hypertarget{lem-conditioning}{}\label{lem-conditioning}
	
	Consider an \SIR epidemic over \([0,\Duration)\), constructed as above
	from a
	\FreeInnovation  \((\free\InnovRem, \free\InnovInf, \free\InnovU)\), and
	condition its \cremoval times to be \(t_1{<\ldots<}t_\TotalRemovals\) in
	\([0,\Duration)\) (\(k\geq1\): requiring positivity of
	\(\mathbb{P}[I_{0_{-}}{>}1]\) if \(t_1=0\)).
	
	The resulting conditional probability measure gives full measure to the
	set of configurations with finitely many potential incidents (including
	\cremovals at the specified times), all occurring at different times.
	The resulting conditional probability distribution depends continuously
	(using total variation metric on probability distributions) on the
	\cremoval times \(t_1{<\ldots<}t_\TotalRemovals\).
	
\end{lemma}

\begin{proof}
	The \FreeInnovation produces pairs \((t,\target)\) of times \(t\) and
	target marks \(\target\) of incidents from \(\free\InnovRem\) and
	\(\free\InnovInf\). The \(\free\InnovRem\) incidents can be viewed as
	points on \Timelinespace \(\TimeLineSpace\) (alternatively on
	\([0,\Duration)\), with marks). Incidents from \(\free\InnovInf\) are
	additionally marked by infectee marks \(\infectee\). Both form
	independent Poisson point processes. The required conditioning can be
	implemented in two stages.
	
	\textbf{Stage 1:} The first conditioning stage specifies only that the
	times of potential \removals (\activated or not) include
	\(t_1{<\ldots<}t_\TotalRemovals\). This conditioning event has zero
	probability (except in the degenerate case \(\TotalRemovals{=}0\)) so an
	indirect approach is required, using the Mecke-Slivnyak result on Palm
	distribution for a Poisson process (see
	\cite{ChiuStoyanKendallMecke-2013},
	Example 4.3). Iterating Mecke-Slivnyak, modified to account for marks,
	we find that for all bounded nonnegative functions
	\(\phi(t_1,\ldots t_\TotalRemovals, \Pi)\) (defined for
	\(t_1{<\ldots<}t_\TotalRemovals\) and locally finite marked point
	patterns \(\Pi\) on \([0,\Duration)\))
	\begin{equation}\protect\phantomsection\label{eq-slivnyak}{
			\begin{aligned}
				&\Expect{
					\sum_{\Removal\marked{a_1}(s_1) \in\free\InnovRem}
					\ldots\hspace{-4mm}
					\sum_{
						\substack{
							\Removal\marked{a_\TotalRemovals}(s_\TotalRemovals)\in\free\InnovRem\setdiff
							\\
							\{\Removal\marked{a_1}(s_1),\ldots,\Removal\marked{a_{\TotalRemovals-1}}(s_{\TotalRemovals-1})\}
						}
					}
					\phi(s_1,\ldots,s_\TotalRemovals, \free\InnovInf\sqcup(\free\InnovRem\setdiff\{\Removal\marked{a_1}(s_1),\ldots,\Removal\marked{a_{\TotalRemovals}}(s_{\TotalRemovals})\}))
				}
				\\
				&\qquad\qquad\qquad=\quad\int_0^{\Duration}\ldots\int_0^{\Duration}
				\Expect{\phi(s_1,\ldots s_\TotalRemovals, \free\InnovInf\sqcup\free\InnovRem)}
				\,\Population \beta\operatorname{d}s_1 \ldots \, \Population \beta\operatorname{d}s_\TotalRemovals 
				\,.
			\end{aligned}
	}\end{equation} This refers to a \FreeInnovation, so almost surely
	\(\free\InnovInf\cap\free\InnovRem=\emptyset\), leading to disjoint
	unions (\(\sqcup\)).
	
	Thus the conditional distribution of \((\free\InnovRem,\free\InnovInf)\)
	(given that \(t_1{<\ldots<}t_\TotalRemovals\) are among the potential
	\removals) can be taken to be the locally finite marked point pattern
	\(\free\InnovRem\sqcup\free\InnovInf\) with added potential \removals at
	\(t_1{<\ldots<}t_\TotalRemovals\) using independent uniformly
	distributed target marks. The reduced Palm distribution of this stage 1
	conditioning (removing the \cremovals) is a marked Poisson point process
	on \(\TimeLineSpace\) independent of the conditioning set of times
	\(t_1{<\ldots<}t_\TotalRemovals\). Finiteness of the pattern of
	potential incidents (including \cremovals), plus continuity for varying
	\(t_1{<\ldots<}t_\TotalRemovals\), is immediate. The initial
	\processstate \(\ProcessState{0_{-}}\) remains independent, being a
	function of \(\free\InnovU\).
	
	\textbf{Stage 2.} The second conditioning stage is based on the event
	\(E=E(t_1,\ldots,t_\TotalRemovals)\) specifying that the
	\(t_1,{\ldots,}t_\TotalRemovals\) must be \emph{exactly} those potential
	\removal times of \(\free\InnovRem\) which are \activated. Under the
	first conditioning, \(E\) is an event of positive probability (consider
	suitable \infections occurring just before each \cremoval; if
	\(t_1{=}0\) then use \(\Prob{I_{0_{-}}{>}1}>0\)). Multiplying \(\phi\)
	by the indicator function for \(E\), Equation (\ref{eq-slivnyak}) shows
	that the second conditioning imposes the extra condition (applied to
	\(\free\InnovRem\sqcup\free\InnovInf\) plus the marks of the potential
	\removals at \(t_1{<\ldots<}t_\TotalRemovals\)) that none of the other
	removals in \(\free\InnovRem\) are \activated but all of the potential
	\removals at \(t_1{<\ldots<}t_\TotalRemovals\) are \activated.
	
	The conditioning required by this lemma combines first and second
	conditionings in order. Because \(E\) has positive probability under the
	first conditioning, under the combined conditionings it remains true
	that almost surely only finitely many potential incidents occur, all at
	different times.
	
	Consider the indicator function
	\(\Indicator{E(t_1,\ldots,t_\TotalRemovals)}\) and compare it with
	\(\Indicator{E(s_1,\ldots,s_\TotalRemovals)}\) for a different set of
	\cremoval times \(s_1{<\ldots<}s_\TotalRemovals\). The list-based
	construction of Definition~\ref{def-free-epidemic} implies that
	\(\Indicator{E(t_1,\ldots,t_\TotalRemovals)}=\Indicator{E(s_1,\ldots,s_\TotalRemovals)}\)
	if the Poisson point process of times of
	\(\free\InnovRem\sqcup\free\InnovInf\) places no points in any of the
	intervals between \(s_a\) and \(t_a\) for
	\(a{=}1,{\ldots},\TotalRemovals\). This Poisson event has probability
	bounded above by \(\exp(- C \sum_a |t_a-s_a|)\) for a constant \(C\)
	(equality holds if these intervals don't overlap): \[
	\Expect{\;\left|\Indicator{E(t_1,\ldots,t_\TotalRemovals)}-\Indicator{E(s_1,\ldots,s_\TotalRemovals)}\right|\;}
	\quad\leq\quad
	\exp\left(- C \sum_a |t_a-s_a|\right)
	\,.
	\] Thus \(\Indicator{E(t_1,\ldots,t_\TotalRemovals)}\), viewed as a
	random function of the tuple \((t_1,{\ldots,}t_\TotalRemovals)\), is
	continuous in probability. We have noted above that the probability
	\(\Prob{E(t_1,\ldots,t_\TotalRemovals)}\) is positive; so the
	conditional distribution (conditional on \cremovals occurring precisely
	at times \(t_1{<\ldots<}t_\TotalRemovals\)) depends continuously on
	\(t_1 < \ldots < t_\TotalRemovals\) in \([0,\Duration)\) (using the
	total variation metric on probability distributions).
\end{proof}

This lemma, and especially the continuity for the conditional
distribution, shows we can discuss conditioning on a \emph{specific}
tuple of \cremoval times
\(t_1{<\ldots<}t_\TotalRemovals\in[0,\Duration)\), rather than proving
statements valid only for almost all tuples
\(t_1{<\ldots<}t_\TotalRemovals\), and shows that under this
conditioning almost surely there are still only finitely many potential
incidents, all occurring at different times.

\subsection{Simulating the conditioned algorithmic-time
	chain}\label{sec-conditional-simulation}

A naïve but unworkable approach to simulation treats each successive
innovation as a single proposal, accepted in entirety if the new
epidemic \trajectory lies in \(E\). So accepted innovations have to
preserve the \(\TotalRemovals\) \cremoval times
\(t_1{<\ldots<}t_\TotalRemovals\) in \([0,\Duration)\)
(Section~\ref{sec-accept-reject} examines a variant using only
Mecke-Slivnyak conditioning, but this is only marginally practical). Two
problems arise:

\begin{enumerate}
	\def\labelenumi{(\Alph{enumi})}
	\item
	Consider the case when \label{item-Problem-A} the initial
	\(\InnovRem\) is conditioned to contain potential \removals at times
	\(t_1{,\ldots,}t_\TotalRemovals\) in \([0,\Duration)\) that are
	exactly the \cremovals occurring when the conditioned epidemic \(Y\)
	is started at \((\Population{-}I_{0_{-}},I_{0_{-}},0)\). The Poisson
	point process \(\free\InnovRem\) from the next innovation will almost
	surely fail to place \emph{any} potential \removals at
	\(t_1{,\ldots,}t_\TotalRemovals\), and so the proposed new epidemic
	\(Y_1\) will almost surely \emph{fail} to have any \removals at these
	times. Thus updates of \(Y\) using innovations
	\((\free\InnovRem, \free\InnovInf, \free\InnovU)\) will almost surely
	fail to be accepted!
	\item
	Even if we can somehow finesse a way around the problem of arranging
	for potential \removals to occur at times
	\(t_1{,\ldots,}t_\TotalRemovals\) in \([0,\Duration)\), we still need
	to show irreducibility of the resulting \(Y\). This can only hold if
	there is some kind of resampling of the marks of the \cremovals.
\end{enumerate}

The remedy for Problem (A) is to figure out how to interpolate
continuously between successive epochs of \algorithmictime for \(Y\),
operating in three successive phases:

\begin{itemize}
	
	\item
	A ``\removals sweep'': work forwards through the process-time interval
	\([0,\Duration)\), progressively deleting old potential (in\activated)
	\removals of \(\InnovRem\), and proposing new potential \removals from
	\(\free\InnovRem\) (proposals are accepted only when the added
	\removal is \emph{not} \activated);
	\item
	An ``\infections sweep'': work backwards through \([0,\Duration)\),
	progressively proposing deletion of the old potential \infections of
	\(\InnovInf\) and proposing addition of new potential \infections from
	\(\free\InnovInf\) (proposals are accepted only when they result in
	neither activating an unconditioned \removal nor de\activating a
	\removal that \emph{is} specified by the conditioning);
	\item
	finally (if required): consider a proposal to re-sample \(I_{0_{-}}\)
	using \(\free\InnovU\) (employing the prior referred to by
	Definition~\ref{def-state-and-free-innovation} (C)(iii): again, the
	proposal is accepted only when the result does not \activate any
	unconditioned \removals and does not de\activate any \removals that
	\emph{are} specified by the conditioning).
\end{itemize}

We address Problem (B) by resampling the marks of all proposed \removals
as follows:

\begin{itemize}
	
	\item
	immediately after the ``removals sweep'', the \removal \emph{marks}
	are \emph{all} progressively re-sampled, rejecting the resampling for
	a \cremoval if that would lead to it being de\activated, and
	conversely rejecting resampling for a potential \removal that is not
	conditioned if that would lead to it being \activated.\\
	Notice that in practice it suffices to re-sample marks only for
	\cremovals, as resampling of marks for potential \removals that are
	\emph{not} conditioned could be subsumed in the choice of initial
	mark. (This is helpful for implementation purposes, as it economizes
	on record-keeping: one need track only the data required to re-sample
	marks for the \emph{conditioned} \removals at
	\(t_1{,\ldots,}t_\TotalRemovals\).)
\end{itemize}

This approach suggests the following evolution of \(Y\) in
\algorithmictime. Working systematically through the various sweeps,
consider each individual proposal (whether a deletion, an introduction,
or a resampling of a \cremoval target mark, or a resampling of
\(I_{0_{-}}\)), and check whether the proposal would violate the
conditioning; accept if and only if the condition is not then violated.
This is a natural replacement for the ``all-or-nothing'' approach of
considering an entire innovation all at once. However reversibility now
fails, so the \Ansatz cannot apply directly. We deal with this by
considering a discretized (``pixel-by-pixel'') version; a combination of
individual micro-proposals, each one focussing on a particular
\Pixel (small interval of time perhaps with specified marks) and
satisfying detailed balance (hence the \Ansatz still applies). We show
in this section that in the continuum limit the results of
Lemma~\ref{lem-conditioning} ensure that the ``pixel-by-pixel'' approach
converges to the new process in a way that ensures that the distribution
of the conditioned epidemic remains invariant. This is because local
finiteness of the conditioned patterns of potential \infections and
\removals ensures the ``pixel-by-pixel'' approach stabilizes once the
pixel size is small enough.

It suffices to work in the context of just one step in discrete
\algorithmictime, from \(\tau{=}0\) to \(\tau{=}1\), with a starting
\processstate \((\Population{-}I_{0_{-}}, I_{0_{-}}, 0)\). We first
introduce some helpful notation which is also useful in
Section~\ref{sec-monotonicity-CFTP}: then describe the approach for the
free case, and adapt this to a pixel-based approach for the conditioned
case.

\begin{definition}[Collections of \infections and
	\removals]\protect\hypertarget{def-notation}{}\label{def-notation}
	
	Let \(\InnovInf\) and \(\InnovRem\) be arbitrary sets of (respectively)
	potential \infections and \removals. For \(0{\leq}a{<}b{\leq}\Duration\)
	and \(1{\leq}\target{<}\infectee{\leq}\Population\), set
	\begin{equation}\protect\phantomsection\label{eq-infections-collections}{
			\begin{aligned}
				\InnovInf[a,b)       \,&=\, 
				\{z\in\InnovInf:\, \text{\infection}\; z \text{ happens in process-time interval }[a,b)\}\,,
				\\
				\InnovInf\marked{\target\to\infectee}[a,b) \,&=\, \{z\in\InnovInf[a,b):\, \text{\infection}\; z \text{ has target mark }\target, \text{ infectee mark }\infectee\}\,.
			\end{aligned}
	}\end{equation} Here and in the following, we drop the \([a,b)\)
	notation if \([a,b) = [0, \Duration)\); moreover the notation extends
	naturally to other kinds of interval such as the open interval
	\((a,b)\). The total order \(\prec\) of
	Definition~\ref{def-total-ordering} also permits us to replace either or
	both of \(a\) and \(b\) by incidents: for example if \(w\prec w'\) are
	two incidents then
	\(\InnovInf[w,w')=\{z\in\InnovInf\,:\, w\preceq z \prec w' \}\).
	
	For \(0{\leq}a{<}b{\leq}\Duration\) and \(1{\leq}i{\leq}\Population\),
	set
	\begin{equation}\protect\phantomsection\label{eq-removals-collections}{
			\begin{aligned}
				\InnovRem[a,b)         \,&=\, 
				\{z\in\InnovRem:\, \text{\removal}\; z \text{ happens in process-time interval }[a,b)\}\,,&
				\\
				\InnovRem\marked{\target}[a,b)       \,&=\, \{z\in\InnovRem[a,b):\, \text{\removal}\; z \text{ has target mark }\target\}\,,
				\\
				\InnovRemR\marked{\target}[a,b)       \,&=\, 
				\{z\in\InnovRem\marked{\target}[a,b):\, \text{\removal}\; z \text{ is in\activated }\}\,,
				\\
				\InnovRemC\marked{\target}[a,b)       \,&=\, 
				\{z\in\InnovRem\marked{\target}[a,b):\, \text{\removal}\; z \text{ is \activated/conditioned }\}\,.
			\end{aligned}
	}\end{equation}
	
	Recall that the list of \cremoval times is strictly increasing, so the
	\cremoval \(\CRemoval\marked{\infectee}(t_\target)\) at time
	\(t_\target\) removes the infection of the \(\target^\text{th}\)
	timeline (bearing in mind that we set \(R_{0_-}=0\)), and this can only
	happen if its mark \(\infectee\) satisfies \(\infectee\geq\target\).
	Thus
	\(\CRemoval\marked{\infectee}(t_\target)\in \bigsqcup_{r\geq\target}\left(\InnovRemC\marked{r}\right)\)
	for each timeline \(\target\).
	
\end{definition}

Notation is needed relating to specific discretizations of the
process-time axis \([0,\Duration)\).

\begin{definition}[Pixels for
	epidemics]\protect\hypertarget{def-pixel}{}\label{def-pixel}
	
	Fix a \emph{pixel-mesh-size} \(\Mesh{>}0\) such that \(\Duration/\Mesh\)
	is a positive integer. Explicit dependence on \(\Mesh\) is suppressed in
	the following exposition: however the ultimate ``two-sweeps''
	construction of \SIR in \algorithmictime arises from letting
	\(\Mesh\,{\to}\,0\).
	
	\begin{enumerate}
		\def\labelenumi{\alph{enumi})}
		\item
		A \emph{\(1\)-\Pixel}, or more simply \emph{\Pixel}, is one of
		\(\Duration/\Mesh\) intervals of process-time subdividing
		\([0,\Duration)\): \[
		\pixel^{(r)}\quad=\quad
		[(r{-}1)\Mesh, r\Mesh)
		\qquad \text{ for }r{=}1{,\ldots,}\Duration/\Mesh\,,
		\] with associated collection of potential \removals
		\(\InnovRem(\pixel^{(r)}){=}\InnovRem[(r{-}1)\Mesh, r\Mesh)\). The
		\Pixel \(\pixel^{(r)}\) is \emph{represented} by the \(\prec\)-least
		possible potential \removal \(\Removal\marked{\target}((r{-}1)\Mesh)\)
		in \(\InnovRem(\pixel^{(r)})\).
		\item
		A \emph{\(3\)-\Pixel} \(\pixel^{(r)}\marked{\target\to\infectee}\) is
		a \(1\)-\Pixel \(\pixel^{(r)}=[(r{-}1)\Mesh, r\Mesh)\) decorated by
		target mark \(\target\) and infectee mark \(\infectee\) for
		\(1{\leq}\target{<}\infectee{\leq}\Population\), with associated
		collection of potential \infections
		\(\InnovInf\marked{\target\to\infectee}(\pixel^{(r)}) {=} \InnovInf\marked{\target\to\infectee}[(r{-}1)\Mesh, r\Mesh)\).
		The \(3\)-\Pixel \(\pixel^{(r)}\marked{\target\to\infectee}\) is
		\emph{represented} by the \(\prec\)-least possible potential
		\infection \(\Infection\marked{\target\to\infectee}((r{-}1)\Mesh)\) in
		\(\InnovInf\marked{\target\to\infectee}(\pixel^{(r)})\).
		\item
		Pixels of mesh-size \(\Mesh\) inherit a total ordering by applying
		\(\prec\) to their representative incidents.
	\end{enumerate}
	
\end{definition}

Note that for \(3\)-pixels \(\pixel{\prec}\pixel'\) it need not be the
case that \(z{\prec}z'\) for all \(z{\in}\InnovRem(\pixel)\),
\(z'{\in}\InnovRem(\pixel')\) (however this \emph{will} be the case for
\(1\)-pixels).

We now describe the free version of the pixel-by-pixel interpolation. As
noted in Remark~\ref{rem-extended-innovation}, we first require a notion
of \emph{extended innovation} to supply the randomness required for the
resampling proposals for \removal marks. This resampling of target marks
is unnecessary for the free epidemic case, but is vital to enable
irreducibility in the case of conditioning.

\begin{definition}[]\protect\hypertarget{def-extended-innovation}{}\label{def-extended-innovation}
	
	An \emph{\ExtendedInnovation}
	\((\free\InnovRem,\free\InnovInf,\free\InnovU,\free\InnovMarks)\) is a
	tuple composed of potential \removals \(\free\InnovRem\), potential
	\infections \(\free\InnovInf\), and a Uniform\((0,1)\) random variable
	\(\free\InnovU\) used to generate a candidate \(\free I\) for the
	initial number of \infectives \(I_{0_{-}}\) as described in
	Definition~\ref{def-state-and-free-innovation}, and also independently
	an infinite random sequence \(\free\InnovMarks\) of independent uniform
	draws from \(\{1,\ldots,\Population\}\).
	
\end{definition}

\begin{definition}[``Pixel-by-pixel'' interpolation for the free
	epidemic]\protect\hypertarget{def-free-pixel-by-pixel}{}\label{def-free-pixel-by-pixel}
	
	For a given pixel-mesh-size \(\Mesh\) dividing \(\Duration\), the
	\emph{pixel-by-pixel interpolation for the free epidemic} interpolates
	between consecutive epochs \(\tau{=}0\) and \(\tau{=}1\) as follows.
	Suppose the epidemic at \algorithmictime \(0\) has \emph{deterministic}
	\State \((\old\InnovRem, \old\InnovInf, \old I_{0_{-}})\). The
	interpolation uses the \removal and \infection sweeps discussed above to
	place a free epidemic \((\new\InnovRem, \new\InnovInf, \new I_{0_{-}})\)
	at \algorithmictime \(1\), using an \ExtendedInnovation \\
	\((\free\InnovRem, \free\InnovInf, \free\InnovU,
	\free\InnovMarks)\).
	
	\begin{enumerate}
		\def\labelenumi{\arabic{enumi}.}
		\item
		\textbf{The \removals sweep.} \label{item-free-removals-sweep} Iterate
		through \(1\)-pixels of \removals (\(\prec\)-order): for each
		\(1\)-\Pixel \(\pixel\) in turn, define \({}^{+}\InnovRem(\pixel)\) to
		be the result of replacing \(\old\InnovRem(\pixel)\) by
		\(\free\InnovRem(\pixel)\). We arrive at \({}^{+}\InnovRem\) via a
		sequence of \(\Duration/\Mesh\) interpolants of the form
		\begin{equation}\protect\phantomsection\label{eq-sweep-1-free}{
				\left(\bigsqcup_{\text{\(1\)-pixels }\pixel'\preceq\pixel}
				{}^{+}\InnovRem(\pixel')\right)
				\sqcup
				\left(\bigsqcup_{\text{\(1\)-pixels }\pixel'\succ\pixel}
				\old\InnovRem(\pixel')\right)
				=
				{}^{+}\InnovRem[0,r\Mesh)\sqcup \old\InnovRem[r\Mesh,\Duration)
				\,.
		}\end{equation}
		\item
		\textbf{Resample \removal marks.} \label{item-free-re-sample-marks}
		Removal incident times in the marked Poisson point process
		\(\free\InnovRem\) are almost surely disjoint from those for the
		initial \(\old\InnovRem\). Use \(\free\InnovMarks\) to associate a
		re-marked \(\widetilde{z}\) to every \removal incident
		\(z\in\old\InnovRem\sqcup\free\InnovRem\), working in \(\prec\)-order.
		Iterate again through \(1\)-pixels of \removals (\(\prec\)-order): for
		each \(1\)-\Pixel \(\pixel\) in turn, define \(\new\InnovRem(\pixel)\)
		to be the result of replacing \({}^{+}\InnovRem(\pixel)\) by
		\(\{\widetilde{z}:z\in{}^{+}\InnovRem(\pixel)\}\).
		\item
		\textbf{The \infections sweep.} \label{item-free-infections-sweep}
		Iterate through \(3\)-pixels of \infections \(\pixel\) in
		\emph{reverse} \(\prec\)-order: for each \(3\)-pixel in turn, define
		\(\new\InnovInf(\pixel)\) to be the result of replacing
		\(\old\InnovInf(\pixel)\) by \(\free\InnovInf(\pixel)\).\\
		We arrive at \(\new\InnovInf\) via a sequence of
		\(\binom{\Population}{2}\Duration/\Mesh\) interpolants of the form
		\begin{equation}\protect\phantomsection\label{eq-sweep-2-free}{
				\left(\bigsqcup_{\text{\(3\)-pixels }\pixel'\succeq\pixel}
				\new\InnovInf(\pixel')\right)
				\sqcup
				\left(\bigsqcup_{\text{\(3\)-pixels }\pixel'\prec\pixel}
				\old\InnovInf(\pixel')\right)\,.
		}\end{equation}
		\item
		\textbf{Update initial number of \infectives.}
		\label{item-update-free-initial} Use \(\free\InnovU\) to generate a
		new number \(\free I_{0_{-}}\) of initial infectives in a manner that
		respects reversibility, and define \(\new I_{0_{-}}\) to be the result
		of replacing \(\old I_{0_{-}}\) by \(\free I_{0_{-}}\). The free
		\SIR epidemic at \algorithmictime \(1\) is produced from
		\(\new\InnovRem\) and \(\new\InnovInf\), started at the initial
		\processstate \((\Population{-}\new I_{0_{-}}, \new I_{0_{-}}, 0)\).
	\end{enumerate}
	
\end{definition}

Direct arguments show that the procedure of
Definition~\ref{def-free-pixel-by-pixel} generates free \SIR epidemics:

\begin{lemma}[``Pixel-by-pixel'' interpolation delivers
	\SIR epidemics]\protect\hypertarget{lem-free-pixel-by-pixel}{}\label{lem-free-pixel-by-pixel}
	
	~
	
	\begin{enumerate}
		\def\labelenumi{\arabic{enumi}.}
		
		\item
		The epidemic produced at \algorithmictime \(1\) using the construction
		of Definition~\ref{def-free-pixel-by-pixel}, with initial
		\processstate \((\Population{-}\new I_{0_{-}}, \new I_{0_{-}}, 0)\),
		is independent of the starting epidemic at \algorithmictime \(0\) and
		is indeed a free \SIR epidemic with \(\new I_{0_{-}}\) initial
		infectives.
		\item
		Suppose the initial epidemic for the
		Definition~\ref{def-free-pixel-by-pixel} construction is a free \SIR,
		whose \State \((\old\InnovRem, \old\InnovInf, \old I_{0_{-}})\) has
		the same distribution as
		\((\free\InnovRem, \free\InnovInf, \free I_{0_{-}})\). Intermediate
		interpolants in this construction (first using the various
		interpolants of \removals at (\ref{eq-sweep-1-free}), and then using
		the various interpolants of \infections at (\ref{eq-sweep-2-free})),
		are \emph{not} independent, but are individually free \SIR with the
		same distribution.
	\end{enumerate}
	
\end{lemma}

\begin{proof}
	\leavevmode
	
	\begin{enumerate}
		\def\labelenumi{\arabic{enumi}.}
		\item
		This is immediate from the construction of
		Definition~\ref{def-free-pixel-by-pixel}, ending with an epidemic
		based on marked Poisson patterns \(\free\InnovRem, \free\InnovInf\)
		and initial
		\processstate \((\Population{-}\free I_{0_{-}}, \free I_{0_{-}}, 0)\)
		independent of the starting epidemic at \algorithmictime \(0\).
		\item
		Referring to the details of the construction in
		Definition~\ref{def-free-pixel-by-pixel}, at any step before the final
		one the collection of \removals is distributed as \(\old\InnovRem\)
		while the collection of \infections is distributed as
		\(\old\InnovInf\) and the initial \processstate is distributed as
		\((\Population{-}\old I_{0_{-}},\old I_{0_{-}}, 0)\).
	\end{enumerate}
	
\end{proof}

Crucially, independence of sampling and of Poisson point process
increments (and reversibility of the mechanism of resampling
\(I_{0_{-}}\)) means that the move from an interpolant to its
\(\prec\)-successor in the above respects detailed balance. So the
\Ansatz applies. Condition on there being \cremovals precisely at
\(t_1{<\ldots<}t_\TotalRemovals\) in \([0,\Duration)\), and choose an
initial \State which delivers an epidemic for which this is true. The
following modified construction interpolates between consecutive epochs
\(\tau{=}0\) and \(\tau{=}1\) while preserving the \cremoval times.

\begin{definition}[``Pixel-by-pixel'' interpolation for the conditioned
	case]\protect\hypertarget{def-conditioned-pixel-by-pixel}{}\label{def-conditioned-pixel-by-pixel}
	
	As before, fix a pixel-mesh-size \(\Mesh\) such that \(\Duration/\Mesh\)
	is a positive integer. Suppose the initial \State 
	\((\old\InnovRem, \old\InnovInf, \old I_{0_{-}})\) delivers an epidemic
	with \cremovals at times \(t_1{<\ldots<}t_\TotalRemovals\) in
	\([0,\Duration)\) and initial \processstate determined by
	\(\old I_{0_{-}}\). Let
	\((\free\InnovRem, \free\InnovInf,\free\InnovU, \free\InnovMarks)\) be
	an independent \ExtendedInnovation. The \emph{pixel-by-pixel
		interpolation for the conditioned epidemic} modifies the construction in
	Definition~\ref{def-free-pixel-by-pixel} by treating as \emph{proposals}
	each replacement of a pixel, each resampling of marks for a \(1\)-pixel,
	and the final resampling of the initial number of \infectives. Each
	proposal is considered in order, and the change is accepted if the
	interpolant immediately following the update has \cremovals precisely at
	\(t_1{<\ldots<}t_\TotalRemovals\); if the conditioning is violated then
	the proposal is rejected, and the previous value retained.
	
\end{definition}

\begin{remark}
	In both the free epidemic and conditioned case, interpolants could be
	located in continuous \algorithmictime, using increments obtained from
	scaled process-times of changed \Pixel representatives. However we do
	not need this refinement.
	
	\label{rem-location-interpolants-2}
	
\end{remark}

\begin{remark}
	These direct arguments also apply to modifications of
	Definition~\ref{def-conditioned-pixel-by-pixel} in which any or all of
	the four steps (as in Definition~\ref{def-free-pixel-by-pixel}) are
	replaced by a number of repetitions of the step in question using
	independent randomness; the \Ansatz still applies. Multiple repetitions
	of the first three steps will not be statistically distinguishable from
	the Definition~\ref{def-conditioned-pixel-by-pixel} construction:
	however multiple repetitions of stage \eqref{item-update-free-initial}
	will make a difference under conditioning if generation of
	\(\new I_{0_{-}}\) depends on the original \(\old I_{0_{-}}\) (for
	example if random walk Metropolis-Hastings is used for one or several of
	the repetitions); and this difference can significantly affect the rate
	of convergence to equilibrium.
	
	\label{rem-repetitions-under-conditioning}
	
\end{remark}

\begin{lemma}[]\protect\hypertarget{lem-conditioned-pixel-by-pixel}{}\label{lem-conditioned-pixel-by-pixel}
	
	In the construction described in
	Definition~\ref{def-conditioned-pixel-by-pixel}, suppose the initial
	\State is distributed as the \SIR epidemic conditioned to have
	\cremovals at process-times \(t_1{<\ldots<}t_\TotalRemovals\) in
	\([0,\Duration)\). Then interpolants are distributed as the same
	\SIR conditioned epidemic (but are not independent).
	
\end{lemma}

\begin{proof}
	The components of the Definition~\ref{def-free-pixel-by-pixel}
	construction individually satisfy detailed balance with respect to the
	law of the conditioned \SIR epidemic, so the \Ansatz can apply to each
	of the intermediate steps in the
	Definition~\ref{def-conditioned-pixel-by-pixel} procedure. Therefore
	these will still leave the law of the conditioned \SIR epidemic
	invariant. Therefore if the initial \State is distributed as the
	conditioned epidemic then the same will be true for all interpolants.
\end{proof}

\emph{However} Problem (A) above is still not fully addressed: if a
pixel contains \cremovals  then almost surely the first of the two
proposals of the \removals sweep (changing \removal times) will not
succeed! (The second of the two proposals, to change the \removal target
marks, would still have a chance of succeeding.) To deal finally with
Problem (A) we need to consider the limit as \(\Mesh\,{\to}\,0\) for
Definition~\ref{def-free-pixel-by-pixel} and
Definition~\ref{def-conditioned-pixel-by-pixel}. The argument works for
both free and conditioned \SIR epidemics. However the (unimportant) free
case is trivial: so consider the conditioned case.

First note that an initial
\State \((\old\InnovRem, \old\InnovInf, \old I_{0_{-}})\) yields an
\SIR epidemic conditioned to have \cremovals occurring precisely at
times \(t_1{<\ldots<}t_\TotalRemovals\) in \([0,\Duration)\). Let
\(\old\chi\) be the \chronology formed from
\(\old\InnovRem\sqcup \old\InnovInf\), and let \(\old\History\) be the
corresponding epidemic \history satisfying
\(\old\HistoryInit = (\Population{-}\old I_{0_{-}}, \old I_{0_{-}}, 0)\),
as in Definition~\ref{def-free-epidemic}. We can compute the
\validtrajectory \(\trajConditioned[\old\History]{z}\) at an incident
\(z\) using Definition~\ref{def-trajectory}; using Equation
\eqref{eq-trajLower-trajUpper} we see that \[
\trajConditionedLower[\old\History]{z} \quad\text{and}\quad \trajConditionedUpper[\old\History]{z}
\] respectively record the numbers of removed timelines and of
non-susceptible timelines in \(\old\History\) immediately following
incident \(z\). We now describe the limiting construction as
\(\Mesh\,{\to}\,0\).

\begin{definition}[``Two-sweeps'' construction for a conditioned
	epidemic]\protect\hypertarget{def-conditioned-two-sweeps}{}\label{def-conditioned-two-sweeps}
	
	Suppose an initial \State
	\((\old\InnovRem, \old\InnovInf, \old I_{0_{-}})\) yields an
	\SIR epidemic conditioned to have \cremovals occurring precisely at
	times \(t_1{<\ldots<}t_\TotalRemovals\) in \([0,\Duration)\). Given an
	\ExtendedInnovation 
	\((\free\InnovRem, \free\InnovInf, \free\InnovU ,\free\InnovMarks)\),
	let \(m_1{,\dots,}m_\TotalRemovals\) be the first \(\TotalRemovals\)
	independent uniform \(\{1{,\ldots,}\Population\}\)-valued marks from
	\(\free\InnovMarks\). The \emph{``two-sweeps'' construction} produces a
	new \State  \((\new\InnovRem, \new\InnovInf, \new I_{0_{-}})\) as
	follows:
	
	\begin{enumerate}
		\def\labelenumi{\arabic{enumi}.}
		\item
		\textbf{The \removals sweep.} \label{item-removals-sweep} Delete all
		\emph{in\activated} \removals in \(\old\InnovRem\) (i.e.~all incidents
		in \(\old\InnovRemR\)) and replace them by the subset of
		(in\activated) potential \removals in \(\free\InnovRem\), which is to
		say with targets sitting above all infected timelines in the initial
		epidemic: \[
		\new\InnovRemR \;=\; 
		\{
		\Removal\marked{\target}(t) \in\free\InnovRem 
		\,:\, 
		\target >
		\trajConditionedUpper[\old\History]{\Removal\marked{\target}(t)} 
		\}\,.
		\] Remark~\ref{rem-economize-innovations} notes a simple reduction of
		\(\free\InnovRem\) that is useful in implementations.
		\item
		\textbf{Resample \removal marks.} \label{item-re-sample-marks}
		Initialize \(\new\InnovRemC=\old\InnovRemC\). For each
		\emph{\activated}
		\removal \(\CRemoval\marked{\target}(t_r)\in\new\InnovRemC\) (for
		\(r=1,\ldots,\TotalRemovals\)), replace its previous target mark
		\(\target\) by \(m_r\) if the modified
		\removal \(z=\CRemoval\marked{m_r}(t_r)\) still lies on an infected
		timeline in the initial epidemic: that is, if \[
		\trajConditionedLower[\old\History]{z_{-}}
		\quad<\quad m_r \quad\leq\quad 
		\trajConditionedUpper[\old\History]{z_{-}}
		\,.
		\] This completes the specification of the new set of removals:
		\(\new\InnovRem = \new\InnovRemR\sqcup\new\InnovRemC\). Strictly
		speaking, the original epidemic \history \(\old\History\) is replaced
		by \(\remarked\old\History\), obtained by replacing each
		\cremoval \(z\in\old\InnovRemC\subseteq\old\History\) by the
		corresponding \cremoval from \(\new\InnovRemC\). The new \cremoval may
		occur either \(\prec\)-before or \(\prec\)-after the old, but at the
		same process-time with no intervening \activated incidents, so for all
		practical purposes the epidemic \history does not change. In
		particular \(\remarked\old\History\) continues to satisfy the
		conditioning, and for all \(z\in\old\History\) \[
		\begin{aligned}
			\trajConditionedLower[\old\History]{z} \quad&=\quad \trajConditionedLower[\remarked\old\History]{z'}
			\,,
			\\
			\trajConditionedUpper[\old\History]{z} \quad&=\quad \trajConditionedUpper[\remarked\old\History]{z'}
			\,,
		\end{aligned}
		\] where \(z'\) is the re-marked \(z\) if \(z\) is a \cremoval, and
		otherwise \(z'=z\).
		\item
		\textbf{The \infections sweep.} \label{item-infections-sweep} Consider
		the \(\prec\)-ordered list \(\Chronology\) formed from
		\(\old\InnovInf\sqcup\free\InnovInf\). Initialize
		\(\new\InnovInf=\emptyset\) and iterate over \(z\in\Chronology\) in
		\emph{reverse} \(\prec\)-order as follows (if \(\Chronology\) is empty
		then there is nothing to be done; also
		Remark~\ref{rem-economize-innovations} notes a simple reduction of
		\(\free\InnovInf\)).
		
		\begin{enumerate}
			\def\labelenumii{(\alph{enumii})}
			
			\item
			\label{item-infections-sweep1} By construction \(z\) is the latest
			unconsidered incident in this iteration.
			\item
			\label{item-infections-sweep2} if \(z{\in}\old\InnovInf\), test
			whether the free epidemic generated by
			\(\old\InnovInf[0,z) \sqcup \new\InnovInf(z,\Duration)\) (together
			with \(\new\InnovRem\) and \(\old I_{0_{-}}\)) activates
			\removals precisely at times \(t_1{<\ldots<}t_\TotalRemovals\). If
			this is not the case (if deletion of the
			\infection \(z{\in}\old\InnovInf\) would break the conditioning)
			then \textbf{add} \(z\) to \(\new\InnovInf\).
			\item
			\label{item-infections-sweep3} if \(z{\in}\free\InnovInf\), test
			whether the free epidemic generated by
			\(\old\InnovInf[0,z) \sqcup \{z\} \sqcup \new\InnovInf(z,\Duration)\)
			activates \removals precisely at times
			\(t_1{<\ldots<}t_\TotalRemovals\). If this is the case (if addition
			of the new \infection \(z{\in}\free\InnovInf\) would maintain the
			conditioning) then \textbf{add} \(z\) to \(\new\InnovInf\).
			\item
			\label{item-infections-sweep4} In any case, continue to the next
			incident in \(\Chronology\) until the reverse-order iteration
			through \(\Chronology\) is complete.
		\end{enumerate}
		\item
		\textbf{Update initial number of \infectives.}
		\label{item-update-initial} Assess the proposal to replace
		\(\old I_{0_{-}}\) by \(\free I_{0_{-}}\), generated from
		\(\free\InnovU\) (and perhaps \(\old I_{0_{-}}\) if for example the
		update uses a random walk Metropolis method). If the epidemic based on
		\((\new\InnovRem, \new\InnovInf, \free I_{0_{-}}\)) still has
		\cremovals precisely at \(t_1{<\ldots<}t_\TotalRemovals\) then set
		\(\new I_{0_{-}}{=} \free I_{0_{-}}\): otherwise set
		\(\new I_{0_{-}}{=}\old I_{0_{-}}\).\\
		Note that the initial number of \infectives is changed only if the
		consequent epidemic \history \(\new\History\) still satisfies the
		conditioning.
	\end{enumerate}
	
\end{definition}

\begin{remark}
	Any in\activated removal with target \(\target\) which occurs later than
	the \cremoval at process-time \(t_\target\) can play no role in the
	epidemic; likewise for potential infections. Therefore in step
	\eqref{item-removals-sweep} (first part of \removals sweep) it suffices
	to consider
	\(\bigsqcup_{\target=2}^{\Population}\free\InnovRem\marked{\target}[0,t_\target)\)
	rather than \(\free\InnovRem\); and in step
	\eqref{item-infections-sweep} (\infections sweep) it suffices to
	consider
	\(\bigsqcup_{\target<\infectee}\free\InnovInf\marked{\target\to\infectee}[0,t_\target]\)
	rather than \(\free\InnovInf\). Additionally, any removals from
	\(\free\InnovRem\) with target mark in the infected zone would
	immediately be rejected, so need not be considered in step
	\eqref{item-removals-sweep}.
	
	\label{rem-economize-innovations}
	
\end{remark}

\begin{remark}
	The \twosweepsconstruction of
	Definition~\ref{def-conditioned-two-sweeps} uses the marks
	\(\free\InnovMarks\) only in step \eqref{item-re-sample-marks}, where
	only the \(\TotalRemovals\) \cremovals are considered and before
	conditioning the marks are distributed independently and uniformly over
	\(\{1,\ldots,\Population\}\). From now on \(\free\InnovMarks\) is taken
	to be a finite vector of fixed length \(\TotalRemovals\), containing
	integer entries each in the range \([1, \Population]\).
	
	\label{rem-simplify-innovations}
	
\end{remark}

\begin{remark}
	The \history \(\remarked\old\History\) satisfies the conditioning at the
	start of the iteration through \(\Chronology\) in step
	\eqref{item-infections-sweep}: each sub-step then carries out a change
	only if there is still a \history which satisfies the conditioning.
	Consequently at least one possible epidemic \history survives step
	\eqref{item-infections-sweep}.
	
	\label{rem-at-least-one-history}
	
\end{remark}

The following result confirms that the above
\twosweepsconstruction preserves the distribution of a conditioned
\SIR epidemic, by showing it is the limit of the construction of
Definition~\ref{def-conditioned-pixel-by-pixel}.

\begin{theorem}[]\protect\hypertarget{thm-conditioned-two-sweeps}{}\label{thm-conditioned-two-sweeps}
	
	Suppose that an initial \State
	\((\old\InnovRem, \old\InnovInf, \old I_{0_{-}})\) yields an
	\SIR epidemic conditioned to have \removals occurring precisely at times
	\(t_1{<\ldots<}t_\TotalRemovals\) in \([0,\Duration)\). The output
	\((\new\InnovRem, \new\InnovInf, \new I_{0_{-}})\) of the
	\twosweepsconstruction in Definition~\ref{def-conditioned-two-sweeps} is
	stochastically equivalent to the \(\Mesh\,{\to}\,0\) limit of the
	pixel-by-pixel interpolation in
	Definition~\ref{def-conditioned-pixel-by-pixel}; in particular, the
	output also yields an \SIR epidemic conditioned on having \cremovals
	occurring precisely at times \(t_1{<\ldots<}t_\TotalRemovals\) in
	\([0,\Duration)\).
	
\end{theorem}

\begin{proof}
	The various point patterns (in the initial state and the extended
	innovation) are all locally finite and are each (locally finite) point
	processes on their own ground\(+\)mark spaces (if \infections) or ground
	spaces (if \removals). So there will be only finitely many points
	occurring before \(\Duration\). Let \(\delta^\text{rem}>0\) be the
	(random) minimum separation between the finite number of distinct
	potential \removal times in \([0,\Duration)\), and let
	\(\delta^\text{inf}>0\) be the (random) minimum separation between the
	finite number of distinct potential \infection times sharing the same
	target and infectee marks in \([0,\Duration)\) (noting that in the case
	of \infections there may be several different potential \infections
	occurring at a given time, but no two simultaneous infections will have
	the same target and infectee marks).
	
	If the pixel-mesh-size \(\Mesh\) is bounded above by
	\(\Mesh{<}\min\{\delta^\text{rem},\delta^\text{inf}\}\) then each
	individual \removal or \infection pixel contains either one or no
	incidents of the corresponding type (and marks, in the case of
	\infections). Thus in this case one \removal incident is \(\prec\)-less
	than another exactly when the same is true for their \(1\)-\Pixels, and
	similarly one \infection incident is \(\prec\)-less than another exactly
	when the same is true for their \(3\)-\Pixels.
	
	So once \(\Mesh{<}\min\{\delta^\text{rem},\delta^\text{inf}\}\) the
	procedures of working through \removal or \infection pixels in
	Definition~\ref{def-conditioned-pixel-by-pixel} amount to considering
	individual incidents of corresponding type: potential \removals first,
	using the \(\prec\)-order, and then potential \infections, using the
	reverse \(\prec\)-order.
	
	In the \removals sweep of
	Definition~\ref{def-conditioned-pixel-by-pixel}, the list of
	\cremoval times \(t_1{<\ldots<}t_\TotalRemovals\) is invariant
	throughout the iteration. Bearing in mind that no two \removals share
	the same time, it follows that a proposal to delete a \removal from
	\(\old\InnovRem\) will be accepted only when the removal is not
	\activated; otherwise the removal will be retained. Similarly, proposals
	to add removals from \(\free\InnovRem\) will be accepted only if they
	are not \activated, and this happens exactly when their targets are not
	infected timelines in the original epidemic. Taken together, these
	updates are equivalent to the \removals sweep of
	Definition~\ref{def-conditioned-two-sweeps}.
	
	At the next step, all inactivated \removals that have been introduced
	from \(\free\InnovRem\) must have random targets distributed uniformly
	over the non-infected timelines. Thus the proposal to re-mark uniformly
	(succeeding only if the re-mark is a non-infected timeline) results in a
	random target also distributed uniformly over the non-infected
	timelines. This is statistically the same as \emph{not} re-marking the
	newly introduced inactivated \removals. On the other hand the proposed
	re-mark of a \cremoval is accepted exactly when it lies on an infected
	timeline, and then the list of \cremoval times
	\(t_1{<\ldots<}t_\TotalRemovals\) remains unchanged. So step
	\eqref{item-re-sample-marks} of
	Definition~\ref{def-conditioned-two-sweeps} is statistically equivalent
	to the resampling of \removal marks in
	Definition~\ref{def-conditioned-pixel-by-pixel}.
	
	In the final two steps (updating infections and the number of initial
	infectives), for any sufficiently small pixel-mesh-size \(\Mesh\) the
	criteria for accepting proposals are identical in the ``pixel-by-pixel''
	interpolation and the ``two-sweeps'' algorithm: each proposal is
	accepted if and only if doing so preserves the \cremoval times. This
	completes the proof of the claim that the output of
	Definition~\ref{def-conditioned-two-sweeps} is stochastically equivalent
	to the \(\Mesh\,{\to}\,0\) limit of
	Definition~\ref{def-conditioned-pixel-by-pixel}.
	
	Finally, Lemma~\ref{lem-conditioning} implies there is a random
	\(\delta^\text{threshold}{>}0\) such that almost surely no two
	\removal and/or \infection incidents in an \SIR epidemic can occur
	within time \(\delta^\text{threshold}\) of each other. By
	Lemma~\ref{lem-conditioned-pixel-by-pixel}, for any pixel-mesh-size
	\(\Mesh\), the epidemic produced by
	Definition~\ref{def-conditioned-pixel-by-pixel} will have the required
	distribution. However as \(\Mesh\,{\to}\,0\) the probability
	\(\Prob{\delta^\text{threshold}{>}\Mesh}\to1\) (recall
	\(\delta^\text{threshold}\) is random and positive!). Thus for small
	enough \(\Mesh\), the process produced by
	Definition~\ref{def-conditioned-pixel-by-pixel} is the limit in
	probability of \SIR epidemics conditioned on having \cremovals occurring
	precisely at times \(t_1{<\ldots<}t_\TotalRemovals\) in
	\([0,\Duration)\). It follows that the process is also an \SIR epidemic
	conditioned on having \cremovals occurring precisely at times
	\(t_1{<\ldots<}t_\TotalRemovals\) in \([0,\Duration)\).
\end{proof}

\begin{remark}
	As before, the construction may be modified by replacing any or all of
	the four steps by a number of repetitions using independent randomness.
	Multiple repetitions of the first three steps will make no statistical
	difference, but repetition of the step \eqref{item-update-initial} can
	be advantageous for example if random walk Metropolis-Hastings is used
	to construct the proposal for some or all of the repetitions.
	Lemma~\ref{lem-initial-range} shows that step
	\eqref{item-update-initial} is straightforward, and thus multiple
	repetitions are computationally cheap, once \LFE and \NFZ (see below)
	have been computed.
	
	\label{rem-conditioned-repetitions}
	
\end{remark}

\subsection{Results and definitions for the ``two-sweeps''
	approach}\label{sec-results-and-definitions}

Evidently not all \infections in \(\new\InnovInf\) need be \activated;
those that are \activated must all infect different timelines:

\begin{lemma}[Infections \activated in an epidemic \history have
	different infectee
	marks]\protect\hypertarget{lem-infection}{}\label{lem-infection}
	
	In the incident list for an epidemic \history \(\HistoryList\), no two
	\infections (\activated since they are in \(\HistoryList\)) can infect
	the same timeline (equivalently, have the same infectee marks).
	
\end{lemma}

\begin{proof}
	This follows from the derivation of an epidemic from a \chronology,
	given in the construction of Definition~\ref{def-free-epidemic}. It is a
	consequence of the calculations of item (i) of that construction that a
	given timeline can never be infected more than once.
\end{proof}

\begin{definition}[Perpetuated and censored
	infections]\protect\hypertarget{def-perpetuated-censored-infections}{}\label{def-perpetuated-censored-infections}
	
	In the \infections sweep \eqref{item-infections-sweep2}
	
	\begin{enumerate}
		\def\labelenumi{(\alph{enumi})}
		
		\item
		an old \infection 
		\(z{=}\Infection\marked{\target\to\infectee}(t){\in}\old\InnovInf\) is
		said to be \emph{\perpetuated} if it is \emph{not} rejected;\\
		\item
		a new
		\infection \(z{=}\Infection\marked{\target\to\infectee}(t){\in}\free\InnovInf\)
		is said to be \emph{\censored} if it \emph{is} rejected.
	\end{enumerate}
	
\end{definition}

\begin{remark}
	In \Timelinespace diagrams, perpetuated infections are denoted by
	\PInfectionColor circles with inscription \(\PInfection\); censored
	infections are denoted by \CensoredInfectionColor circles with
	inscription \(\CensoredInfection\).
	
	\label{rem-perpetuated-censored-infections}
	
\end{remark}

\begin{lemma}[Two useful facts concerning
	\perpetuated \infections]\protect\hypertarget{lem-perpetuation}{}\label{lem-perpetuation}
	
	In Definition~\ref{def-conditioned-two-sweeps}:
	
	\begin{enumerate}
		\def\labelenumi{\arabic{enumi}.}
		
		\item
		All \perpetuated \infections belong to the \history incident list
		\(\old\HistoryList\) \label{item-perpetuated-infections1} of the
		previous epidemic;
		\item
		For any timeline, at most one \perpetuated \infection has this
		\label{item-perpetuated-infections2} timeline as its infectee mark.
	\end{enumerate}
	
\end{lemma}

\begin{proof}
	Assertion \ref{item-perpetuated-infections2} follows from assertion
	\ref{item-perpetuated-infections1} by Lemma~\ref{lem-infection}, so it
	suffices to prove assertion \ref{item-perpetuated-infections1}.
	
	Let \(z{\in}\old\InnovInf\) be a \perpetuated \infection  with infectee
	mark \(\infectee\), hence infecting timeline \(\infectee\). For this to
	happen, \(z\) would need to be \activated in the old epidemic. Deletion
	of \(z\) in \eqref{item-infections-sweep2} of
	Definition~\ref{def-conditioned-two-sweeps} would lead to some
	\cremoval \(\CRemoval\) not being \activated, and this \(\CRemoval\)
	would have to occur \(\prec\)-later than \(z\) and have target greater
	than or equal to \(\infectee\) (for otherwise \(\CRemoval\) would be
	\activated  by the activated \infection from \(\old\InnovInf\) that
	infected timeline \(\infectee{-}1\) and activated (z)).
	
	Suppose \(z'{\in}\old\InnovInf\) satisfies \(z'{\prec}z\) and has the
	same infectee mark \(\infectee\). If \(z'\) were \activated in the
	original epidemic then it would deliver a prior infection of timeline
	\(\infectee\) which would then ensure activation of \(\CRemoval\) even
	if \(z\) were deleted. Since \(z\) is \perpetuated, it follows that such
	a \(z'\) cannot be \activated. Therefore \(z\) has to be the first
	activated \infection to infect timeline \(\infectee\) in the original
	epidemic, and so must belong to the epidemic \history incident list
	\(\old\HistoryList\).
\end{proof}

An \infection in \(\remarked\old\HistoryList\) is \perpetuated exactly
when it \(\prec\)-precedes no activated \infection in \(\new\InnovInf\)
which would infect its infectee timeline, thus when it is a ``latest
feasible \infection''. Step \eqref{item-infections-sweep2} of
Definition~\ref{def-conditioned-two-sweeps} tests for perpetuation using
a separate check for each \infection in \(\remarked\old\HistoryList\);
each check involves construction of a separate epidemic. However latest
feasible \infections can be efficiently characterised by a single
recursion over reverse process-time. Indeed, consider the latest
feasible \infection \(u_{r}\) of a timeline \(r{\leq}\TotalRemovals\).
Then \(u_r\) has to be the \(\prec\)-latest \infection with infectee
\(r\) such that

\begin{enumerate}
	\def\labelenumi{(\alph{enumi})}
	
	\item
	\(u_r{=}\Infection\marked{\target\to r}(t){\preceq}z_{r}\), for
	\(z_{r}\) the \cremoval applying to timeline \(r\) (since \(u_r\)
	would never infect timeline \(r\) were timeline \(r\) to be previously
	removed), and
	\(\trajConditionedLower[\remarked\old\History]{u_{r}}{<}\target\)
	(otherwise \(u_r\) could not be \activated);
	\item
	and (if \(r{<}\TotalRemovals\)) also \(u_r{\preceq}u_{r{+}1}\), for
	\(u_{r{+}1}\) the latest feasible \infection of timeline \(r{+}1\)
	(since infetion of timeline \(r{+}1\) requires earlier infection of
	timeline \(r\)).
\end{enumerate}

Note that if \(r{=}\TotalRemovals\) then no higher timelines need to be
infected, so (b) is not required. The following definition describes
this recursion in reverse process-time.

\begin{definition}[Recursive definition of the ``latest feasible
	epidemic''
	\LFE]\protect\hypertarget{def-LFE-recursive}{}\label{def-LFE-recursive}
	
	Consider the list of \cremovals 
	\(z_1{\preceq}\ldots{\preceq}z_\TotalRemovals{\in}\remarked\old\HistoryList\)
	corresponding to the \cremoval times
	\(t_1{<}\ldots{<}t_\TotalRemovals\). The list of ``latest feasible
	\infections''
	\(\ldots{\prec}u_{\TotalRemovals-1}{\prec}u_{\TotalRemovals}\), with
	\(u_r\) infecting timeline \(r\) (thus ensuring activation of all
	\cremovals) is defined recursively by \[
	\begin{aligned}
		u_{\TotalRemovals} \quad&=\quad 
		\sup\left\{u=\Infection\marked{\target\to\TotalRemovals}(t)\in\new\InnovInf[0,z_{\TotalRemovals}]
		\;:\;
		\trajConditionedLower[\remarked\old\History]{u}<\target
		\right\}
		\\
		& \text{ and, for } r<\TotalRemovals, \text{ while the supremum is over a non-empty set,}\\
		u_{r}               \quad&=\quad
		\sup\left\{u=\Infection\marked{\target\to r}(t)\in\new\InnovInf[0,z_{r}\wedge u_{r+1}]
		\;:\;
		\trajConditionedLower[\remarked\old\History]{u}<\target
		\right\}
		\,.
	\end{aligned}
	\] This recursion in reverse process-time ceases at \(r_0\), say, if the
	defining supremum is empty for smaller \(r\) (so \(r_0>1\): note that
	\(r_0{>}2\) is entirely possible; set \(r_0{=}\TotalRemovals\) if the
	supremum defining \(u_\TotalRemovals\) is empty). By construction
	\(u_{r_0}{\prec}\ldots{\prec}u_{\TotalRemovals}\) together with
	\(z_1{\prec}\ldots{\prec}z_\TotalRemovals\) comprise a list of incidents
	which together with the initial \processstate
	\((\Population{-}r_0{+}1,r_0{-}1,0)\) actually forms a valid \history:
	the \LFE (Latest Feasible Epidemic). It is convenient to set
	\(\LFE(0_-){=}r_0{-}1\).
	
\end{definition}

\begin{figure}
	
	\centering{
		
		\centering{
			
			\includegraphics[width=0.8\linewidth,height=\textheight,keepaspectratio]{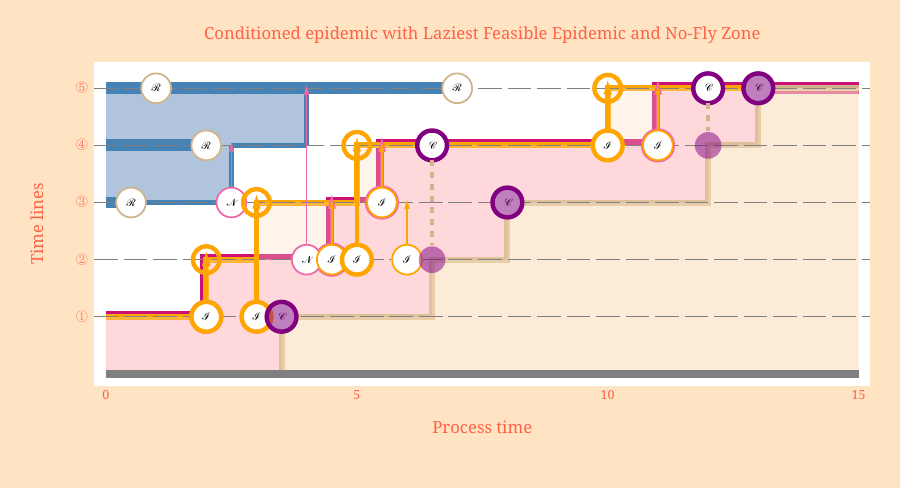}
			
		}
		
		\subcaption{\label{fig-NFZ-LFE}Infection transmission path for epidemic
			(orange), \LFE (dark red), and \NFZ (blue).}
		
		\centering{
			
			\includegraphics[width=0.8\linewidth,height=\textheight,keepaspectratio]{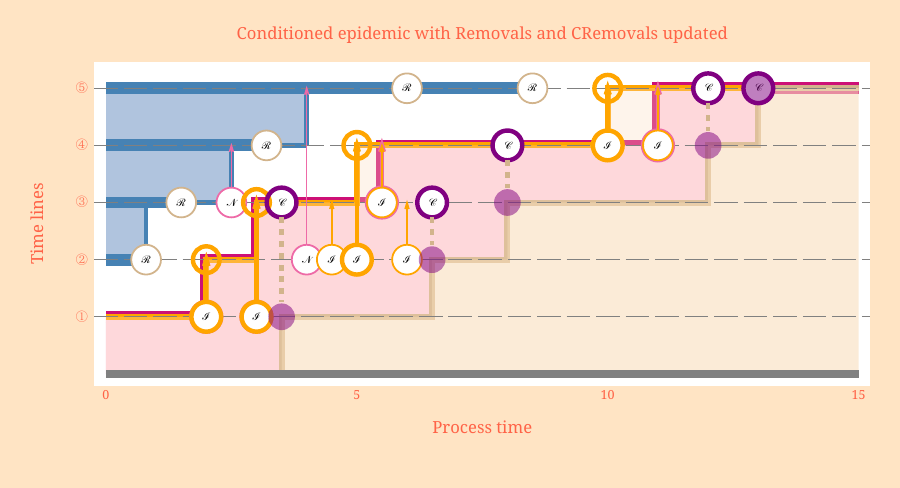}
			
		}
		
		\subcaption{\label{fig-update-removals}Update: remove (inactivated)
			\removals, add new potential \removals, update \cremoval targets.}
		
		\centering{
			
			\includegraphics[width=0.8\linewidth,height=\textheight,keepaspectratio]{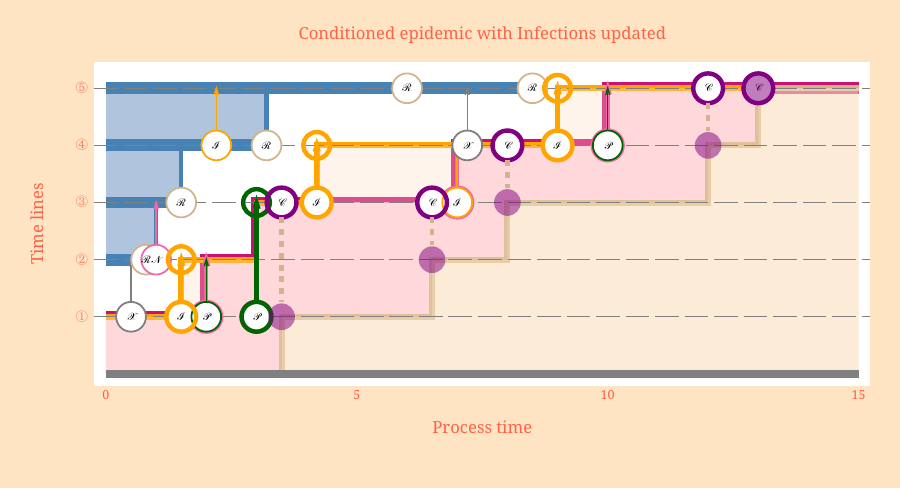}
			
		}
		
		\subcaption{\label{fig-update-infections}Propose new \infections (some
			old infections perpetuated, some new infections violate \NFZ so
			censored).}
		
	}
	
	\caption{\label{fig-illustration}Illustration of Latest Feasible
		Epidemic (\LFE) and No-Fly Zone (\NFZ) under updating.}
	
\end{figure}

Figure~\ref{fig-NFZ-LFE} illustrates the \LFE for a given set of removal
and infection incidents.

The validity of \(\remarked\old\History\) ensures that
\(r{\leq}\trajConditionedUpper[\remarked\old\History]{u_{r}}\) (for
otherwise timeline \(r\) would not be infected by any \infection in
\(\remarked\old\HistoryList\subseteq\new\InnovInf\) which
\(\prec\)-preceded \(u_r\), and this together with the definition of
\(u_r\) would mean the \cremoval  \(z_r\) could not be infected by
\(\remarked\old\History\)). Note that ``latest feasible \infections''
which are \emph{not} \perpetuated from \(\remarked\old\History\) must
lie on or below the epidemic path of \(\remarked\old\History\). In
particular, the inactivated \removals of \(\new\InnovRemR\) do not
affect the \LFE.

Another recursion in reverse process-time can be used to determine
efficiently which \infections from \(\free\InnovInf\) are to be censored
as in step \eqref{item-infections-sweep3} of
Definition~\ref{def-conditioned-two-sweeps}. The key concept is the
``no-fly zone'', a region of \Timelinespace \(\TimeLineSpace\) selected
by the requirement, \infection of a point in the no-fly zone will lead
to \activation of a \removal in \(\new\InnovRemR\).

First define the ``core no-fly zone''
\begin{equation}\protect\phantomsection\label{eq-core-NFZ}{
		\NFZ_0 \quad=\quad
		\bigcup_{\Removal\marked{\target}(t)\in\new\InnovRemR}
		[0,t]\times\{\target, \target{+}1, \ldots\}
}\end{equation} as the union of timeline segments in
\Timelinespace determined as the segments lying above and to the left of
the various \removals in \(\new\InnovRemR\). Certainly all these
\removals must remain in\activated.

The ``core no-fly zone'' \(\NFZ_0\) has to be enlarged to the full
no-fly-zone by including the \Timelinespace region connected to
\(\NFZ_0\) using sequences of un-censored \infections from
\(\new\InnovInf\): this is defined recursively in
Definition~\ref{def-NFZ-recursive}. (Step \eqref{item-infections-sweep2}
of Definition~\ref{def-conditioned-two-sweeps} then implies that
censored \infections from \(\free\InnovInf\) are precisely those
\infections  connecting the \(\remarked\old\History\) trajectory to the
full no-fly-zone.)

\begin{definition}[Recursive definition of ``no-fly zone''
	boundary]\protect\hypertarget{def-NFZ-recursive}{}\label{def-NFZ-recursive}
	
	Initialize \(\NFZ_+{=}\new\InnovRemR\) (a point-set in \Timelinespace).
	Iterate over
	\(z{=}\Infection\marked{\target\to\infectee}(t){\in}\free\InnovInf\) in
	reverse \(\prec\)-order:
	
	\begin{enumerate}
		\def\labelenumi{\arabic{enumi}.}
		\item
		If there is an inactivated \(\Removal\marked{\infectee}(w)\in\NFZ_+\)
		with \(t{\leq}w\) (so not earlier than \(z\), and target \(\infectee\)
		equalling the infectee mark of \(z\)) then \activation of \(z\) would
		lead to \activation of \(\Removal\marked{\infectee}(w)\), so
		
		\begin{enumerate}
			\def\labelenumii{(\alph{enumii})}
			\item
			if \label{item-NFZ-recursive1}
			\(\trajConditionedLower[\remarked\old\History]{z_-}\;{<}\;\target \; {\le}\;
			\trajConditionedUpper[\remarked\old\History]{z_-}\; {=} \; \infectee{-}1\)
			then \(z\) is marked as a \censored \infection, and \(\NFZ_+\) is
			not adjusted;
			\item
			otherwise, add a new \emph{virtual}
			\removal \(\Removal\marked{\infectee{-}1}(t)\) to \(\NFZ_+\),
			\label{item-NFZ-recursive2} (so \activation of the new virtual
			\removal would correspond directly to \activation of \(z\) hence
			\activation of \(\Removal\marked{\infectee}(w)\)).
		\end{enumerate}
		\item
		Now continue to the next \(z\in\free\InnovInf\).
	\end{enumerate}
	
	The final set of incidents \(\NFZ_+\) now defines the \emph{no-fly zone
		boundary} \(\NFZBoundary\) by \[
	\NFZBoundary(z) \quad = \quad \min\{\infectee\,:\, \text{ there is } w{=}\Removal\marked{\infectee} \in
	\NFZ_+ \text{ with } z{\preceq w}\}\,.
	\] Here \(z\) is any incident in \(\{0_-\}\sqcup\Chronology\) (using the
	natural convention that \(\min\emptyset = \infty\)).
	
\end{definition}

The no-fly zone boundary \(\NFZBoundary(z)\) is thus the lowest timeline
\(\infectee\) on which there is a removal
\(\Removal\marked{\infectee}\), whether an unconditioned \removal or a
virtual \removal (as in case \eqref{item-NFZ-recursive2} above),
occurring no earlier than \(z\). Note that the new virtual
\removals introduced in case \eqref{item-NFZ-recursive2} simply
anticipate the effect of the \removals in \(\new\InnovRemR\) by
intercepting lines of \infection that would otherwise eventually
intersect \(\NFZ_0\) and thus reach an inactivated \removal in
\(\new\InnovRemR\). The no-fly zone \NFZ is the region of
\Timelinespace lying above its boundary \(\NFZBoundary(z)\):
\begin{equation}\protect\phantomsection\label{eq-NFZ}{
		\NFZ\quad=\quad
		\bigcup_{\Removal\marked{\target}(t)\in\NFZ_+}
		[0,t]\times\{\target, \target{+}1, \ldots\}
}\end{equation}

Figure~\ref{fig-NFZ-LFE} illustrates both \LFE and \NFZ  for a given set
of removal and infection incidents. Figure~\ref{fig-update-removals}
demonstrates the effect of updating \removals and \cremoval targets.
(Note the \LFE does not change during the initial update of potential
removals, but does change here when the first \cremoval has its mark
updated from timeline 1 to 3.) Figure~\ref{fig-update-infections} shows
the subsequent effect of updating \infections: note the infections
belonging to the previous \history which have to be perpetuated during
this update, in order to ensure infection of timelines 2 and 3.

Neither of the recursive definitions \ref{def-LFE-recursive} and
\ref{def-NFZ-recursive} make reference to the initial number of
infectives \(\old I_{0_-}\) and \(\new I_{0_-}\). The possible range of
initial values of new epidemics satisfying the conditioning is
determined by \(\LFE\) and \(\NFZ\) measured at the initial
process-time:

\begin{lemma}[Initial numbers of infectives and \LFE and
	\NFZ]\protect\hypertarget{lem-initial-range}{}\label{lem-initial-range}
	
	Suppose the ``two-sweeps'' construction of
	Definition~\ref{def-conditioned-two-sweeps} produces the
	\State \((\new\InnovRem, \new\InnovInf, \new I_{0_{-}})\), with
	\cremoval set \(\new\InnovRemC\) and inactivated \removal set
	\(\new\InnovRemR\). Consider an epidemic generated by
	Definition~\ref{def-free-epidemic} based on the \State
	\((\new\InnovRem, \new\InnovInf, i_{0_{-}})\) with initial
	\processstate   \((S_{0_-}{=}\Population-i_{0_-},i_{0_-},R_{0_-}{=}0)\)
	(varying the initial number \(i_{0_-}\) of infectives).
	
	\begin{enumerate}
		\def\labelenumi{\arabic{enumi}.}
		\item
		If \(i_{0_-}{<}\LFE(0_{-})\) then then the resulting epidemic will
		\emph{fail} to \activate at least one \cremoval in \(\new\InnovRemC\);
		\item
		If \(i_{0_-}{\geq}\NFZBoundary(0_{-})\) then the resulting epidemic
		will \activate at least one \removal in \(\new\InnovRemR\) (which
		should not have been \activated);
		\item
		If \(\LFE(0_{-}){\leq}i_{0_-}{<}\NFZBoundary(0_{-})\) then the
		resulting epidemic \activates all \cremovals in \(\new\InnovRemC\) and
		will not \activate any \removals in \(\new\InnovRemR\).
	\end{enumerate}
	
\end{lemma}

\begin{proof}
	This follows from the recursive constructions of
	Definition~\ref{def-LFE-recursive} and
	Definition~\ref{def-NFZ-recursive}:
	
	\begin{enumerate}
		\def\labelenumi{\arabic{enumi}.}
		\item
		Suppose \(i_{0_-}{<}\LFE(0_{-})\). Considering the recursion in
		Definition~\ref{def-LFE-recursive}, either the \infection of timeline
		\(i_{0_-}{+}1\) will fail to \activate the \cremoval on timeline
		\(i_{0_-}{+}1\) or it will fail to \activate the
		\infection \(u_{i_{0_-}{+}2}\); in the second case the recursion means
		this failure will propagate till eventually there is a failure to
		\activate a \cremoval;
		\item
		If \(i_{0_-}{\geq}\NFZBoundary(0_{-})\) then the evolving epidemic
		will eventually \activate a \removal from \(\new\InnovRemR\), either
		directly, or \emph{via} one or more \infections corresponding to added
		virtual removals as in part \ref{item-NFZ-recursive2} of
		Definition~\ref{def-NFZ-recursive};
		\item
		If \(\LFE(0_{-}){\leq}i_{0_-}{<}\NFZBoundary(0_{-})\) then
		
		\begin{enumerate}
			\def\labelenumii{(\alph{enumii})}
			\item
			the sequence of \infections 
			\(u_{i_{0_-}{+}1}{,}\ldots{,}u_\TotalRemovals\) (from
			Definition~\ref{def-LFE-recursive}) will act as backups to ensure
			all \cremovals are \activated;
			\item
			since \infections reaching the \NFZ have been censored (part
			\ref{item-NFZ-recursive1} of Definition~\ref{def-NFZ-recursive}),
			there is no way for the epidemic to \activate any \removals in
			\(\new\InnovRemR\).
		\end{enumerate}
	\end{enumerate}
	
\end{proof}

Thus \eqref{item-update-initial} of
Definition~\ref{def-conditioned-two-sweeps} can be implemented simply as
follows: use \(\free\InnovU\) to generate a proposal for
\(\new I_{0_-}\) (possibly using \(\old I_{0_-}\)) in a manner that
would preserve the specified prior distribution for the initial number
of infectives in the case of the free epidemic (with appropriate
modifications if step \eqref{item-update-initial} is repeated as
mentioned in Remark~\ref{rem-conditioned-repetitions}); accept this
proposal exactly when
\(\LFE(0_{-}){\leq}\new I_{0_-}{<}\NFZBoundary(0_{-})\) and otherwise
retain \(\old I_{0_-}\). (Note that extra monotonicity constraints on
the proposal mechanism will be required when implementing \CFTP.)

The final result of this section demonstrates that repeated application
of the \twosweepsconstruction produces convergence in distribution to
the conditioned \SIR epidemic distribution.

\begin{theorem}[The ``two-sweeps'' construction converges to the
	conditional
	\SIR epidemic.]\protect\hypertarget{thm-convergence}{}\label{thm-convergence}
	
	The result of iterating the construction given in
	Definition~\ref{def-conditioned-two-sweeps} converges in distribution to
	\(\pi_{|E}\), the distribution of the conditioned \SIR epidemic.
	
\end{theorem}

\begin{proof}
	Suppose that \cremovals occur at process-times
	\(t_1<\dots<t_\TotalRemovals\in[0,\Duration)\), for some
	\(\TotalRemovals{>}1\); the case when \(\TotalRemovals{=}1\) is trivial.
	Recall that if \(t_1{=}0\) (and thus \(R_0{=}1\)) then immediate
	extinction is ruled out by requiring \(I_{0_{-}}{>}R_{0}\). The proof is
	restricted to the case of new \(\free I_{0_{-}}\) being chosen by
	independence sampler, for which \(\free I_{0_{-}}{=}R_0+1\) is possible:
	straightforward modifications are required for more general
	\CFTP-compatible proposal mechanisms (see
	Remark~\ref{rem-small-set-with-initial-resampling}).
	
	The construction of Definition~\ref{def-conditioned-two-sweeps} has
	already been shown to leave invariant the distribution \(\pi_{|E}\) of
	the conditioned \SIR epidemic (see
	Theorem~\ref{thm-conditioned-two-sweeps}). We consider the \State-valued
	Markov chain produced by Definition~\ref{def-conditioned-two-sweeps}. By
	the convergence theory of Markov chains on general state-space, the
	theorem is proved if we can show the entire \State-space is a
	\(\pi_{|E}\)-positive-recurrent small set. As a small set, the
	\State-space has lag 3, and is based on 3 consecutive extended
	innovations which we now specify, and which are illustrated (when
	\(R_0=0\)) in Figure~\ref{fig-small-set}.
	
	Fix \(t_\text{small}\) to be the minimum of (a) one third of the
	smallest time between two consecutive \cremovals and (b) the first
	\emph{positive} \removal time (\(t_{R_0+1}\)): \[
	t_\text{small}\quad=\quad 
	\tfrac{1}{3}\left(
	t_{R_0+1} \wedge \min\{t_{\target{+}1}-t_{\target}
	\;:\;\target=R_0+1,\ldots, \TotalRemovals-1\}
	\right)\,.
	\]
	
	For \ExtendedInnovation 1 we require
	
	\begin{enumerate}
		\def\labelenumi{\arabic{enumi}.}
		
		\item
		No inactivated \removals;
		\item
		The new mark proposed for \(\target^\text{th}\) \cremoval (occurring
		at time \(t_\target\)) is \(\target\), for
		\(1{\leq}\target{\leq}\TotalRemovals\);
		\item
		There are only \(\TotalRemovals{-}R_0{-}1\) proposed \infections; one
		each \label{item-max-infections} occurring in
		\((t_\target-t_\text{small}, t_\target)\) with target \(\target\) and
		infectee \(\target{+}1\), for
		\(R_0{+}1{\leq}\target{<}\TotalRemovals\);
		\item
		The \(\free\InnovU\) component is such that the new proposal for
		\(\free I_{0_{-}}\) is the minimum possible
		(\(\free I_{0_{-}}{=}R_0{+}1\)).
	\end{enumerate}
	
	The new marks for the \cremovals will always be accepted. The new
	proposed \infections will be accepted, though in each case there may
	also be one \perpetuated \infection occurring between the proposed
	\infection and the corresponding \cremoval. After imposition of
	\ExtendedInnovation 1 there will be no other \infections.
	
	The \ExtendedInnovation 2 is a small modification of innovation 1;
	replace item \ref{item-max-infections} by the following:
	
	\begin{enumerate}
		\def\labelenumi{\arabic{enumi}.}
		\setcounter{enumi}{2}
		\item
		There are only \(\TotalRemovals{-}R_0{-}1\) proposed \infections; one
		each \label{item-max-infections2} occurring in \((0,t_\text{small})\)
		with target \(\target\) and infectee \(\target{+}1\), for
		\(R_0{+}1{\leq}\target{<}\TotalRemovals\), \infection time increasing
		monotonically with \(\target\);
	\end{enumerate}
	
	The new marks for the \cremovals will always be accepted. The new
	proposed \infections will be accepted, though for each \(\target\) (with
	\(R_0{+}1{\leq}\target{<}\TotalRemovals\)) there will also be one later
	\infection occurring in \((t_\target-t_\text{small}, t_\target)\). After
	imposition of \ExtendedInnovation 2 there will be no other \infections.
	
	The \ExtendedInnovation 3 is a small modification of innovation 2: in
	item \ref{item-max-infections2} replace \((0,t_\text{small})\) by
	\((t_\text{small}, 2 t_\text{small})\). After imposition of
	\ExtendedInnovation 3 the only remaining potential \infections will be
	those proposed in \ExtendedInnovation 3.
	
	\begin{figure}
		
		\begin{minipage}[t]{0.50\linewidth}
			
			\centering{
				
				{\includegraphics[width=\linewidth]{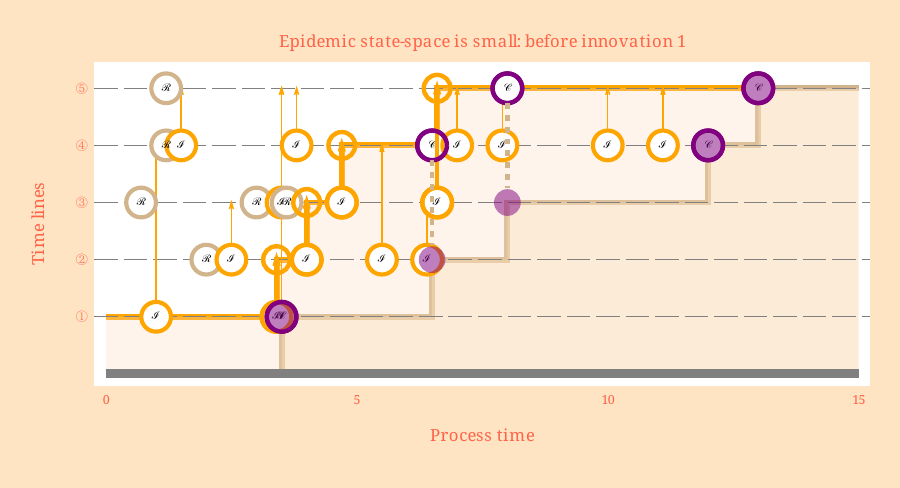}}
				
			}
			
			\subcaption{\label{fig-small-set1}Before 3 innovations.}
			
		\end{minipage}%
		\begin{minipage}[t]{0.50\linewidth}
			
			\centering{
				
				{\includegraphics[width=\linewidth]{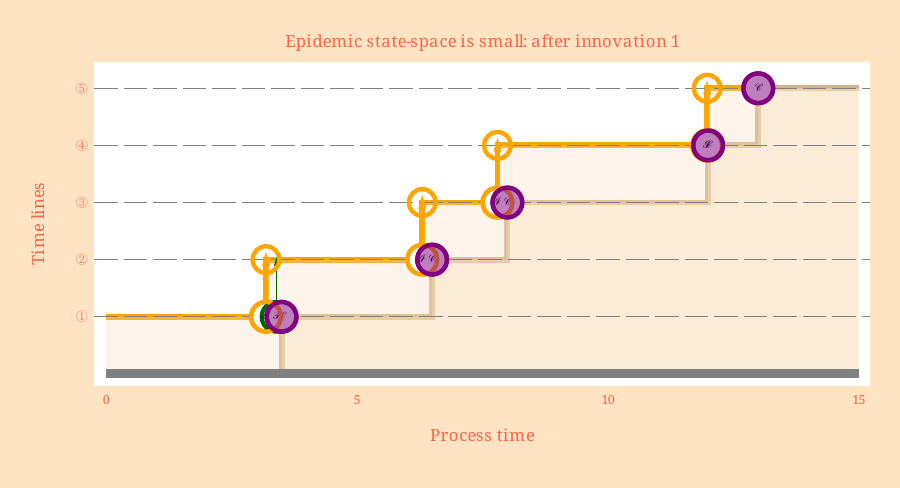}}
				
			}
			
			\subcaption{\label{fig-small-set2}After innovation 1. Note timeline 1
				perpetuation.}
			
		\end{minipage}%
		\newline
		\begin{minipage}[t]{0.50\linewidth}
			
			\centering{
				
				{\includegraphics[width=\linewidth]{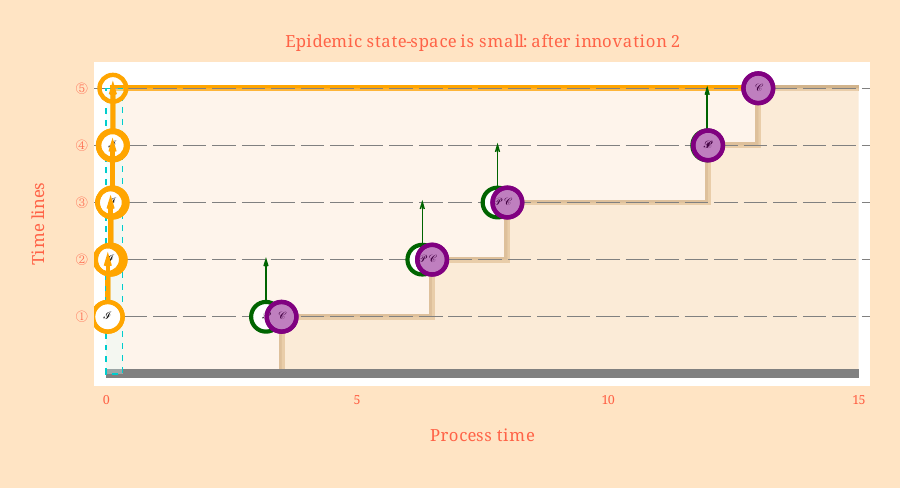}}
				
			}
			
			\subcaption{\label{fig-small-set3}After innovation 2. Note
				perpetuations.}
			
		\end{minipage}%
		\begin{minipage}[t]{0.50\linewidth}
			
			\centering{
				
				{\includegraphics[width=\linewidth]{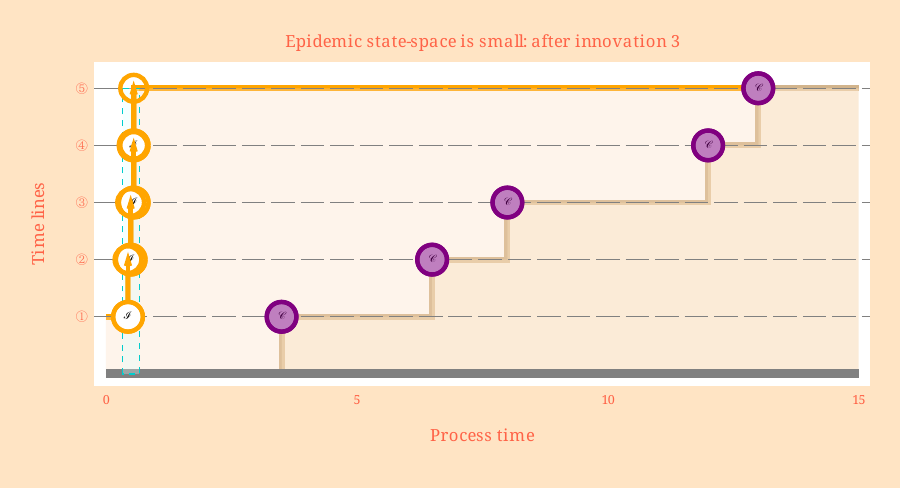}}
				
			}
			
			\subcaption{\label{fig-small-set4}After innovation 3.}
			
		\end{minipage}%
		
		\caption{\label{fig-small-set}The entire state-space of conditioned
			\SIR epidemic is small with lag 3.}
		
	\end{figure}%
	
	Whatever the prior \State of the Markov chain may be (summarized in the
	epidemic \history), the sequence of three proposals of the above form
	has a small but positive chance of being proposed \emph{independent} of
	the prior \State, and (conditional on the proposal of these specific
	three extended innovations) the result will then depend only on
	\ExtendedInnovation 3, hence will be independent of initial prior
	\State. It follows from this that the whole state-space forms a small
	set, and the whole state-space is automatically \(\pi_{|E}\)-positive
	recurrent. The theorem now follows from standard results from the theory
	of Markov chains on general state-spaces.
\end{proof}

\begin{remark}
	This result extends easily to the case when typical innovations\\
	\((\free\InnovRem, \free\InnovInf, \free\InnovU, \free\InnovMarks)\) of
	Definition~\ref{def-conditioned-two-sweeps} generate \(\free I_{0_{-}}\)
	as a draw from a fixed prior distribution. More general cases of
	\(\free I_{0_{-}}\) proposals, using Gibbs or Metropolis-Hastings
	resampling, can be covered by extending the lag of the small set from
	\(3\) to a positive integer \(r\) such that the result of \(r\)
	iterations has a small positive chance of resulting in a configuration
	of the kind illustrated in Figure~\ref{fig-small-set}: we omit details.
	
	\label{rem-small-set-with-initial-resampling}
	
\end{remark}

In fact Theorem~\ref{thm-convergence} suggests an \emph{impractical}
``small-set'' \CFTP following the ideas of Green \& Murdoch
\cite{GreenMurdoch-1998}, Murdoch \& Green
\cite{MurdochGreen-1998}. However in realistic problems
this ``small-set'' \CFTP will require a large amount of simulation
resource (because the small-set phenomenon has a very low probability of
occurring at any given time).

In the next section we show how monotonicity arguments apply to the
geometric constructions of \LFE and \NFZ which implement stages
\eqref{item-infections-sweep2} and \eqref{item-infections-sweep3} in
Definition~\ref{def-conditioned-two-sweeps}. This allows us to deduce a
monotonicity inherent in Definition~\ref{def-conditioned-two-sweeps},
which enables a \emph{practical} \CFTP algorithm.

\section{\texorpdfstring{\CFTP and
		Monotonicity}{and Monotonicity}}\label{sec-monotonicity-CFTP}

In order to analyze monotonicity under conditioning we need to compare
different \histories satisfying the conditioning. Here is some useful
terminology.

\begin{definition}[Chronologies, histories and
	conditioning]\protect\hypertarget{def-histories-and-conditioning}{}\label{def-histories-and-conditioning}
	
	Consider a sequence \(t_1{<}\ldots{<}t_\TotalRemovals\) of
	\cremoval times (a \emph{conditioning sequence}).
	
	\begin{enumerate}
		\def\labelenumi{\arabic{enumi}.}
		\item
		A \chronology \(\Chronology\) of incidents \emph{\respects} this
		conditioning sequence if it contains at least one \cremoval at each
		time \(t_i\), and has no \cremovals at other times.
		\item
		A \subchronology \(\Chronology_1\subset\Chronology\) is
		\emph{\conditioned} (with respect to this sequence of \cremoval times)
		if it contains precisely one \cremoval at each conditioning time
		\(t_i\).
		\item
		A \history constructed using a \conditioned sub-chronology is
		\emph{said to be \conditioned} (using this sequence of
		\cremoval times) if it \activates all \cremovals in the
		\subchronology and no other \removals.
	\end{enumerate}
	
\end{definition}

Note it is possible that \emph{no} \conditioned histories can use a
particular \conditioned sub-chronology!

Upper boundaries of removal regions will nearly agree for
\conditioned histories \(\History_1\) and \(\History_2\) which are both
based on a specified \chronology that \respects a given conditioning
sequence:

\begin{lemma}[Near-agreement of removed region boundaries for
	\conditioned histories.]\protect\hypertarget{lem-agreement-R-boundary}{}\label{lem-agreement-R-boundary}
	
	Consider a \chronology of incidents \(\Chronology\) that \respects the
	\cremoval time sequence \(t_1{<}\ldots{<}t_\TotalRemovals\), and
	\emph{two} \conditioned subchronologies
	\(\Chronology_1,\Chronology_2\subset\Chronology\). Consider two
	\conditioned histories \(\History_1\), respectively \(\History_2\),
	using \(\Chronology_1\), respectively \(\Chronology_2\), (perhaps with
	different initial conditions). Let \(u{\prec}v\) be a \SCRP: two
	\emph{distinct} \cremovals at a given \cremoval time \(t\) with
	\(u\in\Chronology_1\) and \(v\in\Chronology_2\) (or \emph{vice versa}).
	For any incident \(z{\in}\Chronology\) with \(u{\preceq}z{\prec}v\), \[
	\trajConditionedLower[\History_1]{z}
	-
	\trajConditionedLower[\History_2]{z}
	\quad=\quad
	\begin{cases}
		+1 & \text{ if } u \in \HistoryListMarked{1}\,,
		\\
		-1 & \text{ if } u \in \HistoryListMarked{2}\,.
	\end{cases}
	\] On the other hand, \(\trajConditionedLower[\History_1]{z}
	{=}
	\trajConditionedLower[\History_2]{z}\) if \(z\) does not lie in
	\emph{any} half-open \(\prec\)-interval derived from some \SCRP.
	
\end{lemma}

\begin{proof}
	The \(\prec\)-interval \([u,v)\) of disagreement for a
	\SCRP \(u{\prec}v\) is concentrated on a single instant of process-time
	(the relevant \cremoval time). Note that any incident \(z\) with
	\(u{\prec}z{\prec}v\) cannot be a \cremoval for either \(\History_1\) or
	\(\History_2\) (since neither \history can have more than one
	\cremoval at any \cremoval time), so it must be either a \removal which
	is not \activated by either \(\History_1\) or \(\History_2\), or an
	\infection.
	
	Induction over the underlying \chronology \(\Chronology\) shows that
	\(\trajConditionedLower[\History_1]{z}{=}\trajConditionedLower[\History_2]{z}\)
	\emph{except} for incidents \(z\) in the half-open \(\prec\)-intervals
	\([u,v)\subset\Chronology\) formed by \SCRPs. Note that there can be at
	most two \cremovals at each \(t_i\) and this implies that \SCRPs cannot
	overlap. Inductively,
	\(\trajConditionedLower[\History_1]{\cdot}{-}\trajConditionedLower[\History_2]{\cdot}{=}\pm1\)
	is constant in each such half-open \(\prec\)-interval with sign as
	specified in the statement of the lemma:
	
	\begin{enumerate}
		\def\labelenumi{(\alph{enumi})}
		\item
		there are no \removals at all before time \(0\), so
		\(\trajConditionedLower[\History_1]{0_-}=\trajConditionedLower[\History_2]{0_-}=0\):
		this establishes the inductive hypothesis at \(0_-\);
		\item
		at an incident which is an \infection (\activated or not) or an
		inactivated \removal, neither
		\(\trajConditionedLower[\History_1]{\cdot}\) nor
		\(\trajConditionedLower[\History_2]{\cdot}\) are altered, so this
		inductive step holds;
		\item
		Finally consider an incident \(u\) which is a \cremoval. If
		\(u \not\in \HistoryListMarked{1}\cup\HistoryListMarked{2}\) then it
		has no effect. If
		\(u \in \HistoryListMarked{1}\cap\HistoryListMarked{2}\) then the
		difference
		\(\trajConditionedLower[\History_1]{\cdot}-\trajConditionedLower[\History_2]{\cdot}\)
		is unchanged. Therefore it suffices to consider the effect of
		\SCRPs \(u{\prec}v\). As \SCRPs cannot overlap, the inductive
		hypothesis implies \(\trajConditionedLower[\History_1]{u_-}
		{=}\trajConditionedLower[\History_2]{u_-}\), so \[
		\trajConditionedLower[\History_1]{u}
		-\trajConditionedLower[\History_2]{u}
		\quad=\quad
		\begin{cases}
			+1 & \text{ if } 
			u \in \HistoryListMarked{1}\setdiff\HistoryListMarked{2}
			\,,
			\\
			-1 & \text{ if } 
			u \in \HistoryListMarked{2}\setdiff\HistoryListMarked{1}
			\,.
		\end{cases}
		\] Now \(u\) is the only activated \cremoval  from
		\(\HistoryListMarked{1}{\cup}\HistoryListMarked{2}\) in the half-open
		\(\prec\)-interval \([u,v)\), so if \(u{\preceq}z{\prec}v\) then
		\(\trajConditionedLower[\History_1]{z}{-}\trajConditionedLower[\History_2]{z}=
		\trajConditionedLower[\History_1]{u}{-}\trajConditionedLower[\History_2]{u}\).
		Since \(v\) is \activated by the \emph{other} history,
		\(\trajConditionedLower[\History_1]{v}-\trajConditionedLower[\History_2]{v}=0\)
		at the end of the \(\prec\)-interval \([u,v)\). So this inductive step
		processes the entire closed \(\prec\)-interval \([u,v]\).
	\end{enumerate}
	
	Thus the inductive argument shows that
	\(\trajConditionedLower[\History_1]{z}{=}\trajConditionedLower[\History_2]{z}\)
	\emph{except} for incidents falling within half-open \(\prec\)-intervals
	formed by \SCRPs, for which
	\(\trajConditionedLower[\History_1]{\cdot}{-}\trajConditionedLower[\History_2]{\cdot}{=}\pm1\)
	is constant as specified.
\end{proof}

\subsection{A partial order on conditioned
	histories}\label{sec-partial-order}

We now construct and investigate a partial order on
\conditioned histories based on upper boundaries of removed and infected
regions.

\begin{definition}[The partial ordering \(\trianglelefteq\) for
	\conditioned histories]\protect\hypertarget{def-history-ordering}{}\label{def-history-ordering}
	
	Let \(\Chronology\) be an overall \chronology (as described in
	Definition~\ref{def-free-epidemic}) that \respects the \cremoval time
	sequence \(t_1{<}\ldots{<}t_\TotalRemovals\), as specified in
	Definition~\ref{def-histories-and-conditioning}, and consider
	\conditioned histories \(\History_1,\History_2\) derived from (typically
	different) conditioned
	\subchronologies \(\Chronology_1,\Chronology_2\subset\Chronology\) with
	(often different) initial \processstates
	\(\HistoryInitMarked{1},\HistoryInitMarked{2}\). For
	\(z{\in}\{{0_-}\}{\sqcup}\Chronology\) we write
	\(\trajConditioned[\History_1]{z}
	\trianglelefteq
	\trajConditioned[\History_2]{z}\) if both of the following inequalities
	hold: \begin{align}
		&\trajConditionedLower[\History_1]{z} 
		\geq  \trajConditionedLower[\History_2]{z}
		\label{eq-cremoval-mark-ordering}
		&\text{(more removed individuals in \(\History_1\) at \(z\)),}
		\\  
		&\trajConditionedUpper[\History_1]{z} 
		\leq  \trajConditionedUpper[\History_2]{z}
		&\text{(fewer removed/infected individuals in \(\History_1\) at \(z\)).}
		\label{eq-pointwise-ordering}
	\end{align}
	
	Say \(\History_1\) \emph{is \dominated by} \(\History_2\) (write
	\(\History_1
	\trianglelefteq
	\History_2\)), if \(\trajConditioned[\History_1]{z}
	{\trianglelefteq}
	\trajConditioned[\History_2]{z}\) for all
	\(z{\in}\{{0_-}\}{\sqcup}\Chronology\).
	
\end{definition}

The ordering \(\History_1{\trianglelefteq}\History_2\) (also the notion
of \conditioned histories) always depends on the specified sequence of
\cremoval times \(t_1{<}\ldots{<}t_\TotalRemovals\). A more pedantic
notation would be
\(\History_1\,{\trianglelefteq_{t_1{<}\ldots{<}t_\TotalRemovals}}\,\History_2\),
but we suppress explicit reference to \(t_1, \ldots, t_\TotalRemovals\),
since the \(t_1, \ldots, t_\TotalRemovals\) are fixed once-for-all by
the imposed conditioning on \cremoval times.

To determine \(\History_1\trianglelefteq\History_2\), Inequalities
\eqref{eq-cremoval-mark-ordering} and \eqref{eq-pointwise-ordering} need
be verified only for
\(z{\in}\HistoryListMarked{1}{\cup}\HistoryListMarked{2}\), since the
trajectories of both \histories are determined by these \(z\) (see
Equation \eqref{eq-epidemic-trajectory}).

Also note that \(\History_1{\trianglelefteq}\History_2\) implies that
the value of \(I_{0_-}\) is not greater in \(\History_1\) than in
\(\History_2\). (Evaluate Inequality \eqref{eq-pointwise-ordering} at
\(z{=}0_-\).)

By Lemma~\ref{lem-agreement-R-boundary}, the lower boundary
\(\trajConditionedLower[\History]{\cdot}\) barely depends at all on the
\conditioned history \(\History\). Inequality
\eqref{eq-cremoval-mark-ordering} is actually an equality for any \(z\)
not contained in any half-open interval corresponding to a
\SCRP \(u{\prec}v\). Hence \(\History_1{\trianglelefteq}\History_2\) can
be interpreted as a statement that the epidemic corresponding to the
\(\trianglelefteq\)-lower \conditioned history \(\History_1\) spreads
through the population no faster than the epidemic corresponding to the
\(\trianglelefteq\)-higher \(\History_2\). Moreover,
\(u{\preceq}z{\prec}v\) with \(u{\in}\History_1\) and
\(v{\in}\History_2\) for a \SCRP \(u{\prec}v\) means \[
\trajConditionedLower[\History_1]{z} = \trajConditionedLower[\History_2]{z} + 1\,.
\] It follows that Inequality \eqref{eq-cremoval-mark-ordering} amounts
to requiring that each \cremoval in \(\History_1\) \(\prec\)-precedes
the corresponding \cremoval in \(\History_2\), and so cannot have a
greater target mark.

Anti-symmetry of \(\trianglelefteq\) holds since \conditioned histories
share \cremoval times:

\begin{lemma}[Anti-symmetry of the ordering \(\trianglelefteq\) for
	\conditioned histories]\protect\hypertarget{lem-anti-symmetry}{}\label{lem-anti-symmetry}
	
	Suppose the \chronology \(\Chronology\) \respects the sequence of
	\cremoval times \(t_1{<}\ldots{<}t_\TotalRemovals\) as in
	Definition~\ref{def-histories-and-conditioning}, with
	\conditioned subchronologies
	\(\Chronology_1,\Chronology_2\subseteq\Chronology\) leading to
	\conditioned histories \(\History_1,\History_2\) derived from
	\(\Chronology_1,\Chronology_2\). Then
	\(\History_1{\trianglelefteq}\History_2\) and
	\(\History_2{\trianglelefteq}\History_1\) implies that
	\(\History_1{=}\History_2\), and hence
	\(\trajConditioned[\History_1]{\Chronology}{=}\trajConditioned[\History_2]{\Chronology}\).
	
\end{lemma}

\begin{proof}
	If \(\History_1 \trianglelefteq \History_2\) and
	\(\History_2 \trianglelefteq \History_1\) then Inequality
	\eqref{eq-cremoval-mark-ordering} implies that the \cremovals of
	\(\History_1\) and \(\History_2\) located at the same \cremoval time
	\(t_a\) must have the same target mark and therefore have to be the same
	incident (recall Definition~\ref{def-total-ordering}: \(\prec\) is a
	total ordering of incidents). Thus \(\History_1\) and \(\History_2\)
	must share just one \cremoval at each \cremoval time \(t_a\). Moreover
	the conditioned \histories \(\History_1\) and \(\History_2\) can contain
	no other \removals. Thus \(\trajConditionedLower[\History_1]{\cdot}
	{=}\trajConditionedLower[\History_2]{\cdot}\).
	
	But Inequality \eqref{eq-pointwise-ordering} also implies that
	\(\trajConditionedUpper[\History_1]{\cdot}
	{=}\trajConditionedUpper[\History_2]{\cdot}\). So it follows from
	Lemma~\ref{lem-validity} that \activated\infections must also agree, and
	thus \(\History_1{=}\History_2\) as required.
\end{proof}

Consider, for a fixed \chronology \(\Chronology\) respecting the
sequence of \cremoval times \(t_1{<}\ldots{<}t_\TotalRemovals\), the
ensemble \(\SubSet{=}\SubSet(t_1{<}\ldots{<}t_\TotalRemovals)\) of all
\conditioned histories based on \conditioned subchronologies of
\(\Chronology\). This forms a \(\trianglelefteq\)-lattice:

\begin{theorem}[\(\SubSet(t_1{<}\ldots{<}t_\TotalRemovals)\) is a
	\(\trianglelefteq\)-lattice]\protect\hypertarget{thm-lattice-ordering}{}\label{thm-lattice-ordering}
	
	For any two
	\(\History_1,\History_2\in\SubSet{=}\SubSet(t_1{<}\ldots{<}t_\TotalRemovals)\)
	there exists a unique \(\trianglelefteq\)-maximum \(\History_{\vee}\)
	and a unique \(\trianglelefteq\)-minimum \(\History_{\wedge}\) in
	\(\SubSet\): for every \history \(\History{\in}\SubSet\), \begin{align}
		& 
		\History_{\hphantom{\vee}}\quad\trianglelefteq \quad
		\History_{\wedge}\;
		\qquad
		&\text{ if and only if }\;
		&\History\;\trianglelefteq\;
		\History_1
		\;\text{ and }\; 
		\History\;\trianglelefteq\;
		\History_2 \,,
		\label{eq-lattice-ordering1}
		\\
		&
		\History_{\vee}
		\quad\trianglelefteq \quad\History\;
		\qquad
		&\text{ if and only if }\; 
		&\History_1\;\trianglelefteq\;\History 
		\;\text{ and }\; 
		\History_2\;\trianglelefteq\;\History
		\label{eq-lattice-ordering2}
		\,.
	\end{align}
	
\end{theorem}

\begin{proof}
	The \conditioned history \(\History_1\) contains exactly
	\(\TotalRemovals\) \cremovals \(r_1^1{,}\dots{,}r_\TotalRemovals^1\)
	(one per \cremoval time \(t_1{,}\dots{,}t_\TotalRemovals\)). By
	Lemma~\ref{lem-infection} no two \activated\infections of \(\History_1\)
	infect the same timeline. Moreover, each timeline
	\(\target{=}1{,}\dots{,}\TotalRemovals\) must be infected before its
	corresponding \removal. Let \(I_{0_-}^1\) denote the initial number of
	infectives in \(\History_1\). The times of \activated 
	\(\History_1\)-\infections \(y_\target^1\) (for timelines
	\(\target{=}I_{0_-}^1{+}1{,}\ldots{,}\TotalRemovals\)) are
	non-decreasing in \(\target\); add some \emph{formal}
	\activated\infections so as to associate \(\Population\)
	\infections \(y_1^1{,}\dots{,}y_\Population^1\) with \(\History_1\) as
	follows:
	
	\begin{enumerate}
		\def\labelenumi{(\alph{enumi})}
		\item
		there is a unique activated \infection \(y_\target^1{\in}\History_1\)
		with infectee mark \(\target\), for each
		\(\target{=}I_{0_-}^1{+}1{,}\dots{,}\TotalRemovals^1\), where
		\(\TotalRemovals^1\ge \TotalRemovals\) denotes the total number of
		infected individuals in \(\History^1\);
		\item
		for each timeline \(\target{\le}I_{0_-}^1\), set \(y_\target^1\) to be
		a formal activated \infection at \({0_-}\);
		\item
		for any timeline \(\target{>}\TotalRemovals^1\) not infected in
		\(\History_1\), set \(y_\target^1\) to be a formal activated
		\infection at time \(\infty\).
	\end{enumerate}
	
	The same construction applied to \(\History_2\) generates
	\(\TotalRemovals\) \cremovals \(r_\target^2\) and \(\Population\)
	\activated\infections \(y_\target^2\) (some of which may be only formal)
	to be associated with \(\History_2\).
	
	Construct a ``slow'' \conditioned sub-chronology \(\Chronology_\wedge\)
	from non-formal incidents among \[
	\bigcup_{\target=1}^\TotalRemovals \min\{r_\target^1, r_\target^2\}
	\quad \text{and} \quad
	\bigcup_{\target=1}^\Population \max\{y_\target^1, y_\target^2\}\,, 
	\] and construct a ``fast'' \conditioned sub-chronology
	\(\Chronology_\vee\) by reversing the roles of \(\min\) and \(\max\).
	Thus \(\Chronology_\wedge\) holds, for each timeline, the
	\(\prec\)-earliest relevant \cremoval  and the \(\prec\)-latest relevant
	activated \infection  (if positive) from the two \histories, while
	similarly \(\Chronology_\vee\) holds the \(\prec\)-latest relevant
	\cremoval  and the \(\prec\)-earliest \activated relevant \infection.
	(In both cases \activated\infections are omitted for timelines which are
	never infected or infected at time \(0_-\).) Since
	\(\Chronology_\wedge \cup \Chronology_\vee = \HistoryListMarked{1}
	{\cup} \HistoryListMarked{2}\), with no loss of generality the overall
	\chronology can be taken to be \(\Chronology {=}
	\HistoryListMarked{1}
	{\cup}
	\HistoryListMarked{2}\).
	
	The \subchronologies generate \histories: set
	\(\HistoryInitMarked{\wedge}\) and \(\HistoryInitMarked{\vee}\) to be
	the \(\trianglelefteq\)-minimum and \(\trianglelefteq\)-maximum,
	respectively, of the initial \processstates
	\(\HistoryInitMarked{1}{=}\trajConditioned[\History_1]{0_-}\) and
	\(\HistoryInitMarked{2}{=}\trajConditioned[\History_2]{0_-}\) (using the
	ordering of \processstates employed by
	Definition~\ref{def-history-ordering}). Generate \(\History_\wedge\)
	from \(\Chronology_\wedge\) using initial
	\processstate \(\HistoryInitMarked{\wedge}\), and \(\History_\vee\) from
	\(\Chronology_\vee\) using \(\HistoryInitMarked{\vee}\).
	
	We claim that, for all \(z\in\Chronology\), \begin{align}
		\trajConditionedLower[\History_\wedge]{z} \quad&=\quad
		\max\{\trajConditionedLower[\History_1]{z}, \trajConditionedLower[\History_2]{z}\}
		\label{eq-min-reg-rem} \\
		\trajConditionedUpper[\History_\wedge]{z} \quad&=\quad
		\min\{\trajConditionedUpper[\History_1]{z}, \trajConditionedUpper[\History_2]{z}\}
		\label{eq-min-reg-inf}
	\end{align} with equivalent formulae holding for \(\History_\vee\) after
	once again interchanging \(\min\) and \(\max\). Furthermore, we claim
	that \(\HistoryListMarked{\wedge} = \Chronology_\wedge\) (i.e.~all
	incidents in \(\Chronology_\wedge\) are activated), and therefore that
	\(\History_\wedge\in \SubSet\) is a \conditioned history (exactly one
	\removal at each \conditioned \removal time, and no other
	\removals \activated). Supposing the claim to be true, Equations
	\eqref{eq-min-reg-rem} and \eqref{eq-min-reg-inf} show that
	\(\History_\wedge\) is \dominated by both \(\History_1\) and
	\(\History_2\), and that if some other history \(\History\) is
	\dominated by both \(\History_1\) and \(\History_2\) then it is also
	\dominated  by \(\History_\wedge\). The same argument shows the required
	results for \(\History_\vee\), \emph{mutatis mutandis}.
	
	The proof is completed by proving Equations \eqref{eq-min-reg-rem} and
	\eqref{eq-min-reg-inf}, alongside the claim that
	\(\HistoryListMarked{\wedge} = \Chronology_\wedge\). The choice of
	\(\HistoryInitMarked{\wedge}\) means these two equations hold for the
	formal incident at \({0_-}\). We now use induction on incidents
	\(z{\in}\Chronology\). The upper bound of the removed region
	(\(\trajConditionedLower{\cdot}\)) is not affected by
	\infection incidents (whether or not \activated); similarly
	\(\trajConditionedUpper{\cdot}\) is not affected by \removal incidents.
	So it suffices to prove \eqref{eq-min-reg-rem} if \(z\) is a \removal,
	and \eqref{eq-min-reg-inf} if \(z\) is an \infection.
	
	Suppose \(z{\in}\Chronology\) is a \cremoval, and that
	\eqref{eq-min-reg-rem} holds at \(u = z_- \in\Chronology\):
	
	\begin{enumerate}
		\def\labelenumi{(\alph{enumi})}
		\item
		If \(z{\in}\HistoryListMarked{1}\cap\HistoryListMarked{2}\) then
		\(z{=}r_\target^1{=}r_\target^2\) for a timeline \(\target\) (so \(z\)
		cannot be in a \SCRP). By Lemma~\ref{lem-agreement-R-boundary} and
		Lemma~\ref{lem-validity}, \activation of \(z\) in both
		\histories means
		\begin{equation}\protect\phantomsection\label{eq-min-rem-activation}{
				\trajConditionedLower[\History_1]{u}\, =\, \trajConditionedLower[\History_2]{u} 
				\, < \, \target
				\, \le \, \min\{\trajConditionedUpper[\History_1]{u}\,, \trajConditionedUpper[\History_2]{u}\}\,. 
		}\end{equation} (As explained in Remark~\ref{rem-validity}, we can
		interpret \(z_-\) as \(\prec\)-predecessor of \(z\) in the overall
		\chronology \(\Chronology\).) Thus \(z\) also satisfies the
		requirement for \activation in both \(\History_\wedge\) and
		\(\History_\vee\); consequently,
		\(\trajConditionedLower[\History]{z} = \trajConditionedLower[\History]{u}+1\)
		for all
		\(\History \in \{\History_1, \History_2, \History_\wedge, \History_\vee\}\).
		\item
		If \(z{=}r_\target^1{\prec}r_\target^2\) is the first in a \SCRP 
		(without loss of generality take \(z{\in}\History_1\)), then
		\(z{\in}\Chronology_\wedge\) because \(\Chronology_\wedge\) contains
		the earlier \removal (while \(\Chronology_\vee\) must contain the
		other \removal in the \SCRP). Again Equation
		\eqref{eq-min-rem-activation} holds by
		Lemma~\ref{lem-agreement-R-boundary}, so \(z\) is \activated by and
		belongs to \(\History_\wedge\). The upper boundaries of the removed
		regions in \(\History_1\) and \(\History_\wedge\) both increment by
		\(+1\) at \(z\), with no change to those of \(\History_2\) and
		\(\History_\vee\).
		\item
		If \(z{=}r_\target^2{\in}\History_2\) is the second in a \SCRP, then
		\(u{=}z_-\) is the first of the pair. We have just established (in (b)
		above) that \[
		\trajConditionedLower[\History_\vee]{u} \,=\, \trajConditionedLower[\History_2]{u}
		\,=\, \trajConditionedLower[\History_1]{u} - 1
		\,=\, \trajConditionedLower[\History_\wedge]{u} - 1\,.
		\] Activation of \(z\) in \(\History_2\) means that \(z\) is
		\activated and belongs to \(\History_\vee\); so both of their removed
		region bounds increment by \(+1\) at \(z\), while \(z\) does not
		belong to \(\History_1\) or \(\History_\wedge\). So equality of
		\(\trajConditionedLower[\History]{z}\) for all
		\(\History \in \{\History_1, \History_2, \History_\wedge, \History_\vee\}\)
		is restored.
	\end{enumerate}
	
	In all cases, Equation \eqref{eq-min-reg-rem} continues to hold at
	removal \(z\).
	
	On the other hand, suppose \(z\in\Chronology\) is an \infection, and
	that Equation \eqref{eq-min-reg-inf} holds at \(u{=}z_-\). Now the
	activated \infection \(z\) cannot lie in an interval determined by a
	\SCRP, so the incident \(u\) cannot be the earlier member of a \SCRP,
	and so the value of \(\trajConditionedLower[\History]{u}\) is the same
	for all
	\(\History \in \{\History_1, \History_2, \History_\wedge, \History_\vee\}\).
	
	\begin{enumerate}
		\def\labelenumi{(\alph{enumi})}
		\item
		If \(z\in\HistoryListMarked{1}\cap\HistoryListMarked{2}\), then the
		activation of \(z\) in both \histories  means (recall
		Lemma~\ref{lem-validity}) that the infectee mark \(\infectee\) of
		\(z\) must satisfy \[
		\infectee -1  \quad=\quad \trajConditionedUpper[\History_1]{u} \quad=\quad \trajConditionedUpper[\History_2]{u}\,.
		\] As with part (a) of the infections argument above, we see that
		\(z\) satisfies the requirement for \activation in both
		\(\History_\wedge\) and \(\History_\vee\), and
		\(\trajConditionedUpper[\History]{z} = \trajConditionedUpper[\History]{u}{+}1\)
		for all
		\(\History \in \{\History_1, \History_2, \History_\wedge, \History_\vee\}\).
		\item
		Suppose \(z{=}y_\target^1{\prec} y_\target^2\) (the earlier of the
		pair of \activated\infections of timeline \(\target\); say without
		loss of generality that \(z{\in}\History_1\)). Then
		\(z\in\Chronology_\vee\), since this \subchronology contains the first
		of each \infection pair. But
		\(\trajConditionedUpper[\History_1]{u} \ge \trajConditionedUpper[\History_2]{u}\),
		since both \histories have seen the same number of \cremovals  when
		measured at incident \(u\) (and note, since \(z\) is the earliest
		member of a \SCRP, its \(\prec\)-predecessor \(u\) cannot be the
		earliest member of a \SCRP); on the other hand the timeline
		\(\target{-}1\) must be infected in \(\History_1\) at \(u\), to allow
		\(z\) to infect \(\target\), while the timeline \(\target\) cannot be
		infected in \(\History_2\), as
		\(u\prec z{=}y_\target^1{\prec} y_\target^2\). Thus
		\(\trajConditionedUpper[\History_\vee]{u} = \trajConditionedUpper[\History_1]{u}\),
		and so activation of \(z\) in \(\History_1\) means that \(z\) will
		also be \activated in \(\History_\vee\). The infected region boundary
		of these two histories increments by \(+1\) at \(z\), with no change
		to those of the other two \histories:
		\begin{equation}\protect\phantomsection\label{eq-min-inf-activation}{
				\trajConditionedUpper[\History_\wedge]{z} \,=\, \trajConditionedUpper[\History_2]{z} 
				\,<\, \trajConditionedUpper[\History_1]{z} 
				\,=\, \trajConditionedUpper[\History_\vee]{z}\,.
		}\end{equation}
		\item
		If \(y_\target^1{\preceq} u {\prec} y_\target^2 = z\), then
		\(z{\in}\Chronology_\wedge\), being the second of the pair of
		\activated\infections of timeline \(\target\). In this case,
		\(\History_1\) has seen \emph{strictly} more \infections than
		\(\History_2\) up to incident \(u\) (since timeline \(\target\) has
		been infected in the former but not the latter), and so
		\(\trajConditionedUpper[\History_1]{u} > \trajConditionedUpper[\History_2]{u} = \trajConditionedUpper[\History_\wedge]{u}\).
		Activation of \(z\) in \(\History_2\) means that its infectee mark
		also satisfies the criterion for activation in \(\History_\wedge\).
		The infected region bound in both of these \histories increments by
		\(+1\), and \eqref{eq-min-inf-activation} holds (with the inequality
		now being weak, rather than strong).
	\end{enumerate}
	
	In all cases, Equation \eqref{eq-min-reg-inf} continues to hold at
	infection \(z\). We can also conclude from the induction that
	\(\HistoryListMarked{\wedge} = \Chronology_\wedge\) and
	\(\HistoryListMarked{\vee} = \Chronology_\vee\), as required.
\end{proof}

\begin{corollary}[Maximal and minimal
	\histories]\protect\hypertarget{cor-lattice-ordering}{}\label{cor-lattice-ordering}
	
	Let \(\Chronology\) be the underlying \chronology of a set
	\(\SubSet=\SubSet_{t_1,...,t_\TotalRemovals}\) of
	\conditioned histories. Consider a subset \(S\subseteq\SubSet\)
	determined by upper and lower bounds \[
	S\quad=\quad
	\left\{
	\History\in\SubSet\;:\;
	a_z\leq\trajConditionedUpper{z}\leq b_z
	\quad
	\text{ for each }z\in\Chronology
	\right\}\,.
	\] Here \(1{\leq}a_z{\leq}b_z{\leq}\infty\) are (possibly infinite)
	positive integers defined for each \(z{\in}\Chronology\). Then \(S\) is
	a \(\trianglelefteq\)-lattice and so (if non-empty) contains unique
	\(\trianglelefteq\)-maximal and \(\trianglelefteq\)-minimal \histories.
	
\end{corollary}

\begin{remark}
	The trivial constraint \(a_z{=}1\) has no effect here, nor does the
	constraint \(b_z{=}\infty\).
	
	\label{rem-notation-a-b}
	
\end{remark}

\begin{proof}
	If \(\History_1,\History_2\in S\) then Equation \eqref{eq-min-reg-rem}
	shows that \[
	a_z \quad\leq\quad \trajConditionedUpper[\History_\wedge]{z} 
	\quad\leq\quad \trajConditionedUpper[\History_\vee]{z}  \quad\leq\quad b_z
	\] for every incident \(z\in\Chronology\), where \(\History_\wedge\) and
	\(\History_\vee\) are as defined in Theorem~\ref{thm-lattice-ordering}.
	The defining constraints are preserved when taking pairwise
	\(\trianglelefteq\)-maxima and \(\trianglelefteq\)-minima, so \(S\) is
	closed under \(\vee\) and \(\wedge\).
	
	The set \(S\subseteq\SubSet\) is finite (all
	\chronologies \(\Chronology\) are finite by definition). If non-empty,
	\(\trianglelefteq\)-maximal, respectively \(\trianglelefteq\)-minimal,
	\histories can be obtained as finite sequences of pairwise \(\vee\)
	operations, respectively \(\wedge\) operations, and therefore also
	belong to \(S\). Uniqueness follows from Lemma~\ref{lem-anti-symmetry}.
\end{proof}

\subsection{\texorpdfstring{Latest feasible epidemics, no-fly zones and
		\(\trianglelefteq\)-order
		arguments}{Latest feasible epidemics, no-fly zones and \textbackslash trianglelefteq-order arguments}}\label{sec-exploitation}

The ``latest feasible epidemic''
\LFE (Definition~\ref{def-LFE-recursive}) and the ``no-fly zone''
\NFZ (Definition~\ref{def-NFZ-recursive}) have \(\trianglelefteq\)-order
characterizations, facilitating the proof of monotonicity for the
\twosweepsconstruction. In particular, the \LFE is the
\(\trianglelefteq\)-smallest epidemic trajectory \activating all
re-marked \cremovals:

\begin{lemma}[\LFE using
	\(\trianglelefteq\)]\protect\hypertarget{lem-LFE-latest}{}\label{lem-LFE-latest}
	
	Let
	\(\Chronology'=\new\InnovRemC\sqcup\free\InnovInf\sqcup\old\HistoryInf\)
	be the \chronology  formed from the union of the sets (a) of
	\cremovals with re-sampled marks \(\new\InnovRemC\), (b) \infections
	from the innovation (\(\free\InnovInf\)) and (c) \infections in
	\(\old\History\) (equivalently, \infections in
	\(\remarked\old\History\)). Let \(\SubSet'{=}\SubSet(\Chronology')\) be
	the family of \histories \(\History\) \activating all \cremovals with
	re-sampled marks (so each such \(\History\) satisfies
	\(\new\InnovRemC \subseteq \HistoryList \subseteq \Chronology'\)). The
	unique \(\trianglelefteq\)-infimum of the set \(\SubSet'\) is the \LFE.
	
\end{lemma}

\begin{proof}
	Existence and uniqueness of the \(\trianglelefteq\)-infimum of
	\(\SubSet'\) follows from Section~\ref{sec-partial-order}, because
	
	\begin{enumerate}
		\def\labelenumi{(\alph{enumi})}
		\item
		\(\SubSet'\) is non-empty: \(\remarked\old\History{\in}\SubSet'\);
		\item
		now apply Corollary~\ref{cor-lattice-ordering}, noting that the
		constraint \(\new\InnovRemC \subseteq \HistoryList\) (equivalently,
		\activation of the relevant \cremovals) can be expressed in terms of
		bounds ensuring that the target marks for
		\cremovals \(\new\InnovRemC\) all lie in the current infected region.
	\end{enumerate}
	
	The construction described in Definition~\ref{def-LFE-recursive} implies
	that on each timeline the relevant \infection of the \LFE is the latest
	of all \infections of \validtrajectories from \(\SubSet'\). Thus this
	\(\trianglelefteq\)-infimum is the \(\LFE\).
\end{proof}

\begin{remark}
	Inactivated \removals in \(\new\InnovRemR\) lie above the infected
	region for \(\old\History\) (equivalently \(\remarked\old\History\)), so
	including \(\new\InnovRemR\) in \(\Chronology'\) would not alter the
	\(\trianglelefteq\)-infimum, leaving \(\LFE\) fixed.
	
	\label{rem-include-inactivated-removals}
	
\end{remark}

\begin{lemma}[Monotonicity for the
	\LFE]\protect\hypertarget{lem-LFE-monotonicity}{}\label{lem-LFE-monotonicity}
	
	Consider the \LFE construction for updates of two monotonically-related
	conditioned epidemics \(\old\History\trianglelefteq\old\fast\History\)
	using the same \cremoval times. Use \(\;\fast{\;}\) for constructions
	relating to \(\old\fast\History\) (so \(\fast\LFE\) is the \LFE produced
	using \(\old\fast\History\), \emph{et cetera}). If the updates use the
	same \FreeInnovation
	\((\free\InnovRem, \free\InnovInf, \free\InnovU, \free\InnovMarks)\),
	then \[
	\LFE \quad \trianglelefteq \quad \fast\LFE\,.
	\]
	
\end{lemma}

\begin{proof}
	By definition \(\fast\LFE\) is the \(\trianglelefteq\)-smallest history
	in \(\fast\SubSet'\), the family of \histories using
	\(\fast\Chronology'{=}\new\FastInnovRemC\sqcup\free\InnovInf\sqcup\old\FastHistoryInf\)
	and \activating all \cremovals from \(\new\FastInnovRemC\). Now consider
	the effect on this \(\trianglelefteq\)-infimum of moving from
	\(\fast\Chronology'\) to \(\Chronology'\), via the following two steps.
	
	First replace \(\new\FastInnovRemC\) by \(\new\InnovRemC\): this is
	simply a matter of reducing some \cremoval target marks. This act can
	only enlarge the set of \conditioned histories contained in
	\(\fast\SubSet'\), meaning that the \(\trianglelefteq\)-infimum is
	\(\trianglelefteq\)-reduced.
	
	Now add in \(\old\HistoryInf\): this is equivalent to adding
	\(\remarked\old\History\), because the \cremovals of
	\(\remarked\old\History\) are already added by \(\new\InnovRemC\). Once
	again, inclusion of these additional incidents can only further
	\(\trianglelefteq\)-reduce the resulting \(\trianglelefteq\)-infimum.
	
	But the presence of \(\remarked\old\History\) renders
	\(\remarked\old\fast\History\) and indeed \(\old\FastHistoryInf\)
	irrelevant to the computation of the reduced \(\trianglelefteq\)-infimum
	(since \(\old\History\trianglelefteq\old\fast\History\)). So
	\(\old\FastHistoryInf\) can be removed, producing a construction based
	on \(\SubSet'\) alone. Thus the reduced \(\trianglelefteq\)-infimum is
	actually the \LFE produced using
	\(\Chronology'=\new\InnovRemC\sqcup\free\InnovInf\sqcup\old\HistoryInf\).
	The result follows.
\end{proof}

The recursive construction of the
\NFZ (Definition~\ref{def-NFZ-recursive}) can be similarly re-expressed.
The key idea is to think of \NFZ as being made up of \NFZ-sub-zones
\(S_y\), one for each \removal \(y\) in \(\new\InnovRemR\).

\begin{definition}[\NFZ-sub-zone \(S\marked{y}\) for
	\removal \(y\in \new\InnovRemR\)]\protect\hypertarget{def-NFZ-sub-zone}{}\label{def-NFZ-sub-zone}
	
	For each inactivated
	\removal \(y{=}\Removal_\target(t){\in}\new\InnovRemR\), consider the
	\chronology 
	\(\Chronology\marked{y_-}{=}\free\InnovInf[0,y)\sqcup\remarked\old\History[0,y)\)
	(all \infections in the free innovation occurring before \(y\), plus all
	incidents in the re-marked old history occurring before \(y\)). Let
	\(\SubSet\marked{y_-}\) be the set of \conditioned histories, generated
	from \subchronologies of \(\Chronology\marked{y_-}\), which activate all
	of the conditioned removals in
	\(\remarked\old\History[0,y) =\new\InnovRemC[0,y)\). The
	\emph{\NFZ-sub-zone} corresponding to \(y\) is the set of \histories in
	\(\SubSet\marked{y_-}\) for which the infected region boundary lies
	strictly above that of \(\remarked\old\History\) over the
	\(\prec\)-interval \([0,y)\), and which would subsequently lead to
	activation of the \removal \(y\):
	\begin{equation}\protect\phantomsection\label{eq-nfz-above-old-history}{
			\begin{aligned}
				S\marked{y}\quad=\quad\Big\{
				\History{\in}\SubSet\marked{y_-}{:}\,
				& \trajConditionedUpper[\History]{z}{>}\trajConditionedUpper[\remarked\old\History]{z}
				\text{ for }
				z{\in}\Chronology\marked{y_-},
				\\
				& \text{ and }
				\trajConditionedUpper[\History]{y_-}{\geq}\target
				\Big\}\,.
			\end{aligned}
	}\end{equation} Set \(S\marked{y}{=}\emptyset\) for inactivated
	\removals  \(y{\not\in}\new\InnovRemR\) (this includes
	\(y{\in}\free\InnovRem\) lying below the old epidemic and so not
	included in \(\new\InnovRemR\) during step \eqref{item-removals-sweep}
	of the two-sweeps construction).
	
\end{definition}

\begin{lemma}[]\protect\hypertarget{lem-NFZ-sub-zone-lower-boundary}{}\label{lem-NFZ-sub-zone-lower-boundary}
	
	If the \NFZ-sub-zone \(S\marked{y}\) is non-empty then it has a unique
	\(\trianglelefteq\)-infimum \(\NFZComp\marked{y}\).
	
\end{lemma}

\begin{proof}
	The constraints expressed by Equation \eqref{eq-nfz-above-old-history}
	are of the form required by Corollary~\ref{cor-lattice-ordering}, so
	\(S\marked{y}\) is a \(\trianglelefteq\)-lattice. The existence (and
	uniqueness) of \(\NFZComp\marked{y}\) follows if \(S\marked{y}\) is
	non-empty.
\end{proof}

In fact the \NFZ-sub-zone \(S\marked{y}\) will be non-empty if every
\cremoval in \(\new\InnovRemC\) prior to
\(y{=}\Removal\marked{\target}(t)\) has a target \(\targetm{<}\target\).
This is because \(S\marked{y}\) then contains the
\history \(\History\marked{y}\) commencing at
\(\HistoryInitMarked{y}{=}(\Population{-}\target,\target,0)\) and
containing incidents \(\HistoryListMarked{y} = \new\InnovRemC[0,y)\)
(note, no infections are included). We argue this as follows. First note
that \(\trajConditionedUpper[\History\marked{y}]{z} = \target\) for any
incident \(z\prec y\), thus \activating all \cremovals prior to \(y\).
Using the non-decreasing nature of \(I{+}R\) and the fact that \(y\) is
not \activated by \(\remarked\old\History\), if \(z\prec y\) then \[
\trajConditionedUpper[\remarked\old\History]{z} \quad \le \quad \trajConditionedUpper[\remarked\old\History]{y_-} \quad < \quad \target 
\; = \; \trajConditionedUpper[\History\marked{y}]{z}\,.
\] Applying Equation \eqref{eq-nfz-above-old-history}, we see that
\(\History\marked{y}\in S\marked{y}\), so \(S\marked{y}\) is non-empty.

Recall from Definition~\ref{def-NFZ-recursive} the recursive
construction of the \NFZ-boundary \(\NFZBoundary\). This may be
succinctly expressed in terms of minimal elements of \NFZ-sub-zones:

\begin{lemma}[\(\NFZBoundary\) is determined by \NFZ-sub-zone
	boundaries]\protect\hypertarget{lem-NFZ}{}\label{lem-NFZ}
	
	Using Lemma~\ref{lem-NFZ-sub-zone-lower-boundary} to define
	\(\NFZComp\marked{y}\), \[
	\NFZBoundary(z) \quad=\quad \min\left\{
	\trajConditionedUpper[\NFZComp\marked{y}]{z}\,:\, 
	y\in\free\InnovRem,\, z\preceq y
	\right\}\,,
	\] where we take
	\(\trajConditionedUpper[\NFZComp\marked{y}]{z} = \infty\) if
	\(S_y =\emptyset\).
	
\end{lemma}

\begin{proof}
	This is immediate by construction. By
	Definition~\ref{def-NFZ-recursive}, each \infection in
	\(\NFZComp\marked{y}\) (indeed, in any
	\history \(\History{\in}S\marked{y}\)) corresponds to a virtual
	\removal belonging to the set \(\NFZ_+\) in
	Definition~\ref{def-NFZ-recursive}. Moreover \(\NFZBoundary(z)\) is the
	lowest timeline on which there exists either a potential or a virtual
	\removal occurring \(\prec\)-later than \(z\).
\end{proof}

An example of the \NFZ for a given set of removal and infection
incidents was shown in Figure~\ref{fig-NFZ-LFE}. There the
\history \(\NFZComp\marked{y}\) for the
\removal \(y=\Removal\marked{5}(6.5)\) (assigned to timeline 5),
involves two potential \infections: one with mark \(3\to 4\) and the
other with mark \(2\to 5\); these are coloured pink. The \NFZ-boundary
lies strictly above the epidemic \trajectory, which itself lies (weakly)
above the \LFE.

\begin{lemma}[Monotonicity for the
	\NFZ]\protect\hypertarget{lem-NFZ-monotonicity}{}\label{lem-NFZ-monotonicity}
	
	Compare the \NFZ construction for updates of two monotonically-related
	epidemics \(\old\History\trianglelefteq\old\fast\History\) based on the
	same conditioned removal times, using the same \FreeInnovation
	\((\free\InnovRem, \free\InnovInf, \free\InnovU, \free\InnovMarks)\).
	Then the \NFZ construction satisfies \[
	\NFZBoundary(\cdot) \quad \leq \quad \fast\NFZBoundary(\cdot)\,.
	\]
	
\end{lemma}

\begin{proof}
	We need only show that
	\begin{equation}\protect\phantomsection\label{eq-nfz-ordering}{
			\trajConditionedUpper[\NFZComp\marked{y}]{\cdot} \quad\leq\quad \trajConditionedUpper[\fast\NFZComp\marked{y}]{\cdot}\,,
			\quad\text{ for all  } y\in \free\InnovRem. 
	}\end{equation} The ordering of the old \histories means that, following
	step \eqref{item-removals-sweep} of the two-sweeps construction, \[
	\new\FastInnovRemR \quad\subseteq\quad \new\InnovRemR 
	\quad\subseteq\quad \free\InnovRem
	\,,
	\] and so Inequality \eqref{eq-nfz-ordering} is certainly true for
	\removals \(y\notin\new\FastInnovRemR\) (for which\\
	\(\trajConditionedUpper[\fast\NFZComp\marked{y}]{\cdot} = \infty\)).
	
	For \(y\in\new\FastInnovRemR\), the constraint given by Equation
	\eqref{eq-nfz-above-old-history} shows that each
	\history \(\fast\NFZComp\marked{y}\) has infected region boundary lying
	strictly above that of \(\remarked\old\fast\History\). The infected
	region boundaries are unchanged, and thus the ordering of \histories is
	maintained, during the resampling of \removal marks in step
	\eqref{item-re-sample-marks} of the two-sweeps construction. In
	particular, \[
	\trajConditionedUpper[\remarked\old\History]{\cdot}\quad \leq \quad 
	\trajConditionedUpper[\remarked\old\fast\History]{\cdot}\,,
	\] and thus Inequality \eqref{eq-nfz-ordering} also holds for any
	\(y\in \new\FastInnovRemR\), as required.
\end{proof}

The result of the initial value proposal also exhibits monotonicity so
long as the following holds.

\begin{definition}[\CFTPmonotonicity property for proposals of new
	initial
	values]\protect\hypertarget{def-initial-monotonicity}{}\label{def-initial-monotonicity}
	
	Consider the accept-reject mechanism supplying the new initial value
	\(\new I_{0_-}\), based on the old initial value \(\old I_{0_-}\) and
	the randomness \(\free\InnovU\) supplied by the \FreeInnovation. Note
	that acceptance of the proposal depends only on \(\old I_{0_-}\),
	\(\LFE(0_-)\), and \(\NFZBoundary(0_-)\)
	(Lemma~\ref{lem-initial-range}). We say this is \emph{\CFTPmonotonic} if
	\(\old I_{0_-}{\leq}\old\fast I_{0_-}\),
	\(\LFE{\trianglelefteq}\fast\LFE\),
	\(\NFZBoundary(\cdot){\leq}\fast\NFZBoundary(\cdot)\) together imply
	\(\new I_{0_-}{\leq}\new\fast I_{0_-}\), where \(\fast\LFE\) and
	\(\fast\NFZBoundary\) are produced from the faster epidemic begun at
	\(\old\fast I_{0_-}{\geq}\old I_{0_-}\), and the same \FreeInnovation.
	
\end{definition}

\CFTPmonotonicity is a restrictive requirement
\cite{KendallMoeller-2000}. Examples
include:

\begin{enumerate}
	\def\labelenumi{\arabic{enumi}.}
	\item
	\emph{Independence sampler} \texttt{IS}: use an independent draw from
	the prior distribution for the proposal for the initial value
	\(\new I_{0_-}\) respectively \(\new\fast I_{0_-}\). Accept this
	proposal if it lies in the interval
	\([\LFE(0_{-}), \NFZBoundary(0_{-}))\) respectively
	\([\fast\LFE(0_{-}), \fast\NFZBoundary(0_{-}))\);
	\item
	\emph{Symmetric random walk Monte Carlo} \texttt{sRWM}: consider an
	increment \(I_{0_-}\) by (equiprobable) \(\pm1\) and propose this
	increment using the Hastings criterion with respect to the prior
	distribution for the proposal for the initial value \(\new I_{0_-}\)
	respectively \(\new\fast I_{0_-}\). Again, accept this proposal if it
	lies in the interval \([\LFE(0_{-}), \NFZBoundary(0_{-}))\)
	respectively \([\fast\LFE(0_{-}), \fast\NFZBoundary(0_{-}))\);
	\item
	\emph{Asymmetric random walk Monte Carlo} \texttt{aRWM}: as in sRWM
	but replace the equiprobable \(\pm1\) by a specified biased draw.
	\item
	Finally the \texttt{IS} sampler can be adapted as follows to form a
	``stratified independence sampler'' \texttt{SIS}. Suppose the range
	\(1, 2, \ldots, \Population\) is partitioned into a number of smaller
	intervals: now use an independent draw from the prior distribution
	\emph{conditioned} to lie in the same partition interval as contains
	\(\old I_{0_-}\) respectively \(\old\fast I_{0_-}\). Irreducibility
	now fails: however (bearing in mind
	Remark~\ref{rem-conditioned-repetitions}) irreducibility may be
	recovered either by concatenating two independent \texttt{SIS} steps
	based on overlapping partitions, or using \texttt{SIS} as a successor
	step following use of one of the random walk steps.
\end{enumerate}

The \texttt{IS} method uses proposals which may be too large to be
easily accepted: the \texttt{sRWM} and \texttt{aRWM} methods use
proposals which may be small, therefore without much effect. These
issues can be mitigated with the help of
Remark~\ref{rem-conditioned-repetitions}: in the case of \texttt{IS} by
using the ``stratified independence sampler'' methodology as above, or
more directly for any of cases 1, 2, 3 by adding a sequence of one or
more independent random walk updates.

\begin{lemma}[Monotonicity for initial value
	proposal]\protect\hypertarget{lem-initial-monotonicity}{}\label{lem-initial-monotonicity}
	
	Consider the new initial values \(\new I_{0_-}\) and
	\(\new\fast I_{0_-}\) for updates of two monotonically-related epidemics
	\(\old\History\trianglelefteq\old\fast\History\) based on the same
	conditioned removal times, using the same \FreeInnovation
	\((\free\InnovRem, \free\InnovInf, \free\InnovU, \free\InnovMarks)\),
	such that proposals for new initial values are \CFTPmonotonic. Then \[
	\new I_{0_-} \quad\leq\quad \new\fast I_{0_-}\,.
	\]
	
\end{lemma}

\begin{proof}
	From Lemma~\ref{lem-LFE-monotonicity} and
	Lemma~\ref{lem-NFZ-monotonicity}, we know that
	\(\LFE{\trianglelefteq}\fast\LFE\) and
	\(\NFZBoundary(\cdot) {\leq}\fast\NFZBoundary(\cdot)\); moreover
	\(\old I_{0_-}{\leq}\old\fast I_{0_-}\) follows directly from
	\(\old\History{\trianglelefteq}\old\fast\History\). The proposals for
	\(\new I_{0_-}\), respectively \(\new\fast I_{0_-}\), can be formed from
	the corresponding old initial value \(\old I_{0_-}\), respectively
	\(\old\fast I_{0_-}\), together with the randomness supplied by
	\(\free\InnovU\), and are accepted (using Lemma~\ref{lem-initial-range})
	if \(\LFE(0_-){\leq}\new I_{0_-}{<}\NFZBoundary(0_-)\), respectively
	\(\fast \LFE(0_-){\leq}\new I_{0_-}{<}\fast \NFZBoundary(0_-)\) (and if
	not accepted then \(\new I_{0_-}{=}\old I_{0_-}\), respectively
	\(\new\fast I_{0_-}{=}\old\fast I_{0_-}\)). In all cases
	Definition~\ref{def-initial-monotonicity} ensures that the required
	domination holds.
\end{proof}

We can now state and prove the key theorem of this work: the
\twosweepsconstruction depends monotonically on the epidemic at the
initial \algorithmictime, in the sense of the \(\trianglelefteq\)
partial order.

\begin{theorem}[Monotonicity for the two-sweeps
	construction]\protect\hypertarget{thm-nocrossover}{}\label{thm-nocrossover}
	
	Consider the updated \histories \(\new\History\) and
	\(\new\fast\History\) obtained from two monotonically-related epidemics
	\(\old\History\trianglelefteq\old\fast\History\) based on the same
	conditioned removal times, using the same \FreeInnovation
	\((\free\InnovRem, \free\InnovInf, \free\InnovU, \free\InnovMarks)\),
	such that proposals for new initial values are \CFTPmonotonic. Then the
	updated \histories are also monotonically related:
	\(\new\History\trianglelefteq\new\fast\History\).
	
\end{theorem}

\begin{proof}
	The initial infective numbers (\(\new I_{0_-}\) for \(\new\History\) and
	\(\new\fast I_{0_-}\) for \(\new\fast\History\)) satisfy\\
	\(\new I_{0_-}{\leq}\new\fast I_{0_-}\) as a consequence of
	Lemma~\ref{lem-LFE-monotonicity}, Lemma~\ref{lem-NFZ-monotonicity} and
	Lemma~\ref{lem-initial-monotonicity}. The updated \histories 
	\(\new\History\), respectively \(\new\fast\History\), are obtained from
	the \SIR epidemic construction of Definition~\ref{def-free-epidemic}
	based on the \State \((\new\InnovRem, \new\InnovInf, \new I_{0_{-}})\),
	respectively the \State
	\((\new\FastInnovRem, \new\FastInnovInf, \new\fast I_{0_{-}})\),
	employing the construction of
	Definition~\ref{def-conditioned-two-sweeps} based on \(\old\History\),
	respectively \(\old\fast\History\).
	
	Since \(\old\History{\trianglelefteq}\old\fast\History\), we know
	\(\trajConditionedLower[\old\History]{\cdot}{\geq}\trajConditionedLower[\old\fast\History]{\cdot}\),
	and by the work of Lemma~\ref{lem-agreement-R-boundary} we know equality
	of cumulative numbers of removals holds except over each
	\SCRP determined by \(u{\prec}v\), where
	\(\trajConditionedLower[\old\History]{\cdot}{=}\trajConditionedLower[\old\fast\History]{\cdot}{+}1\),
	with no activated incidents \(z\) with \(u{\prec}z{\prec}v\).
	
	It is a direct consequence of the accept-reject mechanism for
	re-sampling the marks of the \cremovals (step \ref{item-re-sample-marks}
	of Definition~\ref{def-conditioned-two-sweeps}) that this persists to
	yield
	\(\trajConditionedLower[\new\History]{\cdot}{\geq}\trajConditionedLower[\new\fast\History]{\cdot}\)
	except over each \SCRP \(u\prec v\), for which
	\(\trajConditionedLower[\new\History]{\cdot}{=}\trajConditionedLower[\new\fast\History]{\cdot}{+}1\),
	with no activated incidents \(z\) with \(u{\prec}z{\prec}v\).
	
	Recalling Definition~\ref{def-history-ordering}, the proof follows if
	\(\trajConditionedUpper[\new\History]{z}{\leq}\trajConditionedUpper[\new\fast\History]{z}\)
	for every incident \(z\) \activated by either \(\new\History\) or
	\(\new\fast\History\) or both. It is given that this holds for
	\(z{=}0_-\). The difference
	\(\trajConditionedUpper[\new\fast\History]{z}{-}
	\trajConditionedUpper[\new\History]{z}\) does not alter at any
	\removal \(z\), so it suffices to restrict attention to
	\emph{\infections} \(z\in \new\History\sqcup\new\fast\History\).
	
	The claimed inequality immediately holds for any
	\perpetuated \infection \(z{\in}\LFE{\sqcup}\fast{\LFE}\) because
	\(\old\History{\trianglelefteq}\old\fast\History\) forces
	\(\LFE{\trianglelefteq}\fast{\LFE}\) (Lemma~\ref{lem-LFE-monotonicity}).
	It therefore suffices to restrict attention to
	\infections \(z{\in}\free\InnovInf\), the free innovation which is used
	to update both epidemics. Then we can restrict attention even further to
	the case when
	\(\trajConditionedLower[\new\History]{z_-}{=}\trajConditionedLower[\new\fast\History]{z_-}\)
	(and \(\trajConditionedUpper[\new\History]{z_-}{=}
	\trajConditionedUpper[\new\fast\History]{z_-}\)), since the boundary of
	the infected region can increment by at most one at any incident.
	However, \(\old\History{\trianglelefteq}\old\fast\History\) and so
	\(\NFZBoundary(\cdot){\leq} \fast\NFZBoundary(\cdot)\)
	(Lemma~\ref{lem-NFZ-monotonicity}); as a consequence such an
	\infection \(z\) can be \activated by \(\new\History\) only if it is
	also \activated by \(\new\fast\History\). It follows that
	\(\trajConditionedUpper[\new\fast\History]{z}{=}
	\trajConditionedUpper[\new\History]{z}\) unless the \infection \(z\) is
	\activated by \(\new\fast\History\) but censored by \(\new\History\). In
	this case\\ \(\trajConditionedUpper[\new\fast\History]{z}{=}
	\trajConditionedUpper[\new\History]{z}{+}1\), so monotonicity is
	maintained. Iterating in \(\prec\)-order over the \infections activated
	by either \(\new\History\) or \(\new\fast\History\) or both, we see that\\
	\(\trajConditionedUpper[\new\History]{z}{\leq}\trajConditionedUpper[\new\fast\History]{z}\)
	for every such incident \(z\), proving the theorem.
\end{proof}

The standard \CFTP argument can now be used to return a perfect draw
from the conditioned \SIR epidemic equilibrium: work with a sequence of
extended innovations running backwards in \algorithmictime, carry out
starts at \algorithmictimes \(-s_n{=}-2^n\) (say) from the extreme
states of fastest possible and slowest possible epidemics (as specified
at the end of Section~\ref{sec-graphical} and illustrated in
Figure~\ref{fig-fastest-slowest}), and cease once the resulting fast and
slow epidemics at \algorithmictime \(0\) agree.
Theorem~\ref{thm-nocrossover} shows that \(\trianglelefteq\)-domination
will be maintained between successors of the slowest possible and
fastest possible epidemics. Moreover any other epidemic developed from
\algorithmictime \(-2^n\) using the same sequence of
\ExtendedInnovations will remain sandwiched between the successors of
the slowest possible and fastest possible epidemics.

Note that the whole state-space is a small set of finite lag, as
described in Theorem~\ref{thm-convergence}, thus guaranteeing eventual
termination of this algorithm. Indeed, let the probability of this small
set regenerating over \algorithmictimes \(1-2^n,2-2^n,3-2^n\) be \(p>0\)
(perhaps small, but positive). If we start the \CFTP with \(n{=}2\) and
increment \(n\) by \(1\) for each \CFTP cycle, then almost surely the
small set will eventually regenerate, and then for that cycle the fast
and slow epidemics at \algorithmictime \(0\) will agree. (This
regeneration will take a long time to happen. In practice coalescence
happens much faster: see for example the numerical examples in
Section~\ref{sec-smallpox-dataset}.) Appealing to the Propp \& Wilson
\cite{ProppWilson-1996a} theory of \CFTP,
Theorem~\ref{thm-nocrossover} implies that \CFTP according to the
\twosweepsconstruction will deliver a perfect draw from the conditioned
epidemic in only a finite number of steps of \algorithmictime.

We state this formally as the main theorem of this paper.

\begin{theorem}[\CFTP for \SIR epidemics conditioned on removal
	times]\protect\hypertarget{thm-CFTP}{}\label{thm-CFTP}
	
	Fix population size \(\Population\), duration \(\Duration\), and times
	of \cremovals \(0{\leq} t_1{<}\ldots{<}t_\TotalRemovals{<}\Duration\),
	also an accept-reject mechanism for the initial number of infectives
	that is \CFTPmonotonic and preserves a specified prior distribution for
	the initial number of infectives. Consider a sequence of positive
	integers \(s_n{\to}\infty\), and an infinite sequence of
	\ExtendedInnovations  \(\mathcal{I}_{-n}\) for \(n{=}1,2,\ldots\). For
	each \(s_n\), consider an \algorithmictime iteration of pairs of
	conditioned \SIR epidemics, beginning at \algorithmictime \(-s_n\) with
	the extreme pair of slowest and fastest \SIR epidemics with,
	respectively,
	
	\begin{itemize}
		\item
		(slowest) \(I_{0_-}\) set at lowest permissible by prior,
		\cremovals all with minimal feasible marks, \activated infections
		occurring at all but the last \cremoval time;
		\item
		(fastest) \(I_{0_-}\) set at highest permissible by prior,
		\cremovals all with maximal feasible marks, \activated infections all
		occurring at process-time \(0\).
	\end{itemize}
	
	Both \SIR epidemics are updated at \algorithmictime 
	\(\tau{=}-s_n, 1-s_n, \ldots, -1\) via the \twosweepsconstruction  using
	the same \ExtendedInnovation \(\mathcal{I}_{\tau}\) to produce a new
	pair of \SIR epidemics at \algorithmictime \(\tau+1\).
	
	The resulting pairs of \SIR epidemics at \algorithmictime \(0\) (for
	varying \(s_n\to\infty\)) are ordered pairs which are nested (in the
	sense of the \(\trianglelefteq\) order for \histories), and the pairs
	coalesce for all sufficiently large \(n\), thus providing a perfect draw
	from the distribution of the \SIR epidemic conditioned to have removals
	at times \(0{\leq} t_1{<}\ldots{<}t_\TotalRemovals{<}\Duration\).
	
\end{theorem}

\section{Numerical Examples}\label{sec-examples}

This section discusses some specific examples.
Section~\ref{sec-two-examples} investigates simple statistics and
explicit plots of trajectories for \CFTP coalescence in small
populations (population \(\Population{=}5\) and \(\Population{=}9\),
with \(I_{0_-}{=}1\) in both cases); Section~\ref{sec-accept-reject}
assesses how the \CFTP algorithm compares with an alternative
accept-reject approach for the above small populations; and
Section~\ref{sec-smallpox-dataset} carries out \CFTP for a classic
dataset of a small-pox outbreak population (\(\Population{=}120\), total
removals \(\TotalRemovals{=}30\), with random number \(I_{0_-}\) of
initial infectives with distributon derived from an improper prior).

\subsection{Two examples of small populations}\label{sec-two-examples}

Consider an \SIR epidemic in a small population of \(5\) individuals,
simulated over a process-time interval \([0,1]\), with specific
infectivity parameter \(\alpha{=}8\) and specific \removal  parameter
\(\beta{=}3\). For simplicity suppose \(I_{0_{-}}{\equiv1}\) to be
known. Condition on there being \(5\) \cremovals, occurring at times
specified in Table~\ref{tbl-cremovals1} (in fact \cremoval times were
obtained from simulation of the corresponding \emph{free} \SIR epidemic
for which all individuals were infected by process-time \(1\)).

\begin{longtable}[]{@{}llllll@{}}
	\caption{Conditioned \removal (\(\CRemoval\)) times for population
		\(\Population{=}5\) and duration
		\(\Duration{=}1\).}\label{tbl-cremovals1}\tabularnewline
	\toprule\noalign{}
	\textbf{\(\CRemoval\):} & \textbf{1} & \textbf{2} & \textbf{3} &
	\textbf{4} & \textbf{5} \\
	\midrule\noalign{}
	\endfirsthead
	\toprule\noalign{}
	\textbf{\(\CRemoval\):} & \textbf{1} & \textbf{2} & \textbf{3} &
	\textbf{4} & \textbf{5} \\
	\midrule\noalign{}
	\endhead
	\bottomrule\noalign{}
	\endlastfoot
	\textbf{time:} & 0.029 & 0.128 & 0.278 & 0.324 & 0.686 \\
\end{longtable}

\begin{figure}
	
	\centering{
		
		\includegraphics[width=\linewidth,height=2.5in,keepaspectratio]{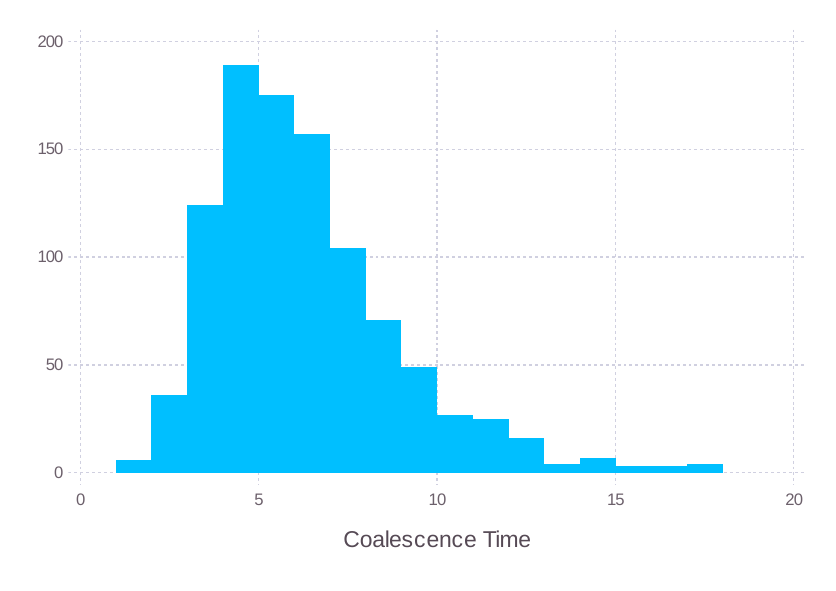}
		
	}
	
	\caption{\label{fig-hist-5}Small-population example
		(\(\Population{=}5\)): histogram of \(1000\) independent coalescence
		times.}
	
\end{figure}

Figure~\ref{fig-hist-5} generates a histogram of the coalescence time
\(\coalescencetime\) (the smallest \(\tau\) such that coalescence
happens at time \(0\) for a run from extremal boundary conditions
starting at \algorithmictime \({-}\tau\)), using \(1000\) independent
repetitions of the \CFTP algorithm described in Sections
\ref{sec-conditioning} and \ref{sec-monotonicity-CFTP}, As a crude
measure of computational effort, the \CFTP algorithm produces \(1000\)
perfect draws using \(5808\) innovations, partially tabulated in
Table~\ref{tbl-simulation1}. The empirical coalescence time distribution
has an approximately exponential upper tail (Figure~\ref{fig-hist-5}),
with sample mean \(5.808\) and sample median \(5\).

\begin{longtable}[]{@{}
		>{\raggedright\arraybackslash}p{(\linewidth - 32\tabcolsep) * \real{0.2016}}
		>{\raggedleft\arraybackslash}p{(\linewidth - 32\tabcolsep) * \real{0.0465}}
		>{\raggedleft\arraybackslash}p{(\linewidth - 32\tabcolsep) * \real{0.0465}}
		>{\raggedleft\arraybackslash}p{(\linewidth - 32\tabcolsep) * \real{0.0465}}
		>{\raggedleft\arraybackslash}p{(\linewidth - 32\tabcolsep) * \real{0.0465}}
		>{\raggedleft\arraybackslash}p{(\linewidth - 32\tabcolsep) * \real{0.0465}}
		>{\raggedleft\arraybackslash}p{(\linewidth - 32\tabcolsep) * \real{0.0465}}
		>{\raggedleft\arraybackslash}p{(\linewidth - 32\tabcolsep) * \real{0.0465}}
		>{\raggedleft\arraybackslash}p{(\linewidth - 32\tabcolsep) * \real{0.0465}}
		>{\raggedleft\arraybackslash}p{(\linewidth - 32\tabcolsep) * \real{0.0465}}
		>{\raggedleft\arraybackslash}p{(\linewidth - 32\tabcolsep) * \real{0.0543}}
		>{\raggedleft\arraybackslash}p{(\linewidth - 32\tabcolsep) * \real{0.0543}}
		>{\raggedleft\arraybackslash}p{(\linewidth - 32\tabcolsep) * \real{0.0543}}
		>{\raggedleft\arraybackslash}p{(\linewidth - 32\tabcolsep) * \real{0.0543}}
		>{\raggedleft\arraybackslash}p{(\linewidth - 32\tabcolsep) * \real{0.0543}}
		>{\raggedleft\arraybackslash}p{(\linewidth - 32\tabcolsep) * \real{0.0543}}
		>{\raggedleft\arraybackslash}p{(\linewidth - 32\tabcolsep) * \real{0.0543}}@{}}
	\caption{Tabulation of counts of instances of \(1000\) simulated
		coalescent times up to time \(16\), for population
		\(\Population{=}5\).}\label{tbl-simulation1}\tabularnewline
	\toprule\noalign{}
	\begin{minipage}[b]{\linewidth}\raggedright
		\textbf{\(\tau^\text{coal}\):}
	\end{minipage} & \begin{minipage}[b]{\linewidth}\raggedleft
		\textbf{1}
	\end{minipage} & \begin{minipage}[b]{\linewidth}\raggedleft
		\textbf{2}
	\end{minipage} & \begin{minipage}[b]{\linewidth}\raggedleft
		\textbf{3}
	\end{minipage} & \begin{minipage}[b]{\linewidth}\raggedleft
		\textbf{4}
	\end{minipage} & \begin{minipage}[b]{\linewidth}\raggedleft
		\textbf{5}
	\end{minipage} & \begin{minipage}[b]{\linewidth}\raggedleft
		\textbf{6}
	\end{minipage} & \begin{minipage}[b]{\linewidth}\raggedleft
		\textbf{7}
	\end{minipage} & \begin{minipage}[b]{\linewidth}\raggedleft
		\textbf{8}
	\end{minipage} & \begin{minipage}[b]{\linewidth}\raggedleft
		\textbf{9}
	\end{minipage} & \begin{minipage}[b]{\linewidth}\raggedleft
		\textbf{10}
	\end{minipage} & \begin{minipage}[b]{\linewidth}\raggedleft
		\textbf{11}
	\end{minipage} & \begin{minipage}[b]{\linewidth}\raggedleft
		\textbf{12}
	\end{minipage} & \begin{minipage}[b]{\linewidth}\raggedleft
		\textbf{13}
	\end{minipage} & \begin{minipage}[b]{\linewidth}\raggedleft
		\textbf{14}
	\end{minipage} & \begin{minipage}[b]{\linewidth}\raggedleft
		\textbf{15}
	\end{minipage} & \begin{minipage}[b]{\linewidth}\raggedleft
		\textbf{16}
	\end{minipage} \\
	\midrule\noalign{}
	\endfirsthead
	\toprule\noalign{}
	\begin{minipage}[b]{\linewidth}\raggedright
		\textbf{\(\tau^\text{coal}\):}
	\end{minipage} & \begin{minipage}[b]{\linewidth}\raggedleft
		\textbf{1}
	\end{minipage} & \begin{minipage}[b]{\linewidth}\raggedleft
		\textbf{2}
	\end{minipage} & \begin{minipage}[b]{\linewidth}\raggedleft
		\textbf{3}
	\end{minipage} & \begin{minipage}[b]{\linewidth}\raggedleft
		\textbf{4}
	\end{minipage} & \begin{minipage}[b]{\linewidth}\raggedleft
		\textbf{5}
	\end{minipage} & \begin{minipage}[b]{\linewidth}\raggedleft
		\textbf{6}
	\end{minipage} & \begin{minipage}[b]{\linewidth}\raggedleft
		\textbf{7}
	\end{minipage} & \begin{minipage}[b]{\linewidth}\raggedleft
		\textbf{8}
	\end{minipage} & \begin{minipage}[b]{\linewidth}\raggedleft
		\textbf{9}
	\end{minipage} & \begin{minipage}[b]{\linewidth}\raggedleft
		\textbf{10}
	\end{minipage} & \begin{minipage}[b]{\linewidth}\raggedleft
		\textbf{11}
	\end{minipage} & \begin{minipage}[b]{\linewidth}\raggedleft
		\textbf{12}
	\end{minipage} & \begin{minipage}[b]{\linewidth}\raggedleft
		\textbf{13}
	\end{minipage} & \begin{minipage}[b]{\linewidth}\raggedleft
		\textbf{14}
	\end{minipage} & \begin{minipage}[b]{\linewidth}\raggedleft
		\textbf{15}
	\end{minipage} & \begin{minipage}[b]{\linewidth}\raggedleft
		\textbf{16}
	\end{minipage} \\
	\midrule\noalign{}
	\endhead
	\bottomrule\noalign{}
	\endlastfoot
	\textbf{Instances:} & 6 & 36 & 124 & 189 & 175 & 157 & 104 & 71 & 49 &
	27 & 25 & 16 & 4 & 7 & 3 & 3 \\
\end{longtable}

Now suppose a somewhat larger population of \(9\) individuals, reducing
infectivity parameter to \(\alpha{=}4\) to maintain the same overall
rate of initial infection, with \cremoval times as given in
Table~\ref{tbl-cremovals2}. \CFTP delivers \(1000\) perfect draws using
\(15106\) innovations, partially tabulated in
Table~\ref{tbl-cremovals2}.

\begin{figure}[h]
	
	\centering{
		
		\includegraphics[width=\linewidth,height=2.5in,keepaspectratio]{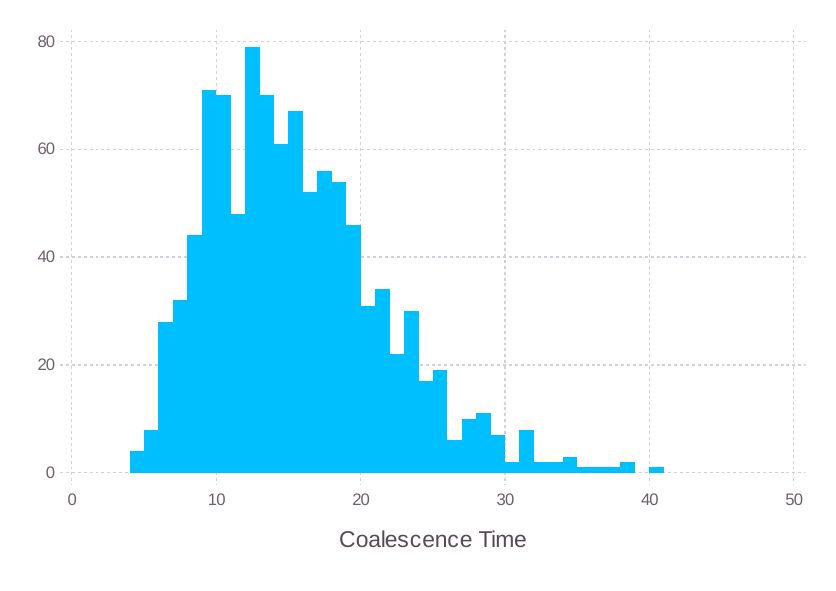}
		
	}
	
	\caption{\label{fig-hist-9}Small-population example
		(\(\Population{=}9\)): histogram of \(1000\) independent coalescence
		times.}
	
\end{figure}

The empirical coalescent time distribution (Table~\ref{tbl-simulation2})
now has sample mean \(15.1\) and sample median \(14\) and again the
upper tail is approximately exponential (Figure~\ref{fig-hist-9}).

\begin{longtable}[]{@{}
		>{\raggedright\arraybackslash}p{(\linewidth - 18\tabcolsep) * \real{0.2603}}
		>{\raggedright\arraybackslash}p{(\linewidth - 18\tabcolsep) * \real{0.0822}}
		>{\raggedright\arraybackslash}p{(\linewidth - 18\tabcolsep) * \real{0.0822}}
		>{\raggedright\arraybackslash}p{(\linewidth - 18\tabcolsep) * \real{0.0822}}
		>{\raggedright\arraybackslash}p{(\linewidth - 18\tabcolsep) * \real{0.0822}}
		>{\raggedright\arraybackslash}p{(\linewidth - 18\tabcolsep) * \real{0.0822}}
		>{\raggedright\arraybackslash}p{(\linewidth - 18\tabcolsep) * \real{0.0822}}
		>{\raggedright\arraybackslash}p{(\linewidth - 18\tabcolsep) * \real{0.0822}}
		>{\raggedright\arraybackslash}p{(\linewidth - 18\tabcolsep) * \real{0.0822}}
		>{\raggedright\arraybackslash}p{(\linewidth - 18\tabcolsep) * \real{0.0822}}@{}}
	\caption{Conditioned \removal (\(\CRemoval\)) times for population
		\(\Population{=}9\) and duration
		\(\Duration{=}1\).}\label{tbl-cremovals2}\tabularnewline
	\toprule\noalign{}
	\begin{minipage}[b]{\linewidth}\raggedright
		\textbf{\(\CRemoval\):}
	\end{minipage} & \begin{minipage}[b]{\linewidth}\raggedright
		\textbf{1}
	\end{minipage} & \begin{minipage}[b]{\linewidth}\raggedright
		\textbf{2}
	\end{minipage} & \begin{minipage}[b]{\linewidth}\raggedright
		\textbf{3}
	\end{minipage} & \begin{minipage}[b]{\linewidth}\raggedright
		\textbf{4}
	\end{minipage} & \begin{minipage}[b]{\linewidth}\raggedright
		\textbf{5}
	\end{minipage} & \begin{minipage}[b]{\linewidth}\raggedright
		\textbf{6}
	\end{minipage} & \begin{minipage}[b]{\linewidth}\raggedright
		\textbf{7}
	\end{minipage} & \begin{minipage}[b]{\linewidth}\raggedright
		\textbf{8}
	\end{minipage} & \begin{minipage}[b]{\linewidth}\raggedright
		\textbf{9}
	\end{minipage} \\
	\midrule\noalign{}
	\endfirsthead
	\toprule\noalign{}
	\begin{minipage}[b]{\linewidth}\raggedright
		\textbf{\(\CRemoval\):}
	\end{minipage} & \begin{minipage}[b]{\linewidth}\raggedright
		\textbf{1}
	\end{minipage} & \begin{minipage}[b]{\linewidth}\raggedright
		\textbf{2}
	\end{minipage} & \begin{minipage}[b]{\linewidth}\raggedright
		\textbf{3}
	\end{minipage} & \begin{minipage}[b]{\linewidth}\raggedright
		\textbf{4}
	\end{minipage} & \begin{minipage}[b]{\linewidth}\raggedright
		\textbf{5}
	\end{minipage} & \begin{minipage}[b]{\linewidth}\raggedright
		\textbf{6}
	\end{minipage} & \begin{minipage}[b]{\linewidth}\raggedright
		\textbf{7}
	\end{minipage} & \begin{minipage}[b]{\linewidth}\raggedright
		\textbf{8}
	\end{minipage} & \begin{minipage}[b]{\linewidth}\raggedright
		\textbf{9}
	\end{minipage} \\
	\midrule\noalign{}
	\endhead
	\bottomrule\noalign{}
	\endlastfoot
	\textbf{time:} & 0.026 & 0.161 & 0.398 & 0.412 & 0.421 & 0.426 & 0.494 &
	0.526 & 0.913 \\
\end{longtable}

\begin{longtable}[]{@{}
		>{\raggedright\arraybackslash}p{(\linewidth - 32\tabcolsep) * \real{0.2016}}
		>{\raggedleft\arraybackslash}p{(\linewidth - 32\tabcolsep) * \real{0.0465}}
		>{\raggedleft\arraybackslash}p{(\linewidth - 32\tabcolsep) * \real{0.0465}}
		>{\raggedleft\arraybackslash}p{(\linewidth - 32\tabcolsep) * \real{0.0465}}
		>{\raggedleft\arraybackslash}p{(\linewidth - 32\tabcolsep) * \real{0.0465}}
		>{\raggedleft\arraybackslash}p{(\linewidth - 32\tabcolsep) * \real{0.0465}}
		>{\raggedleft\arraybackslash}p{(\linewidth - 32\tabcolsep) * \real{0.0465}}
		>{\raggedleft\arraybackslash}p{(\linewidth - 32\tabcolsep) * \real{0.0465}}
		>{\raggedleft\arraybackslash}p{(\linewidth - 32\tabcolsep) * \real{0.0465}}
		>{\raggedleft\arraybackslash}p{(\linewidth - 32\tabcolsep) * \real{0.0465}}
		>{\raggedleft\arraybackslash}p{(\linewidth - 32\tabcolsep) * \real{0.0543}}
		>{\raggedleft\arraybackslash}p{(\linewidth - 32\tabcolsep) * \real{0.0543}}
		>{\raggedleft\arraybackslash}p{(\linewidth - 32\tabcolsep) * \real{0.0543}}
		>{\raggedleft\arraybackslash}p{(\linewidth - 32\tabcolsep) * \real{0.0543}}
		>{\raggedleft\arraybackslash}p{(\linewidth - 32\tabcolsep) * \real{0.0543}}
		>{\raggedleft\arraybackslash}p{(\linewidth - 32\tabcolsep) * \real{0.0543}}
		>{\raggedleft\arraybackslash}p{(\linewidth - 32\tabcolsep) * \real{0.0543}}@{}}
	\caption{Partial tabulation of counts of instances of \(1000\) simulated
		coalescent times for population
		\(\Population{=}10\).}\label{tbl-simulation2}\tabularnewline
	\toprule\noalign{}
	\begin{minipage}[b]{\linewidth}\raggedright
		\textbf{\(\tau^\text{coal}\):}
	\end{minipage} & \begin{minipage}[b]{\linewidth}\raggedleft
		\textbf{1}
	\end{minipage} & \begin{minipage}[b]{\linewidth}\raggedleft
		\textbf{2}
	\end{minipage} & \begin{minipage}[b]{\linewidth}\raggedleft
		\textbf{3}
	\end{minipage} & \begin{minipage}[b]{\linewidth}\raggedleft
		\textbf{4}
	\end{minipage} & \begin{minipage}[b]{\linewidth}\raggedleft
		\textbf{5}
	\end{minipage} & \begin{minipage}[b]{\linewidth}\raggedleft
		\textbf{6}
	\end{minipage} & \begin{minipage}[b]{\linewidth}\raggedleft
		\textbf{7}
	\end{minipage} & \begin{minipage}[b]{\linewidth}\raggedleft
		\textbf{8}
	\end{minipage} & \begin{minipage}[b]{\linewidth}\raggedleft
		\textbf{9}
	\end{minipage} & \begin{minipage}[b]{\linewidth}\raggedleft
		\textbf{10}
	\end{minipage} & \begin{minipage}[b]{\linewidth}\raggedleft
		\textbf{11}
	\end{minipage} & \begin{minipage}[b]{\linewidth}\raggedleft
		\textbf{12}
	\end{minipage} & \begin{minipage}[b]{\linewidth}\raggedleft
		\textbf{13}
	\end{minipage} & \begin{minipage}[b]{\linewidth}\raggedleft
		\textbf{14}
	\end{minipage} & \begin{minipage}[b]{\linewidth}\raggedleft
		\textbf{15}
	\end{minipage} & \begin{minipage}[b]{\linewidth}\raggedleft
		\textbf{16}
	\end{minipage} \\
	\midrule\noalign{}
	\endfirsthead
	\toprule\noalign{}
	\begin{minipage}[b]{\linewidth}\raggedright
		\textbf{\(\tau^\text{coal}\):}
	\end{minipage} & \begin{minipage}[b]{\linewidth}\raggedleft
		\textbf{1}
	\end{minipage} & \begin{minipage}[b]{\linewidth}\raggedleft
		\textbf{2}
	\end{minipage} & \begin{minipage}[b]{\linewidth}\raggedleft
		\textbf{3}
	\end{minipage} & \begin{minipage}[b]{\linewidth}\raggedleft
		\textbf{4}
	\end{minipage} & \begin{minipage}[b]{\linewidth}\raggedleft
		\textbf{5}
	\end{minipage} & \begin{minipage}[b]{\linewidth}\raggedleft
		\textbf{6}
	\end{minipage} & \begin{minipage}[b]{\linewidth}\raggedleft
		\textbf{7}
	\end{minipage} & \begin{minipage}[b]{\linewidth}\raggedleft
		\textbf{8}
	\end{minipage} & \begin{minipage}[b]{\linewidth}\raggedleft
		\textbf{9}
	\end{minipage} & \begin{minipage}[b]{\linewidth}\raggedleft
		\textbf{10}
	\end{minipage} & \begin{minipage}[b]{\linewidth}\raggedleft
		\textbf{11}
	\end{minipage} & \begin{minipage}[b]{\linewidth}\raggedleft
		\textbf{12}
	\end{minipage} & \begin{minipage}[b]{\linewidth}\raggedleft
		\textbf{13}
	\end{minipage} & \begin{minipage}[b]{\linewidth}\raggedleft
		\textbf{14}
	\end{minipage} & \begin{minipage}[b]{\linewidth}\raggedleft
		\textbf{15}
	\end{minipage} & \begin{minipage}[b]{\linewidth}\raggedleft
		\textbf{16}
	\end{minipage} \\
	\midrule\noalign{}
	\endhead
	\bottomrule\noalign{}
	\endlastfoot
	\textbf{Instances:} & 0 & 0 & 0 & 4 & 8 & 28 & 32 & 44 & 71 & 70 & 48 &
	79 & 70 & 61 & 67 & 52 \\
\end{longtable}

\begin{figure}
	
	\begin{minipage}[t]{\linewidth}
		
		\centering{
			
			\includegraphics[width=0.8\linewidth,height=\textheight,keepaspectratio]{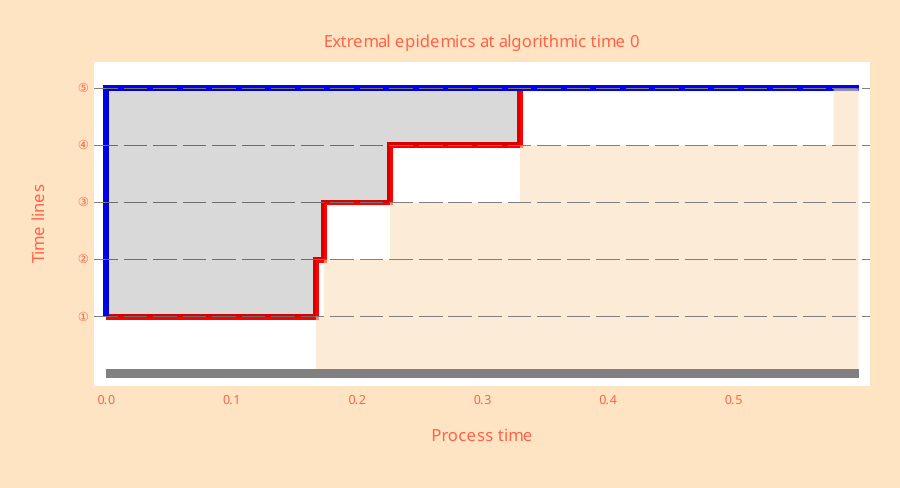}
			
		}
		
		\subcaption{\label{fig-update-a}Extreme trajectories at
			\algorithmictime 0 with removal region (light brown).}
		
	\end{minipage}%
	\newline
	\begin{minipage}[t]{\linewidth}
		
		\centering{
			
			\includegraphics[width=0.8\linewidth,height=\textheight,keepaspectratio]{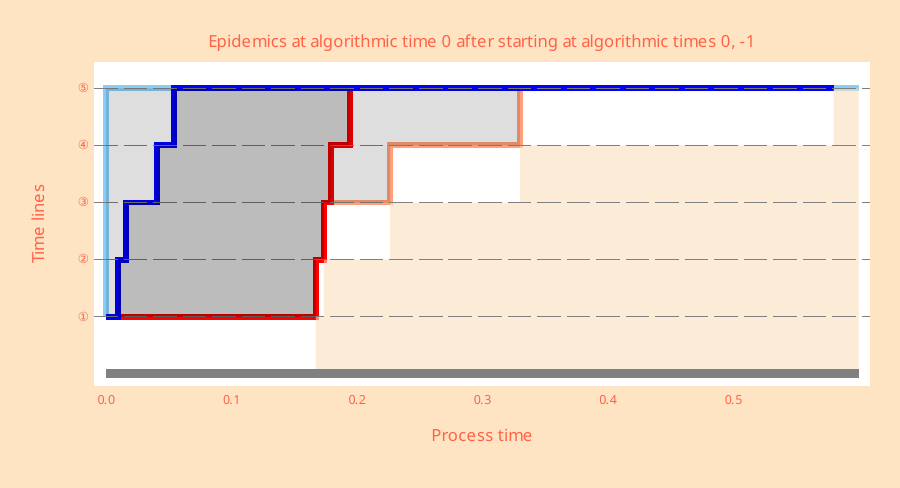}
			
		}
		
		\subcaption{\label{fig-update-b}Plus trajectories at \algorithmictime 0,
			from extremes at time -1.}
		
	\end{minipage}%
	\newline
	\begin{minipage}[t]{\linewidth}
		
		\centering{
			
			\includegraphics[width=0.8\linewidth,height=\textheight,keepaspectratio]{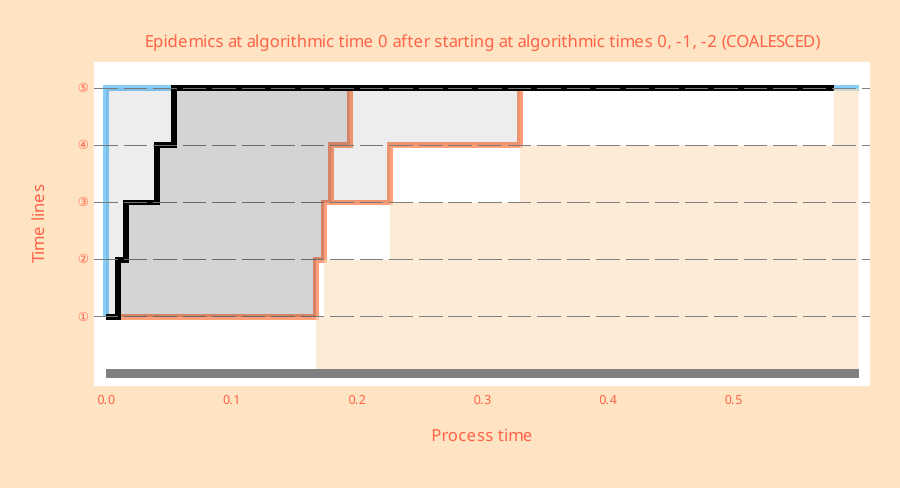}
			
		}
		
		\subcaption{\label{fig-update-c}Plus coalesced trajectory (black) at
			\algorithmictime 0, from extremes at time -2.}
		
	\end{minipage}%
	
	\caption{\label{fig-update}Small-population example
		(\(\Population{=}5\)) of \CFTP, graphing functions
		\(\trajConditionedUpper{\cdot}\).}
	
\end{figure}%

\newpage{}

The actual development in \algorithmictime of \CFTP is illustrated in
Figure~\ref{fig-update} for the case of population \(\Population{=}5\),
graphing the functions \(\trajConditionedUpper{\cdot}\) (fast and slow
versions) and \(\trajConditionedLower{\cdot}\) obtained at
\algorithmictime \(0\) for successively earlier starts of the
\CFTP cycle. Coalescence happens rapidly for this small population:
coalescence occurs at \algorithmictime \(-2\).
Section~\ref{sec-smallpox-dataset} will discuss an example of more
realistic size, requiring significantly more computational effort.

\subsection{Comparison with an accept-reject
	method}\label{sec-accept-reject}

\emph{In principle} perfect simulations of a conditioned \SIR epidemic
(with all \cremoval times specified) can be produced by an accept-reject
method, as follows:

\begin{enumerate}
	\def\labelenumi{\arabic{enumi}.}
	
	\item
	construct a set of \cremovals located at the specified times for
	\cremovals with randomised marks (subject to the constraint that
	\(i^\text{th}\) \cremoval has target mark \(i\) or higher, since
	otherwise the test in item 4 below will fail);
	\item
	add these to a \FreeInnovation;
	\item
	compute the resulting free epidemic and
	\item
	test whether resulting \removals match exactly with the specified
	\cremoval times.
\end{enumerate}

If the test at step 4 is satisfied then the result is an exact draw from
the conditioned \SIR epidemic (this follows from the representation of
the conditioning in two stages which was discussed in
Lemma~\ref{lem-conditioning}); otherwise repeat the procedure based on a
new independent \FreeInnovation.

Unsurprisingly, an empirical investigation indicates that this
accept-reject method compares poorly with \CFTP. Consider a simple
representative example as introduced in Section~\ref{sec-two-examples}:
an \SIR epidemic in a population of \(5\) individuals, simulated from
\(I_{0_{-}}{\equiv}1\) over process time \([0,1]\), with infectivity
parameter \(\alpha{=}8\) and \removal  parameter \(\beta{=}3\),
specifying \cremoval times using Table~\ref{tbl-cremovals1}.
Table~\ref{tbl-accrej1} shows that \(6769\) proposals out of \(10000\)
manage to infect the entire population, but only \emph{one} of these
\activates all the specified \cremovals and no other \removals.

\begin{longtable}[]{@{}lrrrrr@{}}
	\caption{Summary of results of accept-reject method applied to
		population \(\Population{=}5\).}\label{tbl-accrej1}\tabularnewline
	\toprule\noalign{}
	\textbf{Final Number} & \textbf{1} & \textbf{2} & \textbf{3} &
	\textbf{4} & \textbf{5} \\
	\midrule\noalign{}
	\endfirsthead
	\toprule\noalign{}
	\textbf{Final Number} & \textbf{1} & \textbf{2} & \textbf{3} &
	\textbf{4} & \textbf{5} \\
	\midrule\noalign{}
	\endhead
	\bottomrule\noalign{}
	\endlastfoot
	Susceptibles & 277 & 160 & 268 & 1582 & 0 \\
	Infected & 887 & 55 & 3 & 0 & 0 \\
	Removed & 1582 & 271 & 216 & 1162 & 6769 \\
	\activated \(\Removal\) & 1357 & 1831 & 3341 & 2269 & 408 \\
	\activated \(\CRemoval\) & 3698 & 3399 & 1346 & 142 & 1 \\
\end{longtable}

Matters are still worse if the population is increased to \(9\)
individuals. Consider \cremoval times from Table~\ref{tbl-cremovals2}
(as in the second example of Section~\ref{sec-two-examples}). This leads
to extremely low acceptance probabilities. Table~\ref{tbl-accrej2} shows
that \(6567\) proposals out of \(10000\) manage to infect the entire
population, but \emph{none} \activate precisely \(9\) \cremovals at the
set of specified times (thus \activating no other \removals), and the
best performing cases \activate only \(6\) of the \(9\) specified
\cremovals. So the accept-reject method has an impractically low yield,
even in the case of such modest population sizes.

\begin{longtable}[]{@{}
		>{\raggedright\arraybackslash}p{(\linewidth - 18\tabcolsep) * \real{0.3165}}
		>{\raggedleft\arraybackslash}p{(\linewidth - 18\tabcolsep) * \real{0.0759}}
		>{\raggedleft\arraybackslash}p{(\linewidth - 18\tabcolsep) * \real{0.0759}}
		>{\raggedleft\arraybackslash}p{(\linewidth - 18\tabcolsep) * \real{0.0759}}
		>{\raggedleft\arraybackslash}p{(\linewidth - 18\tabcolsep) * \real{0.0759}}
		>{\raggedleft\arraybackslash}p{(\linewidth - 18\tabcolsep) * \real{0.0759}}
		>{\raggedleft\arraybackslash}p{(\linewidth - 18\tabcolsep) * \real{0.0759}}
		>{\raggedleft\arraybackslash}p{(\linewidth - 18\tabcolsep) * \real{0.0759}}
		>{\raggedleft\arraybackslash}p{(\linewidth - 18\tabcolsep) * \real{0.0759}}
		>{\raggedleft\arraybackslash}p{(\linewidth - 18\tabcolsep) * \real{0.0759}}@{}}
	\caption{Breakdown of results of accept-reject method applied to
		population \(\Population{=}9\).}\label{tbl-accrej2}\tabularnewline
	\toprule\noalign{}
	\begin{minipage}[b]{\linewidth}\raggedright
		\textbf{Final Number}
	\end{minipage} & \begin{minipage}[b]{\linewidth}\raggedleft
		\textbf{1}
	\end{minipage} & \begin{minipage}[b]{\linewidth}\raggedleft
		\textbf{2}
	\end{minipage} & \begin{minipage}[b]{\linewidth}\raggedleft
		\textbf{3}
	\end{minipage} & \begin{minipage}[b]{\linewidth}\raggedleft
		\textbf{4}
	\end{minipage} & \begin{minipage}[b]{\linewidth}\raggedleft
		\textbf{5}
	\end{minipage} & \begin{minipage}[b]{\linewidth}\raggedleft
		\textbf{6}
	\end{minipage} & \begin{minipage}[b]{\linewidth}\raggedleft
		\textbf{7}
	\end{minipage} & \begin{minipage}[b]{\linewidth}\raggedleft
		\textbf{8}
	\end{minipage} & \begin{minipage}[b]{\linewidth}\raggedleft
		\textbf{9}
	\end{minipage} \\
	\midrule\noalign{}
	\endfirsthead
	\toprule\noalign{}
	\begin{minipage}[b]{\linewidth}\raggedright
		\textbf{Final Number}
	\end{minipage} & \begin{minipage}[b]{\linewidth}\raggedleft
		\textbf{1}
	\end{minipage} & \begin{minipage}[b]{\linewidth}\raggedleft
		\textbf{2}
	\end{minipage} & \begin{minipage}[b]{\linewidth}\raggedleft
		\textbf{3}
	\end{minipage} & \begin{minipage}[b]{\linewidth}\raggedleft
		\textbf{4}
	\end{minipage} & \begin{minipage}[b]{\linewidth}\raggedleft
		\textbf{5}
	\end{minipage} & \begin{minipage}[b]{\linewidth}\raggedleft
		\textbf{6}
	\end{minipage} & \begin{minipage}[b]{\linewidth}\raggedleft
		\textbf{7}
	\end{minipage} & \begin{minipage}[b]{\linewidth}\raggedleft
		\textbf{8}
	\end{minipage} & \begin{minipage}[b]{\linewidth}\raggedleft
		\textbf{9}
	\end{minipage} \\
	\midrule\noalign{}
	\endhead
	\bottomrule\noalign{}
	\endlastfoot
	Susceptibles & 123 & 27 & 11 & 15 & 21 & 40 & 143 & 1215 & 0 \\
	Infected & 1633 & 196 & 10 & 1 & 0 & 0 & 0 & 0 & 0 \\
	Removed & 1215 & 143 & 40 & 21 & 16 & 21 & 225 & 1752 & 6567 \\
	\activated \(\Removal\) & 855 & 95 & 101 & 436 & 1365 & 2519 & 2561 &
	1361 & 261 \\
	\activated \(\CRemoval\) & 2322 & 2864 & 2325 & 1018 & 229 & 28 & 0 & 0
	& 0 \\
\end{longtable}

Of course the accept-reject method does less work per proposal, as it
does not need to compute fast and slow epidemics. Nevertheless its
impracticality is apparent: these results suggest the clear superiority
of the \CFTP approach.

\subsection{An example based on a smallpox
	dataset}\label{sec-smallpox-dataset}

The final example of this section discusses the \CFTP approach for a
``real-life'' dataset. We adapt data given in O'Neill \& Roberts
\cite{ONeillRoberts-1999}, concerning a smallpox
outbreak in a closed community of \(\Population{=}120\) individuals in
Abakaliki, Nigeria \cite{Bailey-1975}. Removals
are separated by inter-removal times (listed in
Table~\ref{tbl-interremovals}) as specified by O'Neill \& Roberts
\cite{ONeillRoberts-1999}; in our analysis we adapt
these data by adding \(\eps{=}0.001\) to inter-removal times which are
zero, in order to avoid coincident \removal times. The focus on
inter-removal times implies a \removal at time \(0\). Specific
infectivity and removal rates (\(\alpha{=}0.0008\), \(\beta{=}0.088\))
are chosen following O'Neill \& Roberts
\cite{ONeillRoberts-1999}, who credit Frank Ball for
obtaining these rates by maximum likelihood estimation.

\begin{longtable}[]{@{}
		>{\raggedright\arraybackslash}p{(\linewidth - 56\tabcolsep) * \real{0.0345}}
		>{\raggedright\arraybackslash}p{(\linewidth - 56\tabcolsep) * \real{0.0345}}
		>{\raggedright\arraybackslash}p{(\linewidth - 56\tabcolsep) * \real{0.0345}}
		>{\raggedright\arraybackslash}p{(\linewidth - 56\tabcolsep) * \real{0.0345}}
		>{\raggedright\arraybackslash}p{(\linewidth - 56\tabcolsep) * \real{0.0345}}
		>{\raggedright\arraybackslash}p{(\linewidth - 56\tabcolsep) * \real{0.0345}}
		>{\raggedright\arraybackslash}p{(\linewidth - 56\tabcolsep) * \real{0.0345}}
		>{\raggedright\arraybackslash}p{(\linewidth - 56\tabcolsep) * \real{0.0345}}
		>{\raggedright\arraybackslash}p{(\linewidth - 56\tabcolsep) * \real{0.0345}}
		>{\raggedright\arraybackslash}p{(\linewidth - 56\tabcolsep) * \real{0.0345}}
		>{\raggedright\arraybackslash}p{(\linewidth - 56\tabcolsep) * \real{0.0345}}
		>{\raggedright\arraybackslash}p{(\linewidth - 56\tabcolsep) * \real{0.0345}}
		>{\raggedright\arraybackslash}p{(\linewidth - 56\tabcolsep) * \real{0.0345}}
		>{\raggedright\arraybackslash}p{(\linewidth - 56\tabcolsep) * \real{0.0345}}
		>{\raggedright\arraybackslash}p{(\linewidth - 56\tabcolsep) * \real{0.0345}}
		>{\raggedright\arraybackslash}p{(\linewidth - 56\tabcolsep) * \real{0.0345}}
		>{\raggedright\arraybackslash}p{(\linewidth - 56\tabcolsep) * \real{0.0345}}
		>{\raggedright\arraybackslash}p{(\linewidth - 56\tabcolsep) * \real{0.0345}}
		>{\raggedright\arraybackslash}p{(\linewidth - 56\tabcolsep) * \real{0.0345}}
		>{\raggedright\arraybackslash}p{(\linewidth - 56\tabcolsep) * \real{0.0345}}
		>{\raggedright\arraybackslash}p{(\linewidth - 56\tabcolsep) * \real{0.0345}}
		>{\raggedright\arraybackslash}p{(\linewidth - 56\tabcolsep) * \real{0.0345}}
		>{\raggedright\arraybackslash}p{(\linewidth - 56\tabcolsep) * \real{0.0345}}
		>{\raggedright\arraybackslash}p{(\linewidth - 56\tabcolsep) * \real{0.0345}}
		>{\raggedright\arraybackslash}p{(\linewidth - 56\tabcolsep) * \real{0.0345}}
		>{\raggedright\arraybackslash}p{(\linewidth - 56\tabcolsep) * \real{0.0345}}
		>{\raggedright\arraybackslash}p{(\linewidth - 56\tabcolsep) * \real{0.0345}}
		>{\raggedright\arraybackslash}p{(\linewidth - 56\tabcolsep) * \real{0.0345}}
		>{\raggedright\arraybackslash}p{(\linewidth - 56\tabcolsep) * \real{0.0345}}@{}}
	\caption{Inter-removal times (in days) for Abakaliki smallpox
		outbreak.}\label{tbl-interremovals}\tabularnewline
	\toprule\noalign{}
	\endfirsthead
	\endhead
	\bottomrule\noalign{}
	\endlastfoot
	13 & 7 & 2 & 3 & 0 & 0 & 1 & 4 & 5 & 3 & 2 & 0 & 2 & 0 & 5 & 3 & 1 & 4 &
	0 & 1 & 1 & 1 & 2 & 0 & 1 & 5 & 0 & 5 & 5 \\
\end{longtable}

We assume that the \(30\) specified \removals are the only ones that
occur \emph{over all time}, and that all actual \removals at
\emph{whatever} time are observed. This implies the epidemic can infect
only the \(30\) individuals whose \removals are determined by
Table~\ref{tbl-interremovals}, hence constraining the fastest possible
epidemic and so permitting a very necessary speed-up of the resulting
\CFTP algorithm.

We choose a prior distribution for the number of \infectives present at
the time of the first \removal, based on the reasonable prior belief
that the epidemic is initiated by just one index case. Consider the
joint distribution for the times \(z{=}z_\text{index}\) of the index
case and of the first removal \(x{=}x_\text{removal}{>}z\), also the
number \(k\) of individuals infected immediately after the time of the
first removal \(x\): \[
\pi(z){\;{\operatorname{d}}{z}}\;f(x-z){\;{\operatorname{d}}{x}}
\times g(k | z,x)\,.
\] Here \(\pi\) and \(f\) are probability densities while
\(g(k | z, x)\) is a probability mass function with unit sum \(1\) over
\(k{=}0{,}1{,}\ldots\) which is conditional on \(z\) and \(x\) (in fact
\(x{-}z\) is sufficient). The marginal joint density
\((z,x)\mapsto\pi(z)\,f(x-z)\) is proportional to the conditional
density for \(z\) given \(x\) as a function of \(z\). It is convenient
to allow \(\pi\) to be improper uniform over \((-\infty,0)\) (Bayesian
purists are invited to consider this as a limiting case of
non-decreasing priors over \((-\infty,0)\)) so that the conditional
density for \(z\) given \(x{=}0\) is actually given by \(f(-z)\) (for
\(z{<}0\)). Given \(x{=}0\), the marginal conditional distribution for
\(k\) (integrating out \(z\)) is
\(\int_{-\infty}^0 f(-z) g(k | z, 0){\operatorname{d}{z}}
=\int_0^\infty f(z) g(k | 0, z){\operatorname{d}{z}}\), the probability
mass function for the number of \infectives immediately after first
\removal.

The process of \infectives stopped at the first \removal forms a birth
process, with transition rates (for \(m\) \infectives and zero
\removals) \[
\begin{aligned}
	&\text{infection occurs at rate }& (\Population-m) m \alpha\,, \\
	&\text{first \removal occurs at rate }  &  m \beta\,.
\end{aligned}
\] So the chance that the next transition is an \infection  (rather than
the first \removal) is \[
\frac{(\Population-m) m \alpha}{(\Population-m) m \alpha + m \beta}\quad=\quad
\frac{(\Population-m)\alpha }{(\Population-m)\alpha + \beta}
\quad=\quad
\frac{1}{1+ \beta/((\Population-m) \alpha)}\,,
\] decaying monotonically in \(m\). (So the prior for the number of
\infectives immediately after the first \removal is sub-geometric.) In
the particular case being considered (\(\Population{=}120\),
\(\alpha{=}0.0008\), \(\beta{=}0.088\)) the chance of the first
transition being an \infection is \[
\left(1+ \tfrac{1}{119}\tfrac{\beta}{\alpha}\right)^{-1}\quad=\quad
0.51966\ldots\,.
\]

Hence the random number \(M{\geq}1\) of \infections (including single
index case and occurring before first \removal, thus including the
\infection removed at that time) satisfies
\begin{equation}\protect\phantomsection\label{eq-prior-distribution}{
		\begin{aligned}
			\Prob{M=m}\quad&=\quad
			\\&
			\frac{(\Population-1) \alpha}{(\Population-1) \alpha + \beta}
			\times
			\ldots
			\times
			\frac{(\Population-m+1) \alpha}{(\Population-m+1) \alpha + (m-1) \beta}
			\times
			\frac{m \beta}{(\Population-m) \alpha + m \beta}\,.
		\end{aligned}
}\end{equation} Equation \eqref{eq-prior-distribution} determines our
prior distribution for the number of infected individuals at time
\(0_{-}\) (just before the first \removal at time \(0\)). Proposals for
new values of \(I_{0_{-}}\) can be based on draws from this prior; the
proposal is accepted if the new value does not lead to alteration of the
pattern of \cremovals (this corresponds to the \texttt{IS} sampler
discussed in Definition~\ref{def-initial-monotonicity}). (In particular,
if there is more than one \cremoval then the proposal \(I_{0_{-}}{=}1\)
will always be rejected!)

\begin{figure}[t]
	
	\begin{minipage}[t]{0.50\linewidth}
		
		\raisebox{-\height}{
			
			 {\includegraphics[width=\linewidth]{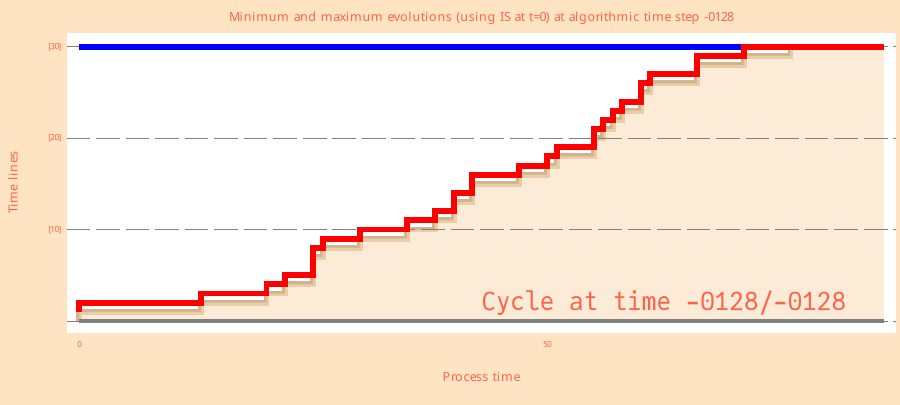}}
			
		}
		
	\end{minipage}%
	\begin{minipage}[t]{0.50\linewidth}
		
		\raisebox{-\height}{
			
			 {\includegraphics[width=\linewidth]{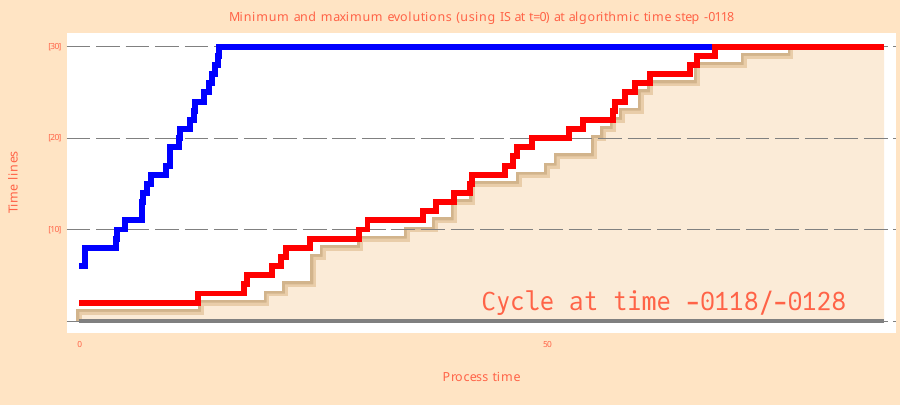}}
			
		}
		
	\end{minipage}%
	\newline
	\begin{minipage}[t]{0.50\linewidth}
		
		\raisebox{-\height}{
			
			 {\includegraphics[width=\linewidth]{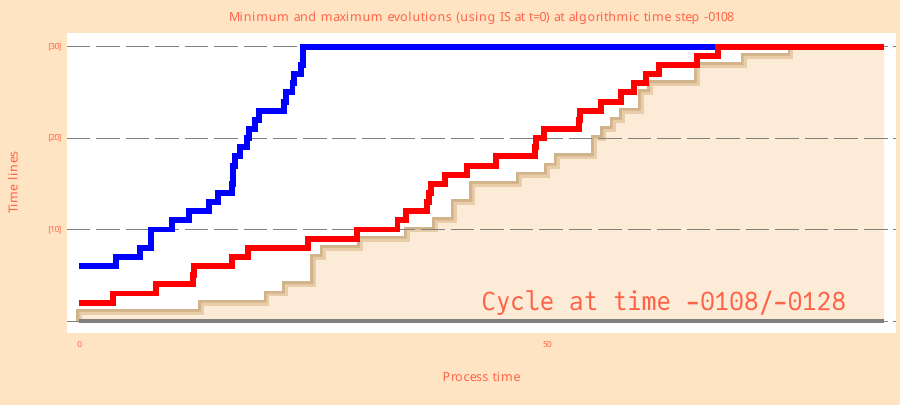}}
			
		}
		
	\end{minipage}%
	\begin{minipage}[t]{0.50\linewidth}
		
		\raisebox{-\height}{
			
			 {\includegraphics[width=\linewidth]{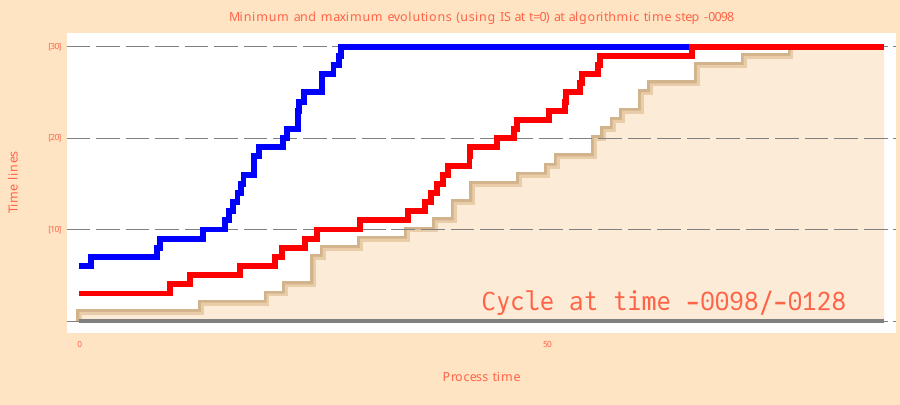}}
			
		}
		
	\end{minipage}%
	\newline
	\begin{minipage}[t]{0.50\linewidth}
		
		\raisebox{-\height}{
			
			 {\includegraphics[width=\linewidth]{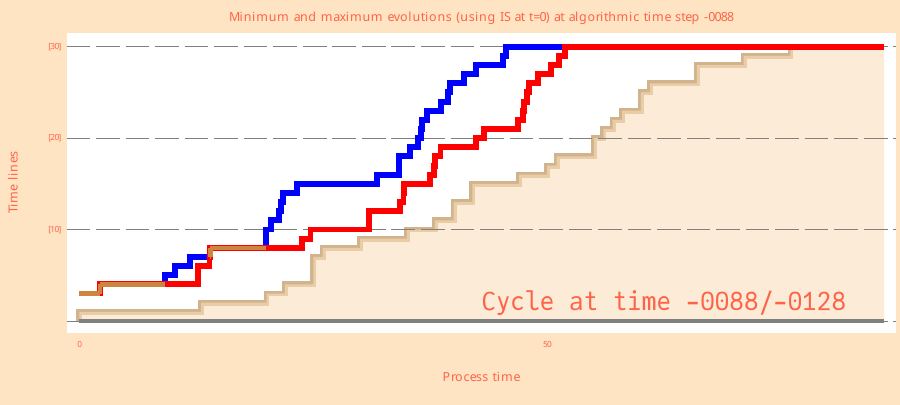}}
			
		}
		
	\end{minipage}%
	\begin{minipage}[t]{0.50\linewidth}
		
		\raisebox{-\height}{
			
			 {\includegraphics[width=\linewidth]{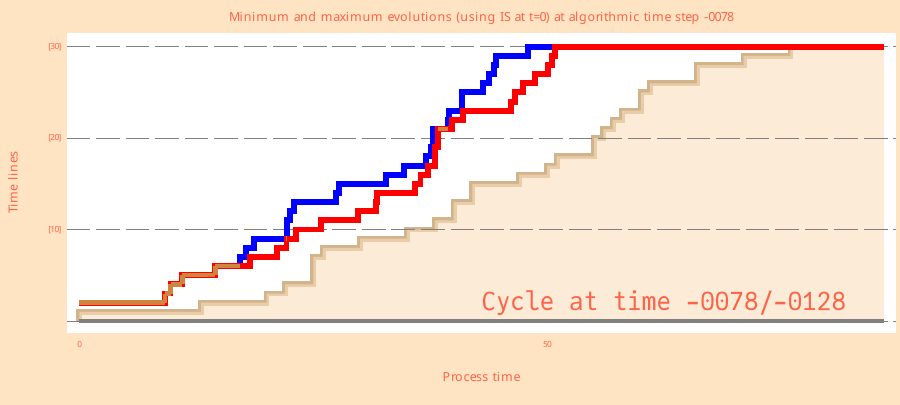}}
			
		}
		
	\end{minipage}%
	\newline
	\begin{minipage}[t]{0.50\linewidth}
		
		\raisebox{-\height}{
			
			 {\includegraphics[width=\linewidth]{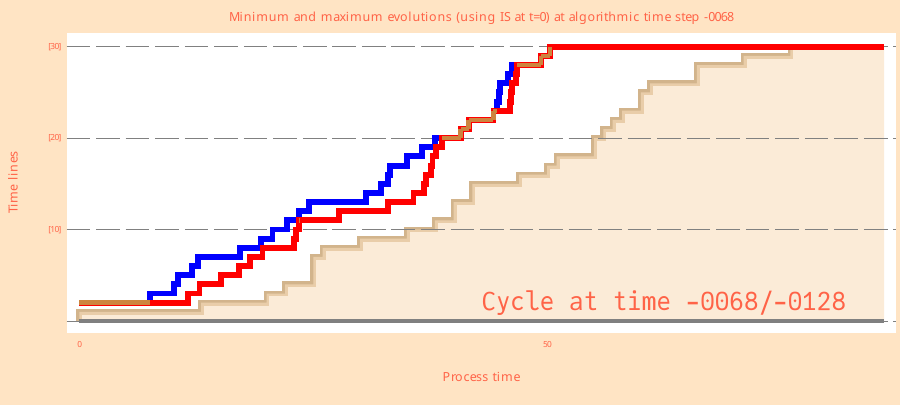}}
			
		}
		
	\end{minipage}%
	\begin{minipage}[t]{0.50\linewidth}
		
		\raisebox{-\height}{
			
			 {\includegraphics[width=\linewidth]{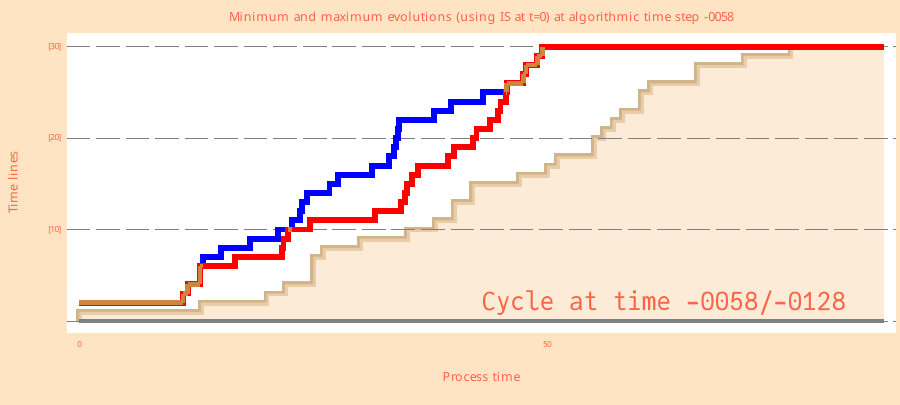}}
			
		}
		
	\end{minipage}%
	
	\caption{\label{fig-CFTP1}\CFTP results of a cycle started from
		\algorithmictime \(-128\) at \algorithmictimes \(-128\), \(-118\),
		\ldots, \(-58\) (Figure~\ref{fig-CFTP2} displays subsequent times).
		Maximal \trajectories determined by active \infections and
		\cremovals are coloured blue, minimal \trajectories are coloured red.
		The \removal region is coloured light brown with boundary coloured
		darker brown.}
	
\end{figure}

\begin{figure}[t]
	
	\begin{minipage}[t]{0.50\linewidth}
		
		\raisebox{-\height}{
			
			 {\includegraphics[width=\linewidth]{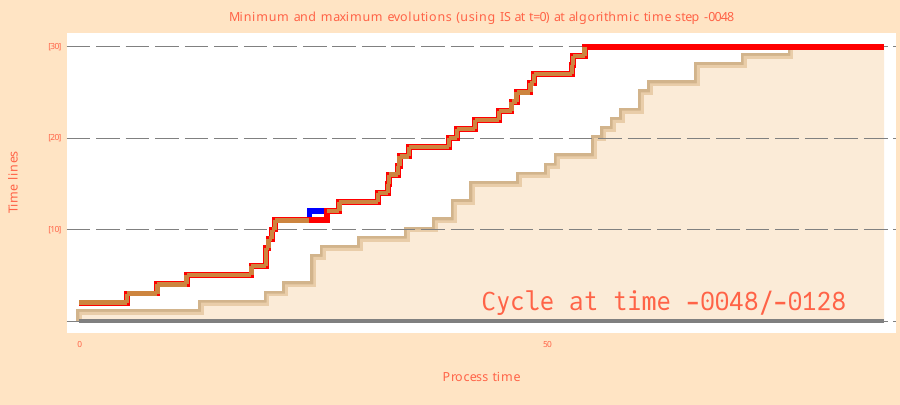}}
			
		}
		
	\end{minipage}%
	\begin{minipage}[t]{0.50\linewidth}
		
		\raisebox{-\height}{
			
			 {\includegraphics[width=\linewidth]{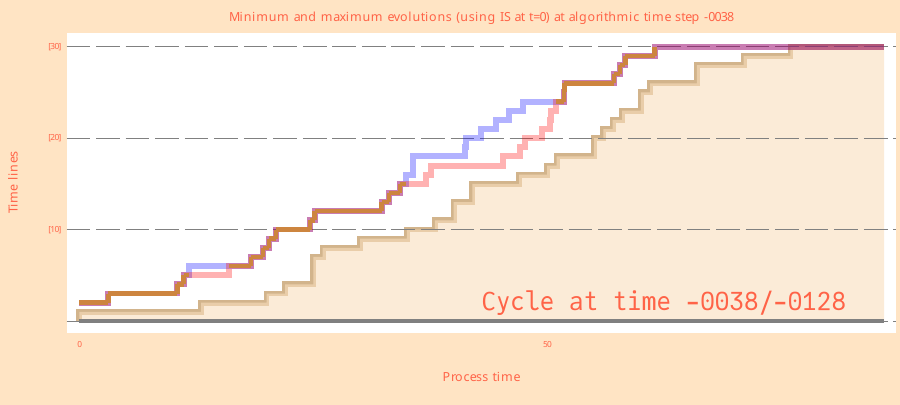}}
			
		}
		
	\end{minipage}%
	\newline
	\begin{minipage}[t]{0.50\linewidth}
		
		\raisebox{-\height}{
			
			 {\includegraphics[width=\linewidth]{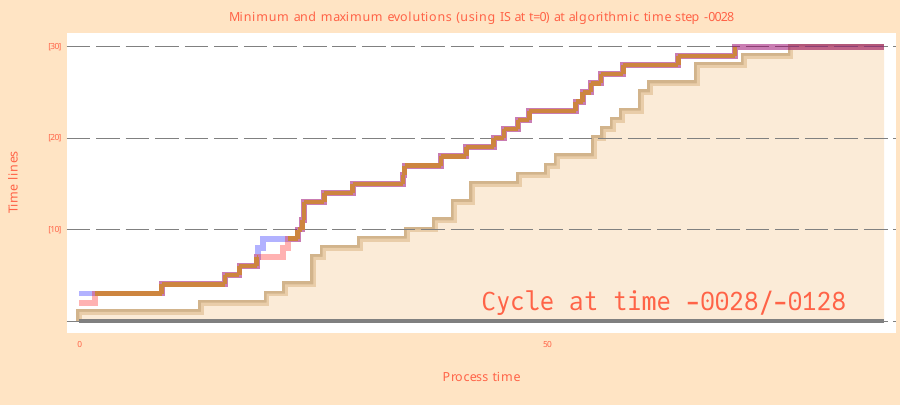}}
			
		}
		
	\end{minipage}%
	\begin{minipage}[t]{0.50\linewidth}
		
		\raisebox{-\height}{
			
			 {\includegraphics[width=\linewidth]{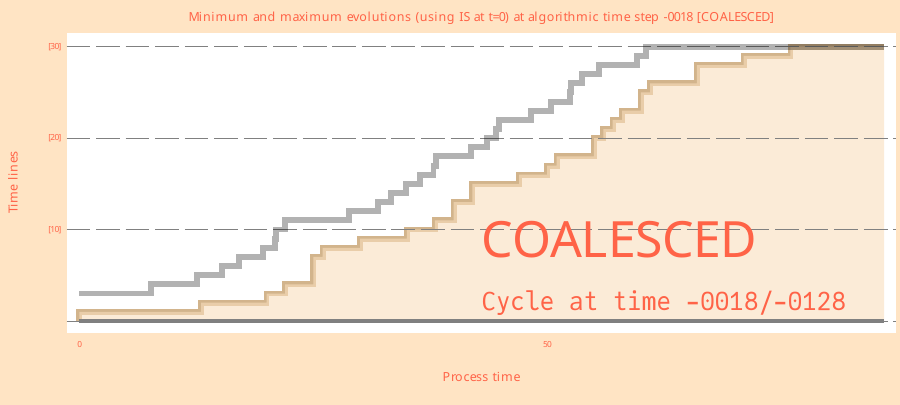}}
			
		}
		
	\end{minipage}%
	\newline
	\begin{minipage}[t]{0.50\linewidth}
		
		\raisebox{-\height}{
			
			 {\includegraphics[width=\linewidth]{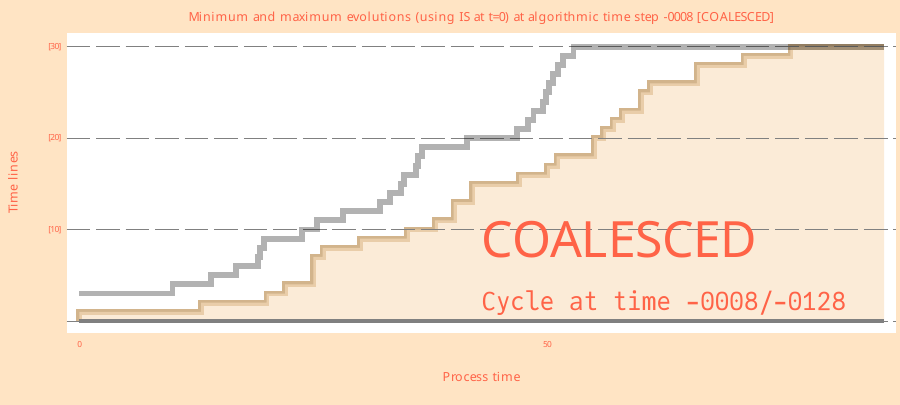}}
			
		}
		
	\end{minipage}%
	\begin{minipage}[t]{0.50\linewidth}
		
		\raisebox{-\height}{
			
			 {\includegraphics[width=\linewidth]{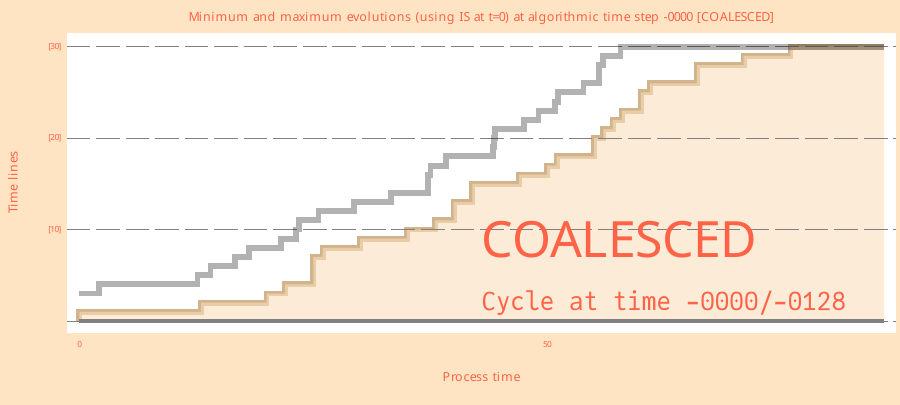}}
			
		}
		
	\end{minipage}%
	
	\caption{\label{fig-CFTP2}(Figure~\ref{fig-CFTP1} continued)
		\CFTP results of a cycle started from \algorithmictime \(-128\) at
		\algorithmictimes \(-48\), \(-38\), \(-28\), \(-18\), \(-8\) and \(0\).
		Maximal \trajectories determined by active \infections and
		\cremovals are coloured blue, minimal \trajectories are coloured red,
		except that coalesced portions of \trajectories determined by active
		\infections and \cremovals are coloured orange, and completely coalesced
		\trajectories are coloured black. The \removal region is coloured light
		brown with boundary coloured darker brown. The coalesced
		\trajectory delivers a perfect draw from conditioned epidemic
		equilibrium at \algorithmictime \(0\).}
	
\end{figure}

This yields a fully specified \CFTP algorithm. Figures \ref{fig-CFTP1}
and \ref{fig-CFTP2} depict the results of a \CFTP run by graphing
\(I{+}R\) for maximal and minimal runs started from
\algorithmictimes \(-128\), \(-64\), \(-32\), \(-16\), \(-8\).
Coalescence occurs in this simulation for the cycle starting from
\algorithmictime \(-128\) (the figures add in the previous cycles
started from times \(-64\), \(-32\), \(-16\), \(-8\)). Maximal
\trajectories are coloured blue, minimal \trajectories are coloured red;
partially coalesced portions are coloured orange. The coalesced
\trajectory is coloured black. Note that the \CFTP algorithm guarantees
an exact draw for coalescence only at \algorithmictime \(0\); coalescent
\trajectories earlier than \algorithmictime \(0\) will in general not be
draws from equilibrium.

\begin{figure}
	
	\begin{minipage}[t]{0.50\linewidth}
		
		\centering{
			
			 {\includegraphics[width=\linewidth]{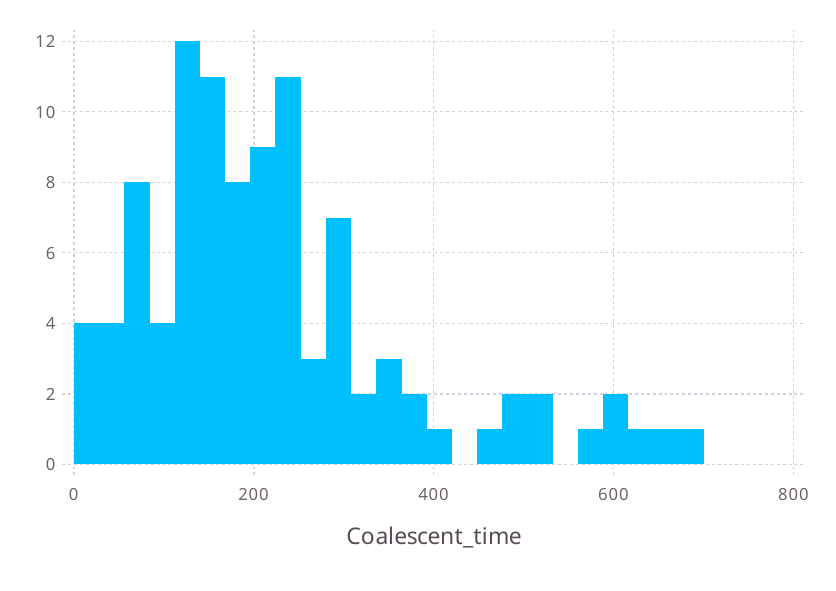}}
			
		}
		
		\subcaption{\label{fig-hist-smallpox-IS}\texttt{IS} sampler (median
			\(254\))}
		
	\end{minipage}%
	\begin{minipage}[t]{0.50\linewidth}
		
		\centering{
			
			 {\includegraphics[width=\linewidth]{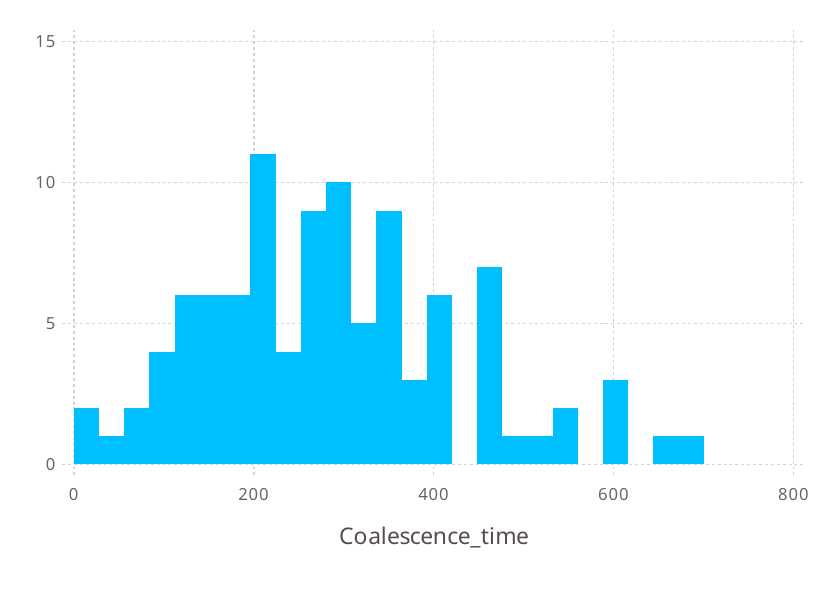}}
			
		}
		
		\subcaption{\label{fig-hist-smallpox-sRWM}\texttt{sRWM} sampler (median
			\(208.5\))}
		
	\end{minipage}%
	\newline
	\begin{minipage}[t]{0.50\linewidth}
		
		\centering{
			
			 {\includegraphics[width=\linewidth]{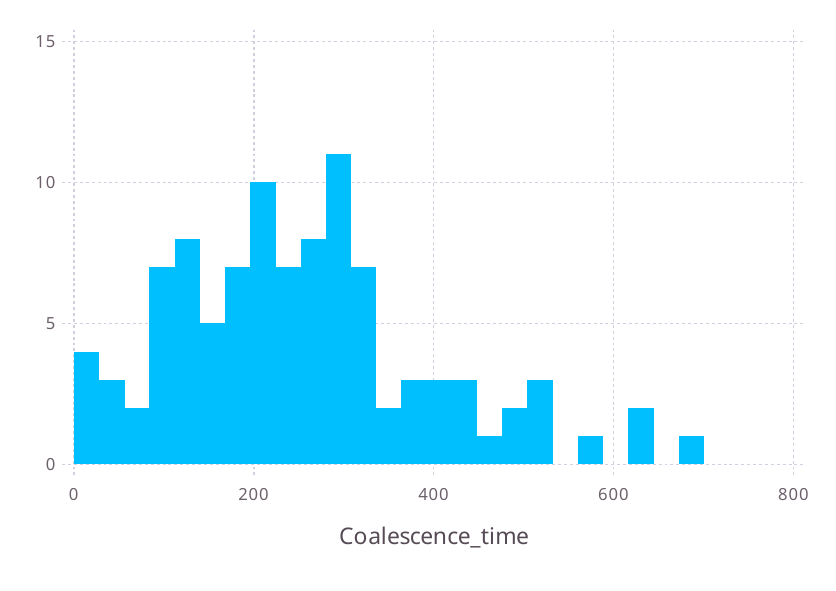}}
			
		}
		
		\subcaption{\label{fig-hist-smallpox-aRWM-0625}\texttt{aRWM-0625}
			sampler, \(\Prob{-\text{jump}}=0.625\)\newline (median \(192.5\))}
		
	\end{minipage}%
	\begin{minipage}[t]{0.50\linewidth}
		
		\centering{
			
			 {\includegraphics[width=\linewidth]{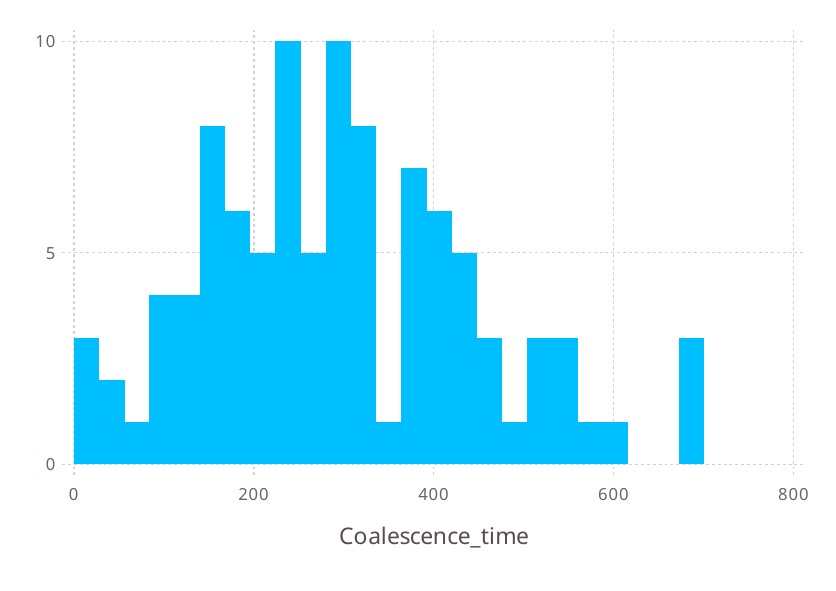}}
			
		}
		
		\subcaption{\label{fig-hist-smallpox-aRWM-0750}\texttt{aRWM-075}
			sampler, \(\Prob{-\text{jump}}=0.75\)\newline (median \(199.5\))}
		
	\end{minipage}%
	\newline
	\begin{minipage}[t]{0.50\linewidth}
		
		\centering{
			
			 {\includegraphics[width=\linewidth]{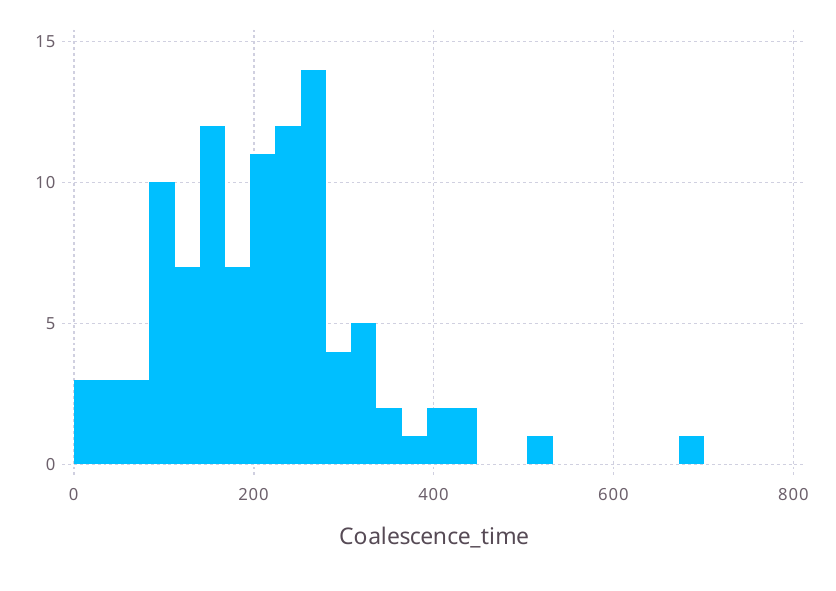}}
			
		}
		
		\subcaption{\label{fig-hist-smallpox-MIX1}\texttt{MIX1} of \texttt{IS}
			then \texttt{aRWM-0625} sampler\newline (median \(182.5\))}
		
	\end{minipage}%
	\begin{minipage}[t]{0.50\linewidth}
		
		\centering{
			
			 {\includegraphics[width=\linewidth]{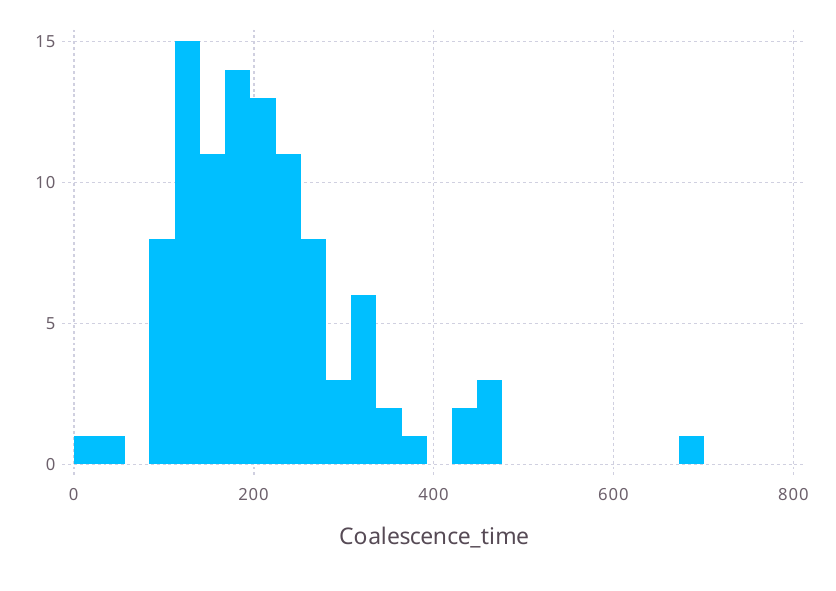}}
			
		}
		
		\subcaption{\label{fig-hist-smallpox-MIX2}\texttt{MIX2} of \texttt{IS}
			then \textbf{two} \texttt{aRWM-0625} samplers\newline (median \(162\))}
		
	\end{minipage}%
	
	\caption{\label{fig-hist-smallpox}Histogram of times to coalescence for
		smallpox data for various choices and combinations of sampler for
		\(I_{0_-}\), in each case based on sample size \(100\).}
	
\end{figure}

Figure~\ref{fig-hist-smallpox-IS} presents a histogram of \(100\) times
to coalescence for the \CFTP algorithm applied to this dataset, using
the specified prior for \(I_{0_-}\) and updating \(I_{0_-}\) using the
\texttt{IS} sampler. (The discussion following
Definition~\ref{def-initial-monotonicity} considers both this and other
samplers for \(I_{0_-}\).) To obtain this histogram, we exploit the fact
that coalescence times have the same distribution as forward-coalescence
times: simulation of forward-coalescence times is computationally
cheaper. The \texttt{IS} sampler makes global proposals for new
\(I_{0_-}\), which are very likely to be refused when \(I_{0_-}\) is
large: thus coalescence is rather slow.
Figure~\ref{fig-hist-smallpox-sRWM},
Figure~\ref{fig-hist-smallpox-aRWM-0625},
Figure~\ref{fig-hist-smallpox-aRWM-0750} present histograms
corresponding to updates of \(I_{0_-}\) using the \texttt{sRWM} sampler,
the \texttt{aRWM} sampler with initial proposal of \({-}1\) jumps having
probability \(\rho=0.625\), and the \texttt{aRWM} sampler with initial
proposal of \({-}1\) jumps having probability \(\rho=0.75\): of these it
appears \(\rho=0.625\) is near to optimal, as evidenced by the medians
reported in the figure legends.

Improvements follow from concatenating the \texttt{IS} sampler followed
by small multiples of the \texttt{aRWM} sampler at \(\rho=0.625\)
(Figure~\ref{fig-hist-smallpox-MIX1} uses \texttt{MIX1}, namely
\texttt{IS} then \texttt{aRWM-0625}; Figure~\ref{fig-hist-smallpox-MIX2}
uses \texttt{MIX2}, namely \texttt{IS} then two independent
\texttt{aRWM-0625}). Slight further improvement is obtained by
\texttt{MIX3} (not shown here), using \texttt{IS} then \textbf{three}
\texttt{aRWM-0625} samplers, and yielding a median of \(150\) (based on
1000 replicates), hence improving on \texttt{MIX2}: it appears that
adding further \texttt{aRWM-0625} samplers does not bring significant
improvement. Heuristic arguments suggest, \texttt{IS} samplers should go
first, and once one has concatenated an optimal number of \texttt{aRWM}
then one should not expect further gains (indeed the LFE at process-time
0 will act as a barrier against indefinite improvement).

\section{Conclusion}\label{sec-conclusion}

This paper has described and mathematically justified a \CFTP algorithm
which samples trajectories of \SIR epidemics when conditioned on their
activated \removals. It is practical at least for modest populations
(see the example in Section~\ref{sec-smallpox-dataset}). This initial
paper has focussed on establishing the simplest possible version and
there are many inviting directions to take the work forward. Here is a
brief summary of possible future developments: much remains to be done.

The algorithm assumes known specific infectivity rate \(\alpha\) and
specific removal rate \(\beta\) (and total population \(\Population\)).
The original \MCMC method of O'Neill \& Roberts
\cite{ONeillRoberts-1999} also estimates \(\alpha\) and
\(\beta\) (Bensoussane \cite{Bensoussane-2025} gives a
more recent survey). It is an interesting and important question whether
the current algorithm can be usefully modified to deal directly with the
case of unknown \(\alpha\) and \(\beta\): the modification would need to
preserve monotonicity (or possibly \emph{almost} preserve it, using more
elaborate \domCFTP methods). We believe this is straightforward for
unknown removal intensity \(\beta\) (since more \removals in an
innovation will delay the progress of the epidemic) but not for unknown
infectious intensity \(\alpha\) (since the effect of more \infections in
an innovation is a balance between directly promoting the epidemic, but
also indirectly suppressing it by increasing the \NFZ). A pragmatic
alternative is to use the current \CFTP algorithm to carry out a
stochastic search for maximum likelihood estimates, or to produce an
``unbiased'' estimate for a joint posterior density of \(\alpha\) and
\(\beta\) (``unbiased'' in the sense that the estimate would be free of
burn-in errors): this latter development uses the known likelihood for
\(\alpha\) and \(\beta\) given the epidemic trajectory to obtain an
estimate (up to an unknown constant multiple) of the joint posterior
density and its derivatives within a neighbourhood of a specified pair
\(\alpha{=}\alpha_0\) and \(\beta{=}\beta_0\). An additional possibility
is to seek to exploit the exact calculations discussed in Ball \& Neal
\cite{BallNeal-2023,BallNeal-2025a,BallNeal-2025b}.

A second important challenge is to improve the algorithm to deal better
with large populations. Section~\ref{sec-smallpox-dataset} shows how to
exploit a combination of independence sampling of \(I_{0_{-}}\) and
multiple instances of suitable random-walk samplers (see
Definition~\ref{def-initial-monotonicity} and following). Here optimal
scaling heuristics can be usefully applied (though this is \emph{not}
the high-dimensional situation considered by Roberts \emph{et al.}
\cite{RobertsGelmanGilks-1997} and most subsequent work
on optimal scaling!). More radically, it may be possible to modify the
algorithm so as to reduce the cost arising from overproduction of
potential infections in the current \CFTP algorithm (the ``cubic
growth'' discussed after
Definition~\ref{def-state-and-free-innovation}(C)). We believe this
might be possible, but considerable care would be needed to ensure that
any modifications preserve the monotonicity so crucial to CFTP;
therefore this too is deferred to future work.

It is natural to wonder whether the basic idea of the algorithm can be
applied to multi-type epidemics or even compartment models. A simple
example shows that monotonicity can fail for examples with
\(\Population{=}3\) if generic infection rates can depend on both
infector and infectee; however the presence of more structure might
permit exploitation of the ``crossover'' trick introduced in Kendall
\cite{Kendall-1998d}.

The \CFTP algorithm cannot be easily extended to the case of general
distribution of infectious time. \label{issue-non-exponential} Consider
replacing the Poisson process of potential \removals in
Definition~\ref{def-state-and-free-innovation} by a collection of
stationary independent renewal processes (one for each individual) based
on a general distribution of a random variable \(V{>}0\). Because of
length-biasing, the next potential \removal after a fixed time \(t\) is
then the minimum of a number of independent random variables each of
distribution \(U{\times}V\). The construction continued as in
Section~\ref{sec-graphical} would then lead to subtle dependencies,
caused by fundamental failure of the memoryless property when \(V\) is
non-exponential; a more sophisticated construction would be required,
perhaps using compartmentalization based on Erlang distributions.

Finally, Section~\ref{sec-SIR-conditioned-removal} notes that the
nonlinear growth process arising from conditioning on \emph{no}
\removals admits explicit computation
\cite[Ch. 6.8 Ex. 6]{GrimmettStirzaker-2020}. 
This suggests a ``Rao-Blackwellization''
refinement: use a perfect draw of the conditioned epidemic and
interpolate between the simulated counts of \infectives at each
\cremoval time, using the nonlinear growth process computation. A
variant on this was successfully used to check correctness of the
\texttt{julia} implementation of the \CFTP algorithm for the small
population size \(\Population{=}2\).

\section*{Statement on AI use}
No AI was used in this work (neither in the generation of ideas, nor in the production of this manuscript).

\section*{Statement on data and open access}
This is a theoretical research paper and, as such, no new data were created during this study.

For the purpose of open access, the authors have applied a Creative Commons Attribution (CC BY) licence to any Author Accepted Manuscript version arising.


\begin{thebibliography}{10}
	
	\bibitem{Bailey-1975}
	Norman T~J Bailey, \emph{{The mathematical theory of infectious diseases and its applications}}, second ed., Griffin, 1975.
	
	\bibitem{BallNeal-2023}
	Frank~G Ball and Peter Neal, \emph{{The size of a Markovian SIR epidemic given only removal data}}, Advances in Applied Probability \textbf{55} (2023), no.~3, 895--926.
	
	\bibitem{BallNeal-2025a}
	\bysame, \emph{{Fast likelihood calculations for emerging epidemics}}, Statistical Inference for Stochastic Processes \textbf{28} (2025), no.~1, 5.
	
	\bibitem{BallNeal-2025b}
	\bysame, \emph{{The number of individuals alive in a branching process given only times of deaths}}, Advances in Applied Probability (2025), 1--36.
	
	\bibitem{BanerjeeKendall-2015}
	Sayan Banerjee and Wilfrid~Stephen Kendall, \emph{{Coupling the Kolmogorov Diffusion: maximality and efficiency considerations}}, Advances in Applied Probability \textbf{48} (2016), no.~A, 15--35.
	
	\bibitem{Bensoussane-2025}
	Hannah Bensoussane, \emph{{Bayesian Individual-level Epidemic Models : Accounting for Missing Data and Utilising Covariate Information}}, Phd thesis, University of Warwick, 2025, p.~251pp.
	
	\bibitem{BezansonEdelmanKarpinskiShah-2017}
	Jeff Bezanson, Alan Edelman, Stefan Karpinski, and Viral~B Shah, \emph{{Julia: A Fresh Approach to Numerical Computing}}, SIAM Review \textbf{59} (2017), no.~1, 65--98.
	
	\bibitem{BlanchetPeiSigman-2015}
	Jose Blanchet, Yanan Pei, and Karl Sigman, \emph{{Exact sampling for some multi-dimensional queueing models with renewal input}}, arXiv \textbf{1512.07284} (2015), 23.
	
	\bibitem{CaiKendall-2002}
	Yuzhi Cai and Wilfrid~Stephen Kendall, \emph{{Perfect simulation for correlated poisson random variables conditioned to be positive}}, Statistics and Computing \textbf{12} (2002), no.~3, 229--243.
	
	\bibitem{ChiuStoyanKendallMecke-2013}
	Sung~Nok Chiu, Dietrich Stoyan, Wilfrid~Stephen Kendall, and Josef Mecke, \emph{{Stochastic Geometry and its Applications}}, third ed., Wiley Series in Probability and Statistics, Wiley, Chichester / New York, aug 2013 (en).
	
	\bibitem{Connor-2016}
	Stephen~B Connor, \emph{{Omnithermal Perfect Simulation for Multi-server Queues}}, ACM Transactions on Modeling and Computer Simulation \textbf{30} (2020), no.~1, 1--15.
	
	\bibitem{ConnorKendall-2007a}
	Stephen~B Connor and Wilfrid~Stephen Kendall, \emph{{Perfect simulation for a class of positive recurrent Markov chains}}, Annals of Applied Probability \textbf{17} (2007), no.~3, 781--808.
	
	\bibitem{ConnorKendall-2007b}
	\bysame, \emph{{Perfect simulation for a class of positive recurrent Markov chains (corrigendum)}}, Annals of Applied Probability \textbf{17} (2007), no.~3, 1808--1810.
	
	\bibitem{ConnorKendall-2014}
	\bysame, \emph{{Perfect simulation of M/G/c queues}}, Advances in Applied Probability \textbf{47} (2015), no.~4, 1039--1063.
	
	\bibitem{CoriKucharski-2024}
	Anne Cori and Adam Kucharski, \emph{{Inference of epidemic dynamics in the COVID-19 era and beyond}}, Epidemics \textbf{48} (2024), 100784.
	
	\bibitem{FossTweedie-1998}
	Serguei~G Foss and Richard~L Tweedie, \emph{{Perfect simulation and backward coupling}}, Stochastic Models \textbf{14} (1998), no.~1, 187--203.
	
	\bibitem{GibsonRenshaw-1998}
	Gavin~J Gibson and Eric Renshaw, \emph{{Estimating parameters in stochastic compartmental models using Markov chain methods}}, Mathematical and Medical Biology \textbf{15} (1998), no.~1, 19--40.
	
	\bibitem{GibsonRenshaw-2001}
	Gavin~J. Gibson and Eric Renshaw, \emph{{Likelihood estimation for stochastic compartmental models using Markov chain methods}}, Statistics and Computing \textbf{11} (2001), no.~4, 347--358.
	
	\bibitem{GreenMurdoch-1998}
	Peter~J Green and Duncan~J Murdoch, \emph{{Exact sampling for Bayesian inference: towards general purpose algorithms (with discussion)}}, Bayesian Statistics 6 (J~M Bernardo, J~O Berger, A~P Dawid, and A~F~M Smith, eds.), 1999, pp.~301--321.
	
	\bibitem{GrimmettStirzaker-2020}
	Geoffrey~R Grimmett and David Stirzaker, \emph{{Probability and Random Processes}}, fourth ed., Oxford University Press, 2020.
	
	\bibitem{HaggstromLieshoutMoeller-1999}
	Olle H{\"{a}}ggstr{\"{o}}m, Marie Colette N~M {Van Lieshout}, and Jesper M{\o}ller, \emph{{Characterization results and Markov chain Monte Carlo algorithms including exact simulation for some spatial point processes}}, Bernoulli \textbf{5} (1999), no.~4, 641--658.
	
	\bibitem{Huber-2015}
	Mark~L Huber, \emph{{Perfect Simulation}}, {Chapman and Hall/CRC}, nov 2015 (English).
	
	\bibitem{Kendall-1998d}
	Wilfrid~Stephen Kendall, \emph{{Perfect Simulation for the Area-Interaction Point Process}}, Probability Towards 2000 (Luigi Accardi and Chris~C Heyde, eds.), Springer-Verlag, 1998, pp.~218--234.
	
	\bibitem{Kendall-2004c}
	\bysame, \emph{{Geometric ergodicity and perfect simulation}}, Electronic Communications in Probability \textbf{9} (2004), no.~Paper 15, 140--151.
	
	\bibitem{Kendall-2005a}
	\bysame, \emph{{Notes on Perfect Simulation}}, World Scientific, Singapore, 2005, pp.~93--146.
	
	\bibitem{Kendall-2014b}
	\bysame, \emph{{Introduction to CFTP using R}}, Stochastic Geometry, Spatial Statistics and Random Fields, Lecture Notes in Mathematics, Springer, 2015, pp.~405--439.
	
	\bibitem{KendallMoeller-1999b}
	Wilfrid~Stephen Kendall and Jesper M{\o}ller, \emph{{Perfect simulation of point processes using Metropolis-Hastings algorithms}}, 1999.
	
	\bibitem{KendallMoeller-2000}
	\bysame, \emph{{Perfect simulation using dominating processes on ordered spaces, with application to locally stable point processes}}, Advances in Applied Probability \textbf{32} (2000), no.~3, 844--865.
	
	\bibitem{KendallThoennes-1999}
	Wilfrid~Stephen Kendall and Elke Th{\"{o}}nnes, \emph{{Perfect simulation in stochastic geometry}}, Pattern Recognition \textbf{32} (1999), no.~9, 1569--1586.
	
	\bibitem{Liggett-1985}
	Thomas~M Liggett, \emph{{Interacting Particle Systems}}, Grundlehren der mathematischen Wissenschaften, Springer Berlin, Berlin, Heidelberg, 1985.
	
	\bibitem{MeynTweedie-1993}
	Sean~P Meyn and Richard~L Tweedie, \emph{{Markov Chains and Stochastic Stability}}, Springer, London, 1993.
	
	\bibitem{MurdochGreen-1998}
	Duncan~J Murdoch and Peter~J Green, \emph{{Exact Sampling from a Continuous State Space}}, Scandinavian Journal of Statistics Theory and Applications \textbf{25} (1998), 483--502.
	
	\bibitem{Nummelin-1984}
	Esa Nummelin, \emph{{General Irreducible Markov Chains and Non-Negative Operators}}, Cambridge University Press, oct 1984.
	
	\bibitem{ONeill-2003}
	Philip~D O'Neill, \emph{{Perfect simulation for Reed-Frost epidemic models}}, Statistics and Computing \textbf{13} (2003), no.~1, 37--44.
	
	\bibitem{ONeillRoberts-1999}
	Philip~D O'Neill and Gareth~Owen Roberts, \emph{{Bayesian Inference for Partially Observed Stochastic Epidemics}}, Journal of the Royal Statistical Society Series A: Statistics in Society \textbf{162} (1999), no.~1, 121--129.
	
	\bibitem{ProppWilson-1996a}
	James~Gary Propp and David~Bruce Wilson, \emph{{Exact sampling with coupled Markov chains and applications to statistical mechanics}}, Random Structures and Algorithms \textbf{9} (1996), 223--252.
	
	\bibitem{RobertsGelmanGilks-1997}
	Gareth~Owen Roberts, A~Gelman, and W~R Gilks, \emph{{Weak convergence and optimal scaling of Random Walk Metropolis algorithms}}, Annals of Applied Probability \textbf{7} (1997), no.~1, 110--120.
	
	\bibitem{Sigman-2011}
	Karl Sigman, \emph{{Exact simulation of the stationary distribution of the FIFO M/G/c queue}}, Journal of Applied Probability \textbf{48} (2011), no.~A, 209--213.
	
	\bibitem{Tierney-1998}
	Luke Tierney, \emph{{A note on Metropolis-Hastings kernels for general state spaces}}, Annals of Applied Probability \textbf{8} (1998), no.~1, 1--9.
	
\end{thebibliography}


\providecommand{\bysame}{\leavevmode\hbox to3em{\hrulefill}\thinspace}
\providecommand{\MR}{\relax\ifhmode\unskip\space\fi MR }
\providecommand{\MRhref}[2]{%
	\href{http://www.ams.org/mathscinet-getitem?mr=#1}{#2}
}
\providecommand{\href}[2]{#2}



\end{document}